\documentclass[11pt]{amsart}
\usepackage{amsmath,amssymb,amsthm}
\usepackage[margin=28mm]{geometry}
\usepackage{hyperref}

\theoremstyle{plain}
\newtheorem{mainthm}{Theorem}

\newtheorem{theorem}{Theorem}[section]
\newtheorem{lemma}[theorem]{Lemma}
\newtheorem{proposition}[theorem]{Proposition}
\newtheorem{corollary}[theorem]{Corollary}
\theoremstyle{definition}

\newtheorem{example}[theorem]{Example}
\theoremstyle{remark}
\newtheorem{remark}[theorem]{Remark}
\numberwithin{equation}{section}

\newcommand{\R}{\mathbb R}
\newcommand{\C}{\mathbb C}
\DeclareMathOperator{\tr}{tr}
\DeclareMathOperator{\diag}{diag}
\DeclareMathOperator{\rank}{rank}
\DeclareMathOperator{\Real}{Re}
\DeclareMathOperator{\Imag}{Im}
\DeclareMathOperator{\spn}{span}
\DeclareMathOperator{\ran}{ran}
\newcommand{\norm}[1]{\lVert #1\rVert}
\newcommand{\abs}[1]{\lvert #1\rvert}
\newcommand{\ip}[2]{\langle #1,#2\rangle}
\newcommand{\one}{\mathbf 1}
\newcommand{\cX}{\mathcal X}
\newcommand{\cY}{\mathcal Y}
\newcommand{\cE}{\mathcal E}
\newcommand{\cK}{\mathcal K}
\newcommand{\cF}{\mathcal F}
\newcommand{\cL}{\mathcal L}
\newcommand{\cU}{\mathcal U}
\newcommand{\cV}{\mathcal V}
\newcommand{\cO}{\mathcal O}
\newcommand{\cT}{\mathcal T}
\newcommand{\ext}{{\textstyle\bigwedge^2}}
\newcommand{\smin}{\varsigma_{\min}}
\newcommand{\smax}{\varsigma_{\max}}
\newcommand{\sTheta}{\varsigma_\Theta}

\title[Second compounds and the one-parameter B\"ottcher--Wenzel conjecture]{Second compounds and
the one-parameter B\"ottcher--Wenzel conjecture for $q<-1$}
\author{Tomoharu Suzuki}
\email{quantale@gmail.com}
\urladdr{https://orcid.org/0009-0006-9163-2944}
\date{}

\begin{document}

\begin{abstract}
For complex $n\times n$ matrices $A,B$ and real $q$, Chru\'sci\'nski, Kimura, Ohno and Singal
conjectured that
$\Real\ip{BA-AB}{BA-qAB}\le c(q)\norm A_F^2\norm B_F^2$ with
$c(q)=\frac12\bigl(1+q+\sqrt{2(1+q^2)}\bigr)$.  Nicolas recently proved this for $q\ge-1$, in a
sharper form.  We prove it for every $q<-1$ in every dimension, and we give a single method for all
real $q$; for $q\ge-1$ this is a different proof, with a correction term.  The method rests on lower
bounds for the defect
$s=\norm A_F^2\norm B_F^2+\abs{\tr(AB)}^2-\norm{AB}_F^2-\norm{BA}_F^2$, the squared
Hilbert--Schmidt norm of a mixed second compound, by the second elementary symmetric
function $e_2$ of the positive and negative parts of $\Real(AB)$ and $\Real(BA)$.  The one-sided bounds
such as $s\ge4e_2(\Real(AB)_+)$, used one at a time, give the conjecture for $q\ge-7$, and this part
of the argument does not extend below $q=-7$; the two-sided bound
$s\ge4e_2(\Real(AB)_+)+4e_2(\Real(BA)_-)$ gives it for every $q<-1$, with a correction
term.  The method also gives a sharp lower bound
for $\Real\ip{BA-AB}{BA-qAB}$ when $0\le q\le\frac17$ or $q\ge7$.
In a second part we prove $\norm{H\wedge K}^2\ge2e_2((i[H,K])_+)$ for Hermitian $H,K$, with the best
constant $2$ for $n\ge3$, and the weighted form
$\norm{\Lambda^2\rho^{1/2}\,(H\wedge K)}^2\ge\bigl(1+\frac{\lambda_1\lambda_2}{\lambda_{d-1}\lambda_d}\bigr)
e_2\bigl((i\rho^{1/2}[H,K]\rho^{1/2})_+\bigr)$ for a positive definite $\rho$ with eigenvalues
$\lambda_1\le\dots\le\lambda_d$. The constant is sharp for $d\ge3$. For a positive right-hand side,
equality is impossible in dimension three. For $d\ge4$ we construct extremizers
and classify them under spectral gap assumptions on the weight.
For the maximally mixed state, the unweighted inequality sharpens the uncertainty relation for the determinant
of the covariance matrix.
The weighted bound extends to exterior powers of order $k\ge3$ in dimension
$d>k$, together with a refinement by spectral compression, and both bounds are sharp for every weight.
For a positive right-hand side we classify equality in both bounds and show
that it is attained if and only if $d\ge2k$.
\end{abstract}

\maketitle

\section{Introduction}\label{sec:intro}
Throughout, $\ip XY=\tr(X^*Y)$ is the Frobenius (Hilbert--Schmidt) inner product on rectangular
matrices of a fixed size, conjugate-linear in $X$, and $\norm X=\norm X_F$ the corresponding norm;
$E_{ij}$ denotes the matrix units.  For a square matrix $Z$ we
write $\Real Z=\frac12(Z+Z^*)$ and $\Imag Z=\frac1{2i}(Z-Z^*)$, and
$e_2(Z)=\frac12\bigl((\tr Z)^2-\tr(Z^2)\bigr)$ is the sum of the products of pairs of eigenvalues of
$Z$; thus $e_2(Z+Z')=e_2(Z)+e_2(Z')+\tr Z\tr Z'-\tr(ZZ')$ for square $Z,Z'$ of the same size.  A
Hermitian matrix $H$ is written $H=H_+-H_-$ with $H_\pm\ge0$ and $H_+H_-=0$, and
$\Real(AB)_\pm$ means $(\Real(AB))_\pm$.

The B\"ottcher--Wenzel inequality $\norm{AB-BA}^2\le2\norm A^2\norm B^2$ was conjectured for real
matrices in \cite{BW2005} and proved for them in \cite{Laszlo2007} when $n=3$ and in general in
\cite{VongJin} and, independently, in \cite{Lu2011}; B\"ottcher and Wenzel \cite{BW2008} extended
it to all $A,B\in M_n(\C)$, and other proofs are given in \cite{Audenaert2010,Lu2012}; see the
surveys \cite{CJV2015,LW2017}.
Chru\'sci\'nski, Kimura, Ohno and Singal \cite{CKOS23} proposed a one-parameter generalization.  For
$q\in\R$ put
\begin{equation}\label{eq:f}
f(A,B;q)=\Real\ip{BA-AB}{BA-qAB}=\norm{BA}^2+q\norm{AB}^2-(1+q)\Real\ip{BA}{AB}
\end{equation}
and
\begin{equation}\label{eq:cq}
c(q)=\tfrac12\bigl(1+q+\sqrt{2(1+q^2)}\bigr).
\end{equation}
The function $f$ was introduced in \cite{CKOS23} to connect the B\"ottcher--Wenzel inequality
($q=1$) with the sharp upper bound of \cite{CFKO21} for a functional in terms of which the
relaxation rates of quantum dynamical semigroups are expressed: the case $q=0$ of \eqref{eq:conj}
below implies that bound.  Only $q=0$ and $q=1$ enter these applications.
The conjecture stated after \cite[Theorem~1]{CKOS23}, where it is proved when $n=2$ or $A$ is
normal, is that
\begin{equation}\label{eq:conj}
f(A,B;q)\le c(q)\norm A^2\norm B^2\qquad\text{for all $n$ and all $A,B\in M_n(\C)$.}
\end{equation}
For $q=1$ this is the B\"ottcher--Wenzel inequality, since $f(A,B;1)=\norm{AB-BA}^2$ and $c(1)=2$.
Nicolas \cite[Theorem~1.4]{Nic26} proved \eqref{eq:conj} for all $q\ge-1$, in the sharper form with $\norm A$ replaced by
$\norm A_{(2),2}$, the square root of the sum of the squares of the two largest singular values of
$A$.  The same preprint also proves \eqref{eq:conj} for $q<-1$, some of it in sharper forms, under
structural assumptions on $A$ or $B$, for instance when $A^2=0$ or when $A$ is a weighted partial permutation
\cite[Theorems~5.1, 5.2 and~5.4 and Table~1]{Nic26}.

In this paper we prove \eqref{eq:conj} for all $q<-1$, in the Frobenius form and with no structural
assumption.  The same method proves \eqref{eq:conj} for $q\ge-1$ as well; for these $q$ it is a
different proof of the Frobenius form, which does not give the sharper forms of \cite{Nic26}, but which
gives a correction term.  The correction term is a positive multiple of the \emph{defect}
\begin{equation}\label{eq:s}
s(A,B)=\norm A^2\norm B^2+\abs{\tr(AB)}^2-\norm{AB}^2-\norm{BA}^2 ,
\end{equation}
which is the squared Hilbert--Schmidt norm of an operator between exterior squares
(Proposition~\ref{prop:S}); in particular $s(A,B)\ge0$.  The core of the paper is a set of lower bounds
for this operator, $\Lambda^2X-\Lambda^2Y$ with $X=\frac12(A+B^*)$ and $Y=\frac12(A-B^*)$
(Theorem~\ref{thm:B}), on one side at a time and on both sides together; a second consequence is
Theorem~\ref{thm:C} for Hermitian pairs and its weighted form.

\begin{mainthm}\label{thm:A}
Let $q\in\R$ and $n\ge1$.  For all $A,B\in M_n(\C)$,
\[
\Real\ip{BA-AB}{BA-qAB}\le c(q)\norm A^2\norm B^2 .
\]
The constant $c(q)$ is best possible: for $n\ge2$ equality holds for $A=E_{12}$ and
$B=E_{11}-tE_{22}$, where $t=\frac{1+q}{2(c(q)-q)}\in(1-\sqrt2,1+\sqrt2)$.  Moreover,
\[
c(q)\norm A^2\norm B^2-\Real\ip{BA-AB}{BA-qAB}\ \ge\ \gamma(q)\,s(A,B),
\]
where $\gamma(q)=\frac{c(q)}2$ for $q\ge-1$ and $\gamma(q)=\frac{(1+t)(1+2t)}{2(1+2t-t^2)}$ for $q<-1$,
with $t$ as above; $\gamma(q)>0$ for every $q$.  For $q\ge-1$ the coefficient $\frac{c(q)}2$ is the best constant independent of $n$.
\end{mainthm}

The two formulas for $\gamma$ agree at $q=-1$, where $t=0$ and $\gamma=\frac12$; $\gamma>0$, since
$c(q)\ge1$ by $2(1+q^2)-(1-q)^2=(1+q)^2$, and $1+t$, $1+2t$, $1+2t-t^2>0$ for $q<-1$.  For $q=1$ the correction term reads
$\norm{AB-BA}^2\le2\norm A^2\norm B^2-s(A,B)$.  For $n=1$ the left-hand side in Theorem~\ref{thm:A}
vanishes.  The equality pair is the one given after \cite[(1.5)]{Nic26}; for $q<-1$ every pair of
nonzero matrices attaining equality is supported on a common plane (Proposition~\ref{prop:plane},
due to J.~Nicolas), as it is for $q>-1$ by \cite[Theorem~2.2]{Nic26}.  The proof of
Theorem~\ref{thm:A} does not use \cite{Nic26}.  By the identity
$f(A,B;q)=q\,f(B,A;1/q)$ for $q\ne0$ \cite[Proposition~1.1]{Nic26}, applied to the pair $(B,A)$, and
since $c(q)/q=c_-(1/q)$ for $q<0$, the case $q<-1$ of Theorem~\ref{thm:A} is equivalent to the lower
bound $f(A,B;p)\ge c_-(p)\norm A^2\norm B^2$ for $-1<p<0$, where
$c_-(p)=\frac12\bigl(1+p-\sqrt{2(1+p^2)}\bigr)$.

\subsection*{Lower bounds for the defect}
The definition \eqref{eq:s} makes sense for rectangular $A\in M_{m\times n}(\C)$ and
$B\in M_{n\times m}(\C)$, and so does the following theorem.  Here $\Lambda^2X$ denotes the second
compound of $X$, that is, the operator $u\wedge v\mapsto Xu\wedge Xv$ from the exterior square
$\ext\C^n$ to $\ext\C^m$.

\begin{mainthm}\label{thm:B}
Let $m,n\ge1$, $A\in M_{m\times n}(\C)$ and $B\in M_{n\times m}(\C)$, and put $P=\Real(AB)$ and
$Q=\Real(BA)$.
\begin{enumerate}
\item[(a)] \textup(One-sided bounds\textup) $s(A,B)\ge4e_2(P_+)$, $s(A,B)\ge4e_2(P_-)$,
$s(A,B)\ge4e_2(Q_+)$ and $s(A,B)\ge4e_2(Q_-)$.
\item[(b)] \textup(Two-sided bound\textup)
\[
s(A,B)\ \ge\ 4\,e_2\bigl(\Real(AB)_+\bigr)+4\,e_2\bigl(\Real(BA)_-\bigr).
\]
Equivalently, for all $X,Y\in M_{m\times n}(\C)$,
\[
\norm{\Lambda^2X-\Lambda^2Y}^2\ \ge\ e_2\bigl((XX^*-YY^*)_+\bigr)+e_2\bigl((X^*X-Y^*Y)_-\bigr).
\]
For $m,n\ge2$ the constant $4$ is best possible.
\end{enumerate}
\end{mainthm}

The two forms in (b) correspond to each other through $X=\frac12(A+B^*)$, $Y=\frac12(A-B^*)$
(Lemma~\ref{lem:R}).  Note that $\Real(AB)$ acts on $\C^m$ and $\Real(BA)$ on $\C^n$: part (b)
combines the positive part of a matrix living on the range side of $\Lambda^2X-\Lambda^2Y$ with the
negative part of a matrix living on its domain side.  The version with two positive parts is false.
The maps $A\mapsto-A$ and $(A,B)\mapsto(B,A)$ act on $(\Real(AB),\Real(BA))$ as a Klein four-group,
which reduces the number of cases: the four one-sided bounds of (a) form one orbit, and the six sums of
two of them form three orbits of two, of which two hold and one is false
(Proposition~\ref{prop:M} and the paragraph after it).

\subsection*{One side at a time, and both sides together}
Theorem~\ref{thm:A} follows from Theorem~\ref{thm:B} through an inequality for the Hermitian part of
$M_t=AB+tBA$.  With $k=1+t$ let
\begin{equation}\label{eq:herm-intro}
R_t(A,B)=k^2s(A,B)+2\norm{\Real M_t}^2-\bigl(\Real\tr M_t\bigr)^2 .
\end{equation}
The parameters are related by $q=\frac{t^2+2t-1}{1+2t-t^2}$, an increasing bijection from
$(1-\sqrt2,1+\sqrt2)$ onto $\R$ which maps $0$ to $-1$ and $-\frac13$ to $-7$
(Lemma~\ref{lem:dict}), and \eqref{eq:conj} for $q$ follows from $R_t\ge0$ for the corresponding $t$
(Proposition~\ref{prop:reduction}); only this direction is used.

The proof compares one excess with the defect, and both are measured by $e_2$.  For Hermitian $H$
put $\operatorname{exc}(H)=(\tr H)^2-2\norm H^2=2e_2(H)-\norm H^2$.  Then
$R_t=k^2s-\operatorname{exc}(\Real M_t)$, and $\operatorname{exc}(H)\le0$ when $\rank H\le2$, since
$(h_1+h_2)^2\le2(h_1^2+h_2^2)$ for the eigenvalues $h_1,h_2$ of $H$ on its range, so a
positive excess arises only when $\Real M_t$ spreads beyond two dimensions.  It is absorbed by the defect $s$,
which measures area: it is the squared norm of an operator between exterior squares
(Proposition~\ref{prop:S}), and Theorem~\ref{thm:B} bounds it from below by $e_2$ of the positive and
negative parts of $\Real(AB)$ and $\Real(BA)$.  Theorem~\ref{thm:B} rests on the superadditivity of
$\sqrt{e_2}$ on positive semidefinite matrices (Lemma~\ref{lem:ML}), which is a reversed Cauchy--Schwarz
inequality for the Lorentz form $\tr F\tr G-\tr(FG)$.  The vector step for $t<0$ (Lemma~\ref{lem:G})
rests on the monotonicity of $e_2(u)/(u_1+\dots+u_m)$ on nonnegative vectors (Lemma~\ref{lem:M}).  Both
lemmas follow from one identity, \eqref{eq:phi-id}.

We prove $R_t\ge0$ in three ranges (Theorem~\ref{thm:herm}).
After the von Neumann trace inequality, each range is an inequality for two real vectors with equal
sums, the eigenvalues of $\Real(AB)$ and of $\Real(BA)$.  For a real vector $z$ the excess of
$\diag(z)$ is $(z_1+\dots+z_n)^2-2\norm z^2$, and identity~\eqref{eq:vw} splits the excess of a sum
$z=v+w$ into $4e_2(v)$, $4e_2(w)$ and two correction terms.

\medskip
\begin{center}
\begin{tabular}{lllll}
$q$ & $t$ & bound for $\frac s4$ used\footnotemark & vector step & conclusion\\\hline
$q\ge-1$ & $t\ge0$ & $\max\{e_2(P_+),e_2(Q_+)\}$ & Lemma~\ref{lem:W} & $R_t\ge\frac{(1+t)^2}2s$\\
$-7\le q\le-1$ & $-\frac13\le t\le0$ & $\max\{e_2(P_+),e_2(Q_-)\}$ & Lemma~\ref{lem:G} &
$R_t\ge\frac{1+3t}2s$\\
$q<-1$ & $1-\sqrt2<t<0$ & $e_2(P_+)+e_2(Q_-)$ & Lemma~\ref{lem:G} & $R_t\ge\frac{(1+t)(1+2t)}2s$
\end{tabular}
\end{center}
\footnotetext{After normalizing $\Real\tr(AB)\ge0$, which is possible since $A\mapsto-A$ changes
neither $R_t$ nor $s$.}
\medskip

In the first two ranges only the one-sided bounds of Theorem~\ref{thm:B}(a) are used, one at a time;
in the third range the proof uses the two-sided bound (b).  In each range the defect is left over
with a nonnegative coefficient.  The vector step for the last two ranges is a weighted inequality
(Lemma~\ref{lem:G}); its weights $\frac k2$ and $x^2$ come from its proof, and the one-sided bounds
cover them exactly when $\frac k2+x^2\le k^2$, that is, when $x=-t\le\frac13$ (see \eqref{eq:F-G}).  The value $-7$ is
where the one-sided argument stops: the inequality behind it, with $s$ replaced by any number
satisfying $s\ge4e_2(P_+)+4e_2(P_-)$ and $s\ge4e_2(Q_+)+4e_2(Q_-)$ (the bounds that do not need
Lemma~\ref{lem:book}), holds for $x=-t\le\frac13$ and
fails for every $x\in(\frac13,1)$ (Proposition~\ref{prop:threshold}).  This is a statement about the
argument, not about \eqref{eq:conj}, which holds for all $q$.  The two-sided bound gives
$R_t\ge\frac{(1+t)(1+2t)}2s$ for $-\frac12\le t\le0$, a little beyond what is needed ($1-\sqrt2\approx-0.414$), and $-\frac12$ is
sharp for $R_t\ge0$: for every $t\in(-1,-\frac12)$ there are real $3\times3$ matrices with $R_t<0$
(Proposition~\ref{prop:sharp-half}).

For $-1\le t\le-\frac12$ the same method proves $R_t\ge0$ with the coefficient $(1+t)^2$ of $s$ in \eqref{eq:Rt} replaced by $t^2$, and for
$-1<t\le-\frac12$ this coefficient is best possible (Proposition~\ref{prop:F}).  Two further
consequences follow.  The two-sided range of Theorem~\ref{thm:herm} gives $f(A,B;q)\ge
c_-(q)\norm A^2\norm B^2$ with the best constant (for $n\ge2$) for $0\le q\le\frac17$ and for $q\ge7$
(Corollary~\ref{cor:lower}).  Theorem~\ref{thm:herm} and Proposition~\ref{prop:F} together give the inequality
$\norm{AB-qBA}^2\le(1+q^2)\norm A^2\norm B^2+\frac12(1-q)^2\abs{\tr(AB)}^2$ studied in \cite{Suz26}
for all real $q$ (Corollary~\ref{cor:star}).

\subsection*{Part II: Hermitian pairs}
For Hermitian $H,K$ and $Z=H+iK$, taking $X=Z^*$ and $Y=-Z$ in Theorem~\ref{thm:B}(b) gives an
inequality for Hermitian pairs, in which
$H\wedge K=\Lambda^2(H+K)-\Lambda^2H-\Lambda^2K$ is the mixed second compound; by bilinearity
$\Lambda^2(H\pm iK)=\Lambda^2H-\Lambda^2K\pm i\,H\wedge K$, so
$\Lambda^2X-\Lambda^2Y=\Lambda^2(Z^*)-\Lambda^2Z=-2i\,H\wedge K$ (Section~\ref{sec:C}).

\begin{mainthm}\label{thm:C}
For Hermitian $H,K\in M_n(\C)$,
\[
\norm H^2\norm K^2+(\tr HK)^2-2\norm{HK}^2\;=\;\norm{H\wedge K}^2\;\ge\;2\,e_2\bigl((i[H,K])_+\bigr).
\]
Equivalently, $e_2(Z^*Z)-\abs{e_2(Z^2)}\ge e_2\bigl([Z^*,Z]_+\bigr)$ for every $Z\in M_n(\C)$.
For $n\ge3$ the constant $2$ is best possible; equality holds whenever $Z^2=0$.
\end{mainthm}

The right-hand side vanishes when $i[H,K]$ has at most one positive eigenvalue.  For the maximally
mixed state, Theorem~\ref{thm:C} sharpens the uncertainty relation
\cite[(7.39)]{Hayashi2017} for the determinant of the covariance matrix
(Corollary~\ref{cor:unc}).  Theorem~\ref{thm:C}
has a weighted form.  Let $d\ge2$ and let $\rho\in M_d(\C)$ be positive definite with eigenvalues
$\lambda_1\le\lambda_2\le\dots\le\lambda_d$.  The eigenvalues of $\Lambda^2\rho$ are
$\lambda_i\lambda_j$, $i<j$; the smallest is $\smin=\lambda_1\lambda_2$ and the largest is
$\smax=\lambda_{d-1}\lambda_d$.  Put
\[
\kappa(\rho)=\frac{\smin}{\smax}=\frac{\lambda_1\lambda_2}{\lambda_{d-1}\lambda_d}\in(0,1],
\qquad
C_\rho=i\rho^{1/2}[H,K]\rho^{1/2}
\]
for Hermitian $H,K\in M_d(\C)$; thus $C_\rho$ is Hermitian.  The left-hand side below
equals the defect $s(\rho^{1/2}H,K\rho^{1/2})$ (Remark~\ref{rem:LHS-s}).

\begin{mainthm}\label{thm:D}
Let $d\ge2$, let $\rho\in M_d(\C)$ be positive definite and let $H,K\in M_d(\C)$ be Hermitian.  Then
\begin{equation}\label{eq:main}
\norm{\Lambda^2\rho^{1/2}\,(H\wedge K)}^2\ \ge\ \bigl(1+\kappa(\rho)\bigr)\,e_2\bigl((C_\rho)_+\bigr),
\end{equation}
and the same holds with $(C_\rho)_-$ in place of $(C_\rho)_+$.  More precisely, if $\Theta$ is the spectral
projection of $C_\rho$ for $(0,\infty)$ and $\rank\Theta\ge2$, then the left-hand side is at least
$(1+\smin/\sTheta)\,e_2((C_\rho)_+)$, where $\sTheta\le\smax$ is the largest eigenvalue of
$\Lambda^2\Theta\,\Lambda^2\rho\,\Lambda^2\Theta$.
\end{mainthm}

For $\rho=\one$ we have $\kappa=1$, and \eqref{eq:main} is Theorem~\ref{thm:C}.  Applying
Theorem~\ref{thm:C} to $\rho^{1/4}H\rho^{1/4}$ and $\rho^{1/4}K\rho^{1/4}$ gives another lower bound for
the left-hand side of \eqref{eq:main}; neither bound implies the other (Remark~\ref{rem:kms}).  The
constant $1+\kappa(\rho)=(\smin+\smax)/\smax$ involves the determinants of $\rho$ on a ``bottom'' plane
$\spn\{e_1,e_2\}$ and a ``top'' plane $\spn\{e_{d-1},e_d\}$ of eigenvectors (Lemma~\ref{lem:planes}); for
$d\ge3$ it is best possible, and $d=3$ behaves differently:

\begin{mainthm}\label{thm:E}
Let $\rho$ be as in Theorem~\textup{\ref{thm:D}}, with an orthonormal eigenbasis
$\rho e_j=\lambda_je_j$.
\begin{enumerate}
\item[(a)] Let $d\ge4$, $\cU=\spn\{e_{d-1},e_d\}$ and $\cV=\spn\{e_1,e_2\}$, and let $\Pi_\cU$ and
$\Pi_\cV$ be the orthogonal projections onto $\cU$ and $\cV$.  If $H$ is Hermitian with $H=\Pi_\cV H\Pi_\cU+\Pi_\cU H\Pi_\cV$ and
$\rank\Pi_\cV H\Pi_\cU=2$, and $K=\beta\,i[\Pi_\cU,H]$ with $\beta>0$, then $e_2((C_\rho)_+)>0$ and
equality holds in \eqref{eq:main}.  If moreover $\lambda_2<\lambda_3$ and $\lambda_{d-2}<\lambda_{d-1}$,
these are the only pairs with $e_2((C_\rho)_+)>0$ for which equality holds.
\item[(b)] Let $d=3$.  The best constant in \eqref{eq:main} is $1+\kappa(\rho)=1+\lambda_1/\lambda_3$, but
for every $\rho$ and every pair with $e_2((C_\rho)_+)>0$ the inequality is strict.
\end{enumerate}
\end{mainthm}

For $\beta=1$, $H+iK=2\Pi_\cV H\Pi_\cU$ is a nilpotent of rank two mapping the top plane onto the
bottom plane, a weighted form of the equality examples $Z^2=0$ of Theorem~\ref{thm:C}
(Proposition~\ref{prop:sharpBC}).  Equality forces such a pair of subspaces (Lemma~\ref{lem:eq-cond}),
which are planes when $\lambda_2<\lambda_3$ and $\lambda_{d-2}<\lambda_{d-1}$
(Proposition~\ref{prop:determination}); for
$d\ge4$ they can be orthogonal, while in $\C^3$ any two planes meet, which is why part (b) differs.  The
proof of Theorem~\ref{thm:D} uses only the one-sided Lemma~\ref{lem:one-sided} behind
Theorem~\ref{thm:B}(a), together with a splitting of the weight.

\subsection*{Relation to known inequalities}
The inequalities around the B\"ottcher--Wenzel inequality collected in \cite{CJV2015,LW2017,GLTZ2024}
(largest commutators, other norms, refinements, and analogues for other products and for families of
matrices) are upper bounds for commutators.  Theorems~\ref{thm:B} and~\ref{thm:C} are of a different
kind: the quantity bounded there is $e_2$ of the positive or negative part of a Hermitian matrix (in
Theorem~\ref{thm:C}, of $i[H,K]$), which is not a norm and vanishes when that part has rank at most one,
and the bound is the squared norm of a combination of second compounds rather than a product of norms
of the factors.  The closest structure we know, the comparison of $\norm{XY-YX}$ with
$\norm{X\otimes Y-Y\otimes X}$ in \cite[Theorems~3.1 and~3.2(iii) and Remark~3.3]{BW2008}, is an upper
bound for the commutator and antisymmetrizes in $M_n\otimes M_n$, not in $\ext\C^n$ through second
compounds.  Lemma~\ref{lem:ML} below, the
superadditivity of $\sqrt{e_2}$ on positive semidefinite matrices, is the second-order case of a theorem of
Marcus and Lopes \cite[Theorem~4]{ML1957} and a special case of G\aa rding's inequality for hyperbolic
polynomials \cite{Garding1959}; Section~\ref{sec:B} gives a short proof from one identity.

As observed in \cite[(1.3)--(1.4)]{Nic26}, $f(A,B;q)$ is the Hermitian form of the pair $(BA,AB)$ with
coefficient matrix $\bigl(\begin{smallmatrix}1&-(1+q)/2\\-(1+q)/2&q\end{smallmatrix}\bigr)$, whose
eigenvalues are $c(q)$ and $c_-(q)$.  The difference
$c(q)\norm A^2\norm B^2-f(A,B;q)$ is a positive multiple of the form $\Phi_t(A,B)$ of \eqref{eq:Phi};
this is the identity \cite[(1.6)]{Nic26} for the Frobenius norm, and also the starting point of
\cite{Nic26}.  From there the two proofs differ.  Nicolas fixes $A$ and studies a quadratic form in $B$
through the singular vectors of $A$; here we bound $s$ from below on the exterior square.  For $q\ge-1$
the correction term in Theorem~\ref{thm:A} and \cite[Theorem~1.4]{Nic26} are not comparable (take
$A=B=\one_3$, or $A=\one_3$ and $B=E_{12}$).  For $q=1$, the explicit lower bound $s(A,B)$ for the
deficit differs from the recent stability results \cite{Vaseghi26,Xu26}, which bound the squared
distance to the equality cases by a non-explicit multiple of the deficit; $s$ can vanish far from them
($A=B=E_{11}$).

Theorem~\ref{thm:D} bounds $e_2$ of the positive part of $C_\rho$ by a weighted norm of a second
compound; the inequalities for weighted Frobenius norms of commutators in the literature are upper
bounds for commutators, with constants determined by one or two eigenvalues of $\rho$
\cite{MKOC24,FangCheng}; for the inequality conjectured in \cite{MKOC24}, whose constant involves
the two smallest eigenvalues of the weight, equality forces both matrices to live on an invariant
plane on which the weight has these two eigenvalues \cite[Theorem~1.4]{SuzW}.  For the pairs constructed in Theorem~\ref{thm:E}(a),
$H+iK/\beta=2\Pi_\cV H\Pi_\cU$ is a rank-two nilpotent mapping the top eigenplane
onto the bottom eigenplane.  Such matrices are the plane analogues of nilpotent matrices of
rank one mapping a top eigenvector to a bottom eigenvector: for a nonscalar weight, these are the second
factors in the equality cases of a weighted B\"ottcher--Wenzel inequality determined by Liu
\cite[Theorem~1.2]{Liu2026}, and $X+iY$ has this form for the extremal pair $(X,Y)$ of
\cite[Theorem~C(ii)]{SuzI}.

\subsection*{Organization}
Part I proves Theorem~\ref{thm:A}: Section~\ref{sec:reduction} reduces \eqref{eq:conj} to $R_t\ge0$,
Sections~\ref{sec:exterior} and~\ref{sec:B} prove Theorem~\ref{thm:B}, Section~\ref{sec:herm} proves
$R_t\ge0$, and Section~\ref{sec:A} completes the proof and derives
Corollaries~\ref{cor:Phi}--\ref{cor:star} and Proposition~\ref{prop:plane}; none of the steps depends on the dimension.  Part II proves
Theorems~\ref{thm:C}, \ref{thm:D} and~\ref{thm:E} (Sections~\ref{sec:C}--\ref{sec:sharp}), and
Section~\ref{sec:remarks} contains remarks, among them one on the operator picture.

Section~\ref{sec:higher}, which also belongs to Part~II, extends the weighted
bound of Theorem~\ref{thm:D} and its refinement by compression to the $k$th
exterior power of a single matrix $Z$, where $2\le k<d$; for $k=2$ and
$Z=H+iK$ this is Theorem~\ref{thm:D}. For $k\ge3$ and a positive right-hand side, equality in the compressed
estimate holds exactly when $Z^2=0$, $\rank Z\ge k$, and the initial and final
spaces of $Z$ are invariant under $\rho$ and satisfy two spectral conditions.
Global equality is the case in which the compression retains the largest
eigenvalue of $\Lambda^k\rho$. Both bounds are sharp for all $d>k$, and for
$k\ge3$ equality with a positive right-hand side is attained if and only if $d\ge2k$, in agreement with
Theorem~\ref{thm:E} for $k=2$.

\subsection{Use of computers}\label{subsec:intro-computer}
All identities and numerical values in this paper were checked independently by exact symbolic
arithmetic and floating-point computation.  The identities in Proposition~\ref{prop:sharp-half} and
the rational values in Proposition~\ref{prop:threshold} can be
verified by hand; computer algebra was used only as a check.  No proof depends on these computations.

\bigskip
\begin{center}\textsc{Part I. The conjecture for all real $q$}\end{center}

\section{The reduction to the Hermitian part}\label{sec:reduction}
For $A,B\in M_n(\C)$ and $t\in\R$ we use the abbreviations
\[
N=\norm A^2\norm B^2,\quad a=\norm{AB}^2,\quad b=\norm{BA}^2,\quad \tau=\abs{\tr(AB)}^2,\quad
s=N+\tau-a-b,
\]
and
\[
k=1+t,\qquad M_t=AB+tBA,\qquad D=1+2t-t^2 .
\]
($D$ is the denominator in Lemma~\ref{lem:dict}.)  Note that $\tr M_t=k\tr(AB)$, so $\abs{\tr M_t}^2=k^2\tau$.  We define the form, quadratic in each of $A$ and $B$,
\begin{equation}\label{eq:Phi}
\Phi_t(A,B)=k^2(N-a-b)+2\norm{M_t}^2
\end{equation}
and the \emph{reduced form}
\begin{equation}\label{eq:Rt}
R_t(A,B)=k^2s+2\norm{\Real M_t}^2-\bigl(\Real\tr M_t\bigr)^2 .
\end{equation}
This is the form \eqref{eq:herm-intro} of the introduction.  The parameter $t$, the number $D$ and
the identity of Lemma~\ref{lem:dict}(a) are those of \cite[(1.5)--(1.6)]{Nic26} for the Frobenius
norm; we include the short proofs to keep the paper self-contained.

\begin{lemma}\label{lem:D1}
For all $A,B\in M_n(\C)$ and $t\in\R$:
\begin{enumerate}
\item[(a)] $\Phi_t=R_t+2\norm{\Imag M_t}^2-\bigl(\Imag\tr M_t\bigr)^2$;
\item[(b)] $\Phi_t(e^{i\varphi}A,B)=\Phi_t(A,B)$ for every $\varphi\in\R$;
\item[(c)] for $t\ne0$, $\Phi_t(A,B)=t^2\Phi_{1/t}(B,A)$ and $R_t(A,B)=t^2R_{1/t}(B,A)$.
\end{enumerate}
\end{lemma}

\begin{proof}
(a) Since $k^2(N-a-b)=k^2s-k^2\tau=k^2s-\abs{\tr M_t}^2$, we have
$\Phi_t=k^2s+2\norm{M_t}^2-\abs{\tr M_t}^2$.  For $H=\Real M_t$ and $K=\Imag M_t$ we have
$\norm{M_t}^2=\norm H^2+\norm K^2$, since $\ip H{iK}=i\tr(HK)$ is purely imaginary, and
$\abs{\tr M_t}^2=(\tr H)^2+(\tr K)^2$ with $\tr H=\Real\tr M_t$ and $\tr K=\Imag\tr M_t$.  This gives (a).

(b) Replacing $A$ by $e^{i\varphi}A$ multiplies $AB$, $BA$ and $M_t$ by $e^{i\varphi}$, which changes
none of $N$, $a$, $b$, $\norm{M_t}$.

(c) $M_t(A,B)=t\,M_{1/t}(B,A)$, $k=t(1+\frac1t)$, and $s$ and $N-a-b$ are symmetric in $A,B$.
\end{proof}

\begin{lemma}\label{lem:dict}
Let $t\in\R$ with $D\ne0$, and put
\[
q=\frac{t^2+2t-1}{D},\qquad c=\frac{(1+t)^2}{D}.
\]
\begin{enumerate}
\item[(a)] $\Phi_t(A,B)=D\bigl(cN-f(A,B;q)\bigr)$ for all $A,B\in M_n(\C)$.
\item[(b)] $2c-1-q=\frac{2(1+t^2)}D$ and $(2c-1-q)^2=2(1+q^2)$.  Consequently, $c=c(q)$ if
$D>0$, and $c=c_-(q)$ if $D<0$.
\item[(c)] $D=\bigl(t-(1-\sqrt2)\bigr)\bigl((1+\sqrt2)-t\bigr)$, and the map $t\mapsto q$ is a
strictly increasing bijection from $(1-\sqrt2,1+\sqrt2)$ onto $\R$; it maps $(1-\sqrt2,0)$ onto
$(-\infty,-1)$, $[0,1+\sqrt2)$ onto $[-1,\infty)$, $0$ to $-1$ and $-\frac13$ to $-7$.  Its inverse is
$t=\frac{1+q}{2(c(q)-q)}$.  On $(-1-\sqrt2,1-\sqrt2)$, where $D<0$, the map $t\mapsto q$ is a strictly
increasing bijection onto $(0,\infty)$, and it maps $-\frac12$ to $7$.
\end{enumerate}
\end{lemma}

\begin{proof}
(a) Expanding $\norm{M_t}^2=a+t^2b+2t\Real\ip{AB}{BA}$ in \eqref{eq:Phi} gives
\[
\Phi_t=k^2N+(2-k^2)a+(2t^2-k^2)b+4t\Real\ip{AB}{BA},
\]
with $2-k^2=-(t^2+2t-1)$ and $2t^2-k^2=-D$.  On the other hand $Dc=k^2$, $Dq=t^2+2t-1$ and
$D(1+q)=4t$, so by \eqref{eq:f}
\[
D\bigl(cN-f\bigr)=k^2N-Db-(t^2+2t-1)a+4t\Real\ip{BA}{AB}.
\]
The two expressions agree, since $\Real\ip{BA}{AB}=\Real\ip{AB}{BA}$.

(b) We have $D(2c-1-q)=2(1+t)^2-(1+2t-t^2)-(t^2+2t-1)=2(1+t^2)$.  Since $D=(1-t^2)+2t$ and
$t^2+2t-1=2t-(1-t^2)$, we have $D^2+(t^2+2t-1)^2=2\bigl(4t^2+(1-t^2)^2\bigr)=2(1+t^2)^2$.  Hence
$D^2(2c-1-q)^2=4(1+t^2)^2=2\bigl(D^2+(t^2+2t-1)^2\bigr)=2D^2(1+q^2)$.  If $D>0$ then $2c-1-q>0$, so
$2c-1-q=\sqrt{2(1+q^2)}$, which is $c=c(q)$ by \eqref{eq:cq}.  If $D<0$ then $2c-1-q<0$, so
$2c-1-q=-\sqrt{2(1+q^2)}$, which is $c=c_-(q)$.

(c) The factorization follows from $D=2-(1-t)^2$, so $D>0$ exactly on $(1-\sqrt2,1+\sqrt2)$.
Differentiating,
\[
q'(t)=\frac{2(t+1)D+2(t-1)(t^2+2t-1)}{D^2}=\frac{4(1+t^2)}{D^2}>0 .
\]
At $t=0$ we have $q=-1$; at $t=-\frac13$ we have $D=\frac29$ and $t^2+2t-1=-\frac{14}9$, so $q=-7$.
As $t\downarrow1-\sqrt2$ the denominator $D$ tends to $0$ from above while
the numerator tends to $4-4\sqrt2<0$, so $q\to-\infty$; as $t\uparrow1+\sqrt2$ the numerator tends to
$4+4\sqrt2>0$, so $q\to+\infty$.  Hence $t\mapsto q$ maps $(1-\sqrt2,1+\sqrt2)$
bijectively and increasingly onto $\R$, with the stated images.  For the inverse, $c(q)-q=\frac{(1+t)^2-(t^2+2t-1)}D
=\frac2D$ by (b), and $1+q=\frac{4t}D$, so $\frac{1+q}{2(c(q)-q)}=t$.  On $(-1-\sqrt2,1-\sqrt2)$ we have
$D<0$ and $q'>0$; at $t=-1-\sqrt2$ the numerator $(t+1)^2-2$ vanishes, so $q=0$; as $t\uparrow1-\sqrt2$
the numerator tends to $4-4\sqrt2<0$ and $D\uparrow0$, so $q\to+\infty$; and at $t=-\frac12$,
$D=-\frac14$ and $q=7$.
\end{proof}

\begin{proposition}\label{prop:reduction}
Let $t\in\R$ and $\gamma\ge0$, and suppose that $R_t(A,B)\ge\gamma\,s(A,B)$ for all $n$ and all
$A,B\in M_n(\C)$.
\begin{enumerate}
\item[(a)] $\Phi_t(A,B)\ge\gamma\,s(A,B)$ for all $n$ and all $A,B\in M_n(\C)$.
\item[(b)] If moreover $t\in(1-\sqrt2,1+\sqrt2)$ and $q\in\R$ corresponds to $t$ as in
Lemma~\textup{\ref{lem:dict}}, then $c(q)N-f(A,B;q)\ge\frac\gamma D\,s(A,B)$ for all $n$ and all
$A,B\in M_n(\C)$; in particular \eqref{eq:conj} holds for this $q$.
\end{enumerate}
\end{proposition}

\begin{proof}
(a) Let $A,B\in M_n(\C)$.  Choose $\varphi$ with $e^{i\varphi}\tr(AB)\in\R$ and put $A'=e^{i\varphi}A$.
Then the trace $\tr M_t(A',B)=k\,e^{i\varphi}\tr(AB)$ is real, $s(A',B)=s(A,B)$, and Lemma~\ref{lem:D1}
gives
\[
\Phi_t(A,B)=\Phi_t(A',B)=R_t(A',B)+2\norm{\Imag M_t(A',B)}^2\ge R_t(A',B)\ge\gamma\,s(A,B) .
\]
(b) Since $D>0$ on $(1-\sqrt2,1+\sqrt2)$, part (a) and Lemma~\ref{lem:dict}(a),(b) give
$c(q)N-f(A,B;q)=\Phi_t(A,B)/D\ge\frac\gamma Ds(A,B)$, and $s(A,B)\ge0$ by Proposition~\ref{prop:S}.
\end{proof}

\begin{remark}\label{rem:equality-pair}
The pair in Theorem~\ref{thm:A} gives equality.  Let $A=E_{12}$ and $B=E_{11}-tE_{22}$ (padded by zeros
if $n>2$).  Then $AB=-tE_{12}$ and $BA=E_{12}$, so $M_t=0$, $a=t^2$, $b=1$ and
$N=1+t^2$ for every real $t$.  Hence $\Phi_t(A,B)=k^2(1+t^2-t^2-1)=0$, and, for $t\in(1-\sqrt2,1+\sqrt2)$,
$f(A,B;q)=c(q)N$ by Lemma~\ref{lem:dict}(a),(b).  The value of $t$ in Theorem~\ref{thm:A} is the inverse map of
Lemma~\ref{lem:dict}(c).
\end{remark}

\begin{remark}\label{rem:phase}
The phase rotation in the proof of Proposition~\ref{prop:reduction}(a) is needed, since $\Phi_t\ge R_t$
can fail when $\tr(AB)\notin\R$: for $A=\one_3$ and $B=i\one_3$ we have $M_t=i(1+t)\one_3$ and
$\Phi_t-R_t=2\norm{\Imag M_t}^2-(\Imag\tr M_t)^2=-3(1+t)^2<0$ for $t\ne-1$.
\end{remark}

\section{Exterior squares and the defect \texorpdfstring{$s$}{s}}\label{sec:exterior}
This section identifies the defect $s$ as the squared Hilbert--Schmidt norm of an operator between
exterior squares (Proposition~\ref{prop:S}) and rewrites it in the variables $X,Y$ of
Theorem~\ref{thm:B} (Lemma~\ref{lem:R}).
\subsection{Second compounds}
For $n\ge1$ let $\ext\C^n$ be the exterior square of $\C^n$, with the inner product determined by
\[
\ip{x\wedge y}{z\wedge w}=\ip xz\ip yw-\ip xw\ip yz
\]
(the inner product of $\C^n\otimes\C^n$ restricted to antisymmetric tensors, with
$x\wedge y=\frac1{\sqrt2}(x\otimes y-y\otimes x)$), so that $\{e_i\wedge e_j\}_{i<j}$ is an orthonormal basis and
$\norm{x\wedge y}^2=\norm x^2\norm y^2-\abs{\ip xy}^2$; for real $x$ and $y$, $\norm{x\wedge y}$ is the
area of the parallelogram spanned by them.  (For $n=1$ the space is $\{0\}$.)  For
$X\in M_{m\times n}(\C)$ the second compound $\Lambda^2X:\ext\C^n\to\ext\C^m$ is defined by
$\Lambda^2X(u\wedge v)=Xu\wedge Xv$; its matrix entries in the bases $e_i\wedge e_j$ are the $2\times2$
minors of $X$.  For $T_1,T_2\in M_{m\times n}(\C)$ the \emph{mixed second compound} is
\[
T_1\wedge T_2=\Lambda^2(T_1+T_2)-\Lambda^2T_1-\Lambda^2T_2,\qquad
(T_1\wedge T_2)(u\wedge v)=T_1u\wedge T_2v+T_2u\wedge T_1v .
\]
It is symmetric and bilinear in $(T_1,T_2)$, and $T\wedge T=2\Lambda^2T$.  Hilbert--Schmidt norms of
operators between exterior squares are computed in the orthonormal bases $e_i\wedge e_j$, and we write
them $\norm\cdot$ as for matrices.  We use the following standard facts, valid whenever the sizes
match.
\begin{enumerate}
\item[(C1)] $\Lambda^2(T_1T_2)=\Lambda^2T_1\,\Lambda^2T_2$ (Cauchy--Binet), since both sides send
$u\wedge v$ to $T_1T_2u\wedge T_1T_2v$.
\item[(C2)] $(\Lambda^2M)^*=\Lambda^2(M^*)$ and $(T_1\wedge T_2)^*=T_1^*\wedge T_2^*$.  The first
follows from
$\ip{Mu\wedge Mv}{z\wedge w}=\ip u{M^*z}\ip v{M^*w}-\ip u{M^*w}\ip v{M^*z}=\ip{u\wedge v}{M^*z\wedge M^*w}$,
and the second from the first by polarization.
\item[(C3)] $\tr\Lambda^2M=e_2(M)$ for square $M$.  Indeed, if $M=UTU^*$ with $U$ unitary and $T$
upper triangular, then $\Lambda^2M=\Lambda^2U\,\Lambda^2T\,(\Lambda^2U)^*$ by (C1), (C2),
$\Lambda^2U$ is unitary, and, since $Te_i\in\operatorname{span}(e_1,\dots,e_i)$, each $Te_i\wedge Te_j$,
$i<j$, is a combination of the $e_k\wedge e_l$ with $k\le i$ and $l\le j$, so $\Lambda^2T$ is triangular in
the lexicographically ordered basis with
diagonal entries $T_{ii}T_{jj}$, $i<j$.
\item[(C4)] $\norm{\Lambda^2X}^2=\tr\bigl(\Lambda^2(X^*)\,\Lambda^2X\bigr)=e_2(X^*X)$ by
(C1)--(C3), and likewise $\norm{\Lambda^2X}^2=e_2(XX^*)$.
\end{enumerate}
By (C1) and bilinearity, $\Lambda^2T\,(T_1\wedge T_2)=(TT_1)\wedge(TT_2)$ and
$(T_1\wedge T_2)\,\Lambda^2T=(T_1T)\wedge(T_2T)$.  If $\Pi$ is an orthogonal projection, so is
$\Lambda^2\Pi$, with range $\ext(\ran\Pi)$.

\subsection{The defect as a Hilbert--Schmidt norm}
For $A\in M_{m\times n}(\C)$ and $B\in M_{n\times m}(\C)$ the quantity $s(A,B)$ of \eqref{eq:s} is
defined; $AB$ is $m\times m$ and $BA$ is $n\times n$.  Both $A^*$ and $B$ are $n\times m$, so
$A^*\wedge B$ is an operator from $\ext\C^m$ to $\ext\C^n$.

\begin{proposition}\label{prop:S}
For $A\in M_{m\times n}(\C)$ and $B\in M_{n\times m}(\C)$,
\[
s(A,B)=\norm{A^*\wedge B}^2=\sum_{1\le i<j\le m}\norm{u_i\wedge b_j-u_j\wedge b_i}^2 ,
\]
where $u_i=A^*e_i\in\C^n$ \textup(the complex conjugate of the $i$-th row of $A$\textup) and
$b_j=Be_j\in\C^n$ \textup(the $j$-th column of $B$\textup).  In particular $s(A,B)\ge0$, and
$s(A,B)=\norm{B^*\wedge A}^2$.
\end{proposition}

\begin{proof}
Put $w_{ij}=u_i\wedge b_j-u_j\wedge b_i$.  By definition
$(A^*\wedge B)(e_i\wedge e_j)=A^*e_i\wedge Be_j+Be_i\wedge A^*e_j=w_{ij}$, which gives the second
expression, since $\{e_i\wedge e_j\}_{i<j}$ is an orthonormal basis of $\ext\C^m$.  As $w_{ji}=-w_{ij}$
and $w_{ii}=0$, with all sums over $1\le i,j\le m$,
\[
\norm{A^*\wedge B}^2=\frac12\sum_{i,j}\norm{w_{ij}}^2
=\sum_{i,j}\norm{u_i\wedge b_j}^2-\sum_{i,j}\Real\ip{u_i\wedge b_j}{u_j\wedge b_i} .
\]
Here $\ip{u_i}{b_j}=(AB)_{ij}$, $\ip{u_i}{u_j}=(AA^*)_{ij}$ and $\ip{b_j}{b_i}=(B^*B)_{ji}$, so
$\norm{u_i\wedge b_j}^2=\norm{u_i}^2\norm{b_j}^2-\abs{(AB)_{ij}}^2$ and
$\ip{u_i\wedge b_j}{u_j\wedge b_i}=(AA^*)_{ij}(B^*B)_{ji}-(AB)_{ii}\overline{(AB)_{jj}}$.  Summing, the two
sums are $\norm A^2\norm B^2-\norm{AB}^2$ and $\tr(AA^*B^*B)-\abs{\tr(AB)}^2=\norm{BA}^2-\abs{\tr(AB)}^2$,
whose difference is $s(A,B)$.  Finally $(A^*\wedge B)^*=A\wedge B^*=B^*\wedge A$ by (C2), and the Hilbert--Schmidt norm is invariant under taking adjoints.
\end{proof}

The inequality $s(A,B)\ge0$, that is,
$\norm{AB}^2+\norm{BA}^2\le\norm A^2\norm B^2+\abs{\tr(AB)}^2$, is the key step in \cite{Suz26}, where it
is proved by a singular value decomposition; the proofs in this paper do not depend on \cite{Suz26}.  Proposition~\ref{prop:S} identifies the difference of the
two sides; in particular, equality holds if and only if $A^*\wedge B=0$, for instance for the pair of
Remark~\ref{rem:equality-pair}.

\begin{lemma}\label{lem:R}
Let $A\in M_{m\times n}(\C)$, $B\in M_{n\times m}(\C)$, and put $X=\frac12(A+B^*)$ and
$Y=\frac12(A-B^*)$ in $M_{m\times n}(\C)$.  Then
\[
XX^*-YY^*=\Real(AB),\qquad X^*X-Y^*Y=\Real(BA),\qquad s(A,B)=4\norm{\Lambda^2X-\Lambda^2Y}^2 .
\]
Conversely, every pair $X,Y\in M_{m\times n}(\C)$ arises in this way from $A=X+Y$ and $B=(X-Y)^*$.
\end{lemma}

\begin{proof}
We have $4XX^*=AA^*+AB+B^*A^*+B^*B$ and $4YY^*=AA^*-AB-B^*A^*+B^*B$, so
$XX^*-YY^*=\frac12(AB+(AB)^*)$; the second identity is obtained in the same way.  Since $X+Y=A$ and
$X-Y=B^*$, bilinearity and symmetry of the mixed compound give
\[
B^*\wedge A=(X-Y)\wedge(X+Y)=X\wedge X-Y\wedge Y=2\Lambda^2X-2\Lambda^2Y ,
\]
and Proposition~\ref{prop:S} gives $s(A,B)=\norm{B^*\wedge A}^2=4\norm{\Lambda^2X-\Lambda^2Y}^2$.  The
last statement is clear.
\end{proof}

Thus the two forms in Theorem~\ref{thm:B}(b) are equivalent.  We shall write
\[
P=\Real(AB)=XX^*-YY^*\in M_m(\C),\qquad Q=\Real(BA)=X^*X-Y^*Y\in M_n(\C).
\]
Note that $\tr P=\tr Q=\Real\tr(AB)$, since $\tr(AB)=\tr(BA)$.

The map $A\mapsto-A$ sends $(X,Y)$ to $(-Y,-X)$ and $(P,Q)$ to $(-P,-Q)$; the map $(A,B)\mapsto(B,A)$
sends $(X,Y)$ to $(X^*,-Y^*)$ and $(P,Q)$ to $(Q,P)$.  Both leave $s$ unchanged.  On $(P,Q)$ they generate the
Klein four-group of the introduction; it permutes $P_+,P_-,Q_+,Q_-$ transitively, and the six pairs of
them form the three orbits $\{(P_+,P_-),(Q_+,Q_-)\}$, $\{(P_+,Q_+),(P_-,Q_-)\}$ and
$\{(P_+,Q_-),(P_-,Q_+)\}$.

\section{Lower bounds for the defect: proof of Theorem~\ref{thm:B}}\label{sec:B}
In the terms of the introduction, this section supplies the lower bounds for the defect $s$, by $e_2$ of
positive and negative parts, all resting on Lemma~\ref{lem:ML}.
\subsection{Two lemmas}
For Hermitian $M$ we have $\tr(M^2)=\norm M^2$, so $2e_2(M)=(\tr M)^2-\norm M^2$.  Hence, if
$\tr M\ne0$, the quotient $\phi(M)=e_2(M)/\tr M$ equals $\frac12\tr M-\norm M^2/(2\tr M)$, and a direct
computation gives, for Hermitian $F,G$ of the same size with $a=\tr F$, $b=\tr G$ and $ab(a+b)\ne0$,
\begin{equation}\label{eq:phi-id}
\phi(F+G)-\phi(F)-\phi(G)=\frac{\norm{bF-aG}^2}{2ab(a+b)} ;
\end{equation}
over the common denominator $2ab(a+b)$ the numerator is
$b(a+b)\norm F^2+a(a+b)\norm G^2-ab\norm{F+G}^2=\norm{bF-aG}^2$.
For diagonal $F,G$ with nonnegative entries this is the identity used by Marcus and Lopes in the
proof of the case $r=2$ of \cite[Theorem~1]{ML1957}, the superadditivity of $e_2/e_1$.  The same
identity gives the equality statement of Lemma~\ref{lem:ML}, which \cite[Theorem~4]{ML1957} does not
state, and Lemma~\ref{lem:M}.

\begin{lemma}[Marcus--Lopes {\cite[Theorem~4]{ML1957}}, $r=2$]\label{lem:ML}
If $F,G\in M_n(\C)$ are positive semidefinite, then $e_2(F)\ge0$ and
\[
\sqrt{e_2(F+G)}\ge\sqrt{e_2(F)}+\sqrt{e_2(G)} .
\]
If $e_2(G)>0$ and equality holds, then $F=cG$ for some $c\ge0$.
\end{lemma}

\begin{proof}
The eigenvalues of $F$ are nonnegative, so $e_2(F)\ge0$; likewise for $G$.  Put $a=\tr F$ and
$b=\tr G$.  If $a=0$ or $b=0$, then $F=0$ or $G=0$, and both statements are clear (with $c=0$ if
$F=0$).  Let $a,b>0$.  By \eqref{eq:phi-id}, $\phi(F+G)\ge\phi(F)+\phi(G)$, and $\phi(F),\phi(G)\ge0$.
By the Cauchy--Schwarz inequality in $\R^2$ for $(\sqrt a,\sqrt b)$ and
$(\sqrt{\phi(F)},\sqrt{\phi(G)})$,
\begin{align*}
e_2(F+G)&=(a+b)\,\phi(F+G)\ge(a+b)\bigl(\phi(F)+\phi(G)\bigr)\\
&\ge\bigl(\sqrt{a\phi(F)}+\sqrt{b\phi(G)}\bigr)^2=\bigl(\sqrt{e_2(F)}+\sqrt{e_2(G)}\bigr)^2 .
\end{align*}
If equality holds, then equality holds in the first inequality, so $bF=aG$ by \eqref{eq:phi-id}, that
is, $F=cG$ with $c=a/b\ge0$.
\end{proof}

Lemma~\ref{lem:ML} is a reversed Cauchy--Schwarz inequality: on the Hermitian $n\times n$ matrices, $n\ge2$,
$L(F,G)=\tr F\tr G-\tr(FG)$ is a Lorentz form of signature $(1,n^2-1)$ with $L(H,H)=2e_2(H)$ (write
$H=\frac{\tr H}n\one+H_0$ with $\tr H_0=0$; then $L(H,H)=\frac{n-1}n(\tr H)^2-\norm{H_0}^2$), and the
positive semidefinite matrices lie in its forward cone $\{\tr H\ge\norm H\}$.  Since
$e_2(F+G)=e_2(F)+e_2(G)+L(F,G)$, the inequality of Lemma~\ref{lem:ML} is $L(F,G)\ge\sqrt{L(F,F)\,L(G,G)}$.
The proof uses only $\tr F,\tr G\ge0$ and $e_2(F),e_2(G)\ge0$, that is, that $F$ and $G$ lie in the
forward cone, so the inequality holds on the whole forward cone.

\begin{lemma}\label{lem:compress}
Let $X\in M_{m\times n}(\C)$, let $\Pi$ and $\Pi'$ be orthogonal projections on $\C^m$ and $\C^n$, and
put $\cE=\Lambda^2\Pi$ and $\cE'=\Lambda^2\Pi'$.  Then $\cE$ and $\cE'$ are orthogonal projections, and
\[
\norm{\cE\,\Lambda^2X}^2=e_2(\Pi XX^*\Pi),\qquad \norm{\Lambda^2X\,\cE'}^2=e_2(\Pi'X^*X\Pi').
\]
\end{lemma}

\begin{proof}
By (C1) and (C2), $\cE^2=\Lambda^2(\Pi^2)=\cE$ and $\cE^*=\Lambda^2(\Pi^*)=\cE$, and
$\cE\,\Lambda^2X=\Lambda^2(\Pi X)$.  By (C4) applied to $\Pi X$,
$\norm{\Lambda^2(\Pi X)}^2=e_2(\Pi X(\Pi X)^*)=e_2(\Pi XX^*\Pi)$.  The second identity is proved in
the same way, with $\Lambda^2X\,\cE'=\Lambda^2(X\Pi')$ and
$\norm{\Lambda^2(X\Pi')}^2=e_2((X\Pi')^*X\Pi')$.
\end{proof}

\subsection{One-sided bounds}
Throughout this section $X,Y\in M_{m\times n}(\C)$, and
\[
P=XX^*-YY^*,\qquad Q=X^*X-Y^*Y,\qquad \cX=\Lambda^2X,\qquad \cY=\Lambda^2Y,\qquad \Delta=\cX-\cY ;
\]
these are maps from $\ext\C^n$ to $\ext\C^m$.  By Lemma~\ref{lem:R}, for $A=X+Y$ and $B=(X-Y)^*$ we
have $P=\Real(AB)$, $Q=\Real(BA)$ and $s(A,B)=4\norm\Delta^2$.

\begin{lemma}\label{lem:one-sided}
Let $\Pi$ be an orthogonal projection on $\C^m$ with $\Pi P\Pi\ge0$, and put $\cE=\Lambda^2\Pi$.  Then
\[
\norm{\cE\cX}-\norm{\cE\cY}\ \ge\ \sqrt{e_2(\Pi P\Pi)},\qquad\text{hence}\qquad
\norm\Delta\ \ge\ \norm{\cE\Delta}\ \ge\ \sqrt{e_2(\Pi P\Pi)} .
\]
Likewise, if $\Pi'$ is an orthogonal projection on $\C^n$ with $\Pi'Q\Pi'\le0$ and $\cE'=\Lambda^2\Pi'$,
then $\norm{\cY\cE'}-\norm{\cX\cE'}\ge\sqrt{e_2(-\Pi'Q\Pi')}$.
\end{lemma}

\begin{proof}
Compressing $P=XX^*-YY^*$ by $\Pi$ gives
\[
\Pi XX^*\Pi=\Pi YY^*\Pi+\Pi P\Pi ,
\]
where $\Pi YY^*\Pi\ge0$ and $\Pi P\Pi\ge0$.  Lemma~\ref{lem:ML} and Lemma~\ref{lem:compress} give
\[
\norm{\cE\cX}=\sqrt{e_2(\Pi XX^*\Pi)}\ge\sqrt{e_2(\Pi YY^*\Pi)}+\sqrt{e_2(\Pi P\Pi)}=\norm{\cE\cY}+\sqrt{e_2(\Pi P\Pi)} .
\]
Since $\cE$ is an orthogonal projection and by the triangle inequality,
$\norm\Delta\ge\norm{\cE\Delta}\ge\norm{\cE\cX}-\norm{\cE\cY}$.  For the second statement, the pair
$(Y^*,X^*)$ has $Y^*Y-X^*X=-Q$ in place of $P$, and $\Lambda^2(Y^*)=\cY^*$, $\Lambda^2(X^*)=\cX^*$ by
(C2).  The first statement for this pair gives $\norm{\cE'\cY^*}-\norm{\cE'\cX^*}\ge\sqrt{e_2(-\Pi'Q\Pi')}$,
which is the claim, since $\cE'$ is self-adjoint and the Hilbert--Schmidt norm is invariant under
adjoints.
\end{proof}

\begin{proof}[Proof of Theorem~\textup{\ref{thm:B}(a)}]
Let $\Pi$ be the spectral projection of $P$ for $(0,\infty)$, so that $\Pi P\Pi=P_+$.
Lemma~\ref{lem:one-sided} gives $\norm\Delta^2\ge e_2(P_+)$, that is, $s(A,B)\ge4e_2(\Real(AB)_+)$.
Replacing $A$ by $-A$ leaves $s$ unchanged and replaces $\Real(AB)$ and $\Real(BA)$ by their negatives,
so $s(A,B)\ge4e_2(\Real(AB)_-)$.  Since $s(B,A)=s(A,B)$ by Proposition~\ref{prop:S}, applying these two
bounds to the pair $(B,A)$ gives $s(A,B)\ge4e_2(\Real(BA)_\pm)$.
\end{proof}

In the notation of Lemma~\ref{lem:one-sided}, the bound $s\ge4e_2(Q_-)$ is also the second statement of
the lemma with $\Pi'$ the spectral projection of $Q$ for $(-\infty,0)$.  Lemma~\ref{lem:one-sided} is
not stronger than the case of spectral projections: if $\Pi P\Pi\ge0$ and $\rank\Pi=r$, the eigenvalues
of $\Pi P\Pi$ on $\ran\Pi$ are nonnegative and, by Cauchy interlacing, bounded by the $r$ largest
eigenvalues of $P$, so $e_2(\Pi P\Pi)\le e_2(P_+)$; likewise $e_2(-\Pi'Q\Pi')\le e_2(Q_-)$.  What the
proof of Theorem~\ref{thm:B}(b) and Section~\ref{sec:weighted} use is the lower bound for the
difference $\norm{\cE\cX}-\norm{\cE\cY}$, not only the one for $\norm\Delta$.

\subsection{The two-sided bound}
To add a bound on the range side to a bound on the domain side we use a lemma on $2\times2$ block
operators.

\begin{lemma}\label{lem:book}
Let $\cK_1,\cK_2$ be finite-dimensional Hilbert spaces, $\cX,\cY:\cK_2\to\cK_1$ linear maps,
$\Delta=\cX-\cY$, and $\cE$, $\cE'$ orthogonal projections on $\cK_1$ and $\cK_2$, with complements
$\cE^\perp=\one-\cE$ and $\cE'^\perp=\one-\cE'$.  Put
\[
\xi=\norm{\cE\cX}-\norm{\cE\cY},\qquad \eta=\norm{\cY\cE'}-\norm{\cX\cE'} .
\]
If $\xi\ge0$ and $\eta\ge0$, then
\[
\xi^2+\eta^2\le\norm\Delta^2-\norm{\cE^\perp\Delta\,\cE'^\perp}^2 .
\]
\end{lemma}

\begin{proof}
For an operator $Z:\cK_2\to\cK_1$ write $Z_{11}=\cE Z\cE'$, $Z_{12}=\cE Z\cE'^\perp$,
$Z_{21}=\cE^\perp Z\cE'$ and $Z_{22}=\cE^\perp Z\cE'^\perp$, so that
$\norm Z^2=\sum_{i,j}\norm{Z_{ij}}^2$.  Put $\alpha_{ij}=\norm{\cX_{ij}}$, $\beta_{ij}=\norm{\cY_{ij}}$
and $\delta_{ij}=\norm{\Delta_{ij}}$.  Then
\[
\xi=\sqrt{\alpha_{11}^2+\alpha_{12}^2}-\sqrt{\beta_{11}^2+\beta_{12}^2},\qquad
\eta=\sqrt{\beta_{11}^2+\beta_{21}^2}-\sqrt{\alpha_{11}^2+\alpha_{21}^2},
\]
and $\abs{\alpha_{ij}-\beta_{ij}}\le\delta_{ij}$ by the triangle inequality, since
$\Delta_{ij}=\cX_{ij}-\cY_{ij}$.  We use two elementary facts for nonnegative numbers: the triangle
inequality in $\R^2$,
\begin{equation}\label{eq:plane}
\Bigl|\sqrt{\rho_1^2+\rho_2^2}-\sqrt{\rho_3^2+\rho_4^2}\Bigr|\le\sqrt{(\rho_1-\rho_3)^2+(\rho_2-\rho_4)^2},
\end{equation}
and the monotonicity of $\rho\mapsto\sqrt{\rho^2+\rho'^2}$ on $[0,\infty)$.

Put $\mu=\max\{\alpha_{11},\beta_{11}\}$.  By monotonicity and \eqref{eq:plane},
\[
\xi\le\sqrt{\mu^2+\alpha_{12}^2}-\sqrt{\beta_{11}^2+\beta_{12}^2}
\le\sqrt{(\mu-\beta_{11})^2+(\alpha_{12}-\beta_{12})^2},
\]
and likewise $\eta\le\sqrt{(\mu-\alpha_{11})^2+(\beta_{21}-\alpha_{21})^2}$.  Since $\xi,\eta\ge0$ we may
square and add.  One of $\mu-\alpha_{11}$ and $\mu-\beta_{11}$ is zero, so
$(\mu-\alpha_{11})^2+(\mu-\beta_{11})^2=(\alpha_{11}-\beta_{11})^2$, and
$\xi^2+\eta^2\le\delta_{11}^2+\delta_{12}^2+\delta_{21}^2=\norm\Delta^2-\delta_{22}^2$.
\end{proof}

The hypothesis $\xi,\eta\ge0$ cannot be dropped: for $\cK_1=\cK_2=\C$, $\cX=1$, $\cY=0$ and
$\cE=\cE'=1$ we get $\xi=1$, $\eta=-1$, while $\norm\Delta^2-\delta_{22}^2=1$.  The overlap block
$\delta_{11}$ is spent only once, since one of $\mu-\alpha_{11}$ and $\mu-\beta_{11}$ vanishes.

\begin{proof}[Proof of Theorem~\textup{\ref{thm:B}(b)}]
By Lemma~\ref{lem:R} it suffices to prove the second form.  Let $\Pi$ be the spectral projection of $P$
for $(0,\infty)$ and $\Pi'$ that of $Q$ for $(-\infty,0)$, so that $\Pi P\Pi=P_+$ and
$-\Pi'Q\Pi'=Q_-$, and put $\cE=\Lambda^2\Pi$ and $\cE'=\Lambda^2\Pi'$.  Lemma~\ref{lem:one-sided},
applied once on each side, gives
\[
\xi=\norm{\cE\cX}-\norm{\cE\cY}\ge\sqrt{e_2(P_+)}\ge0,\qquad
\eta=\norm{\cY\cE'}-\norm{\cX\cE'}\ge\sqrt{e_2(Q_-)}\ge0 .
\]
Since $\xi,\eta\ge0$, Lemma~\ref{lem:book} with $\cK_1=\ext\C^m$ and
$\cK_2=\ext\C^n$ applies, and
\begin{equation}\label{eq:B-strong}
e_2(P_+)+e_2(Q_-)\le\xi^2+\eta^2\le\norm\Delta^2-\norm{\cE^\perp\Delta\,\cE'^\perp}^2\le\norm\Delta^2 .
\end{equation}
This is the second form of Theorem~\ref{thm:B}(b).  By Lemma~\ref{lem:R}, multiplying by $4$ gives
$s(A,B)\ge4e_2(\Real(AB)_+)+4e_2(\Real(BA)_-)$; the factor $4$ comes only from
$B^*\wedge A=2(\Lambda^2X-\Lambda^2Y)$.  That $4$ is best possible, for all $m,n\ge2$, is
shown in Section~\ref{subsec:signed}.
\end{proof}

\begin{remark}\label{rem:B}
Keeping the last term in \eqref{eq:B-strong} gives the slightly stronger inequality
$\norm\Delta^2\ge e_2(P_+)+e_2(Q_-)+\norm{\cE^\perp\Delta\,\cE'^\perp}^2$.
\end{remark}

\subsection{Signed combinations and sharpness}\label{subsec:signed}
The four one-sided bounds of Theorem~\ref{thm:B}(a) combine as follows.

\begin{proposition}\label{prop:M}
For $A\in M_{m\times n}(\C)$ and $B\in M_{n\times m}(\C)$, with $P=\Real(AB)$ and $Q=\Real(BA)$,
\[
s(A,B)\ \ge\ 4\max\{e_2(P_+),e_2(Q_+)\}+4\max\{e_2(P_-),e_2(Q_-)\}.
\]
\end{proposition}

\begin{proof}
It suffices to show $s\ge4e_2(Z_1)+4e_2(Z_2)$ for each of the four choices
$Z_1\in\{P_+,Q_+\}$, $Z_2\in\{P_-,Q_-\}$.  The pair $(P_+,Q_-)$ is Theorem~\ref{thm:B}(b), and the pair
$(Q_+,P_-)$ is Theorem~\ref{thm:B}(b) applied to $(B,A)$, since $s(B,A)=s(A,B)$, $\Real(BA)=Q$ and
$\Real(AB)=P$.  For $(P_+,P_-)$, let $\Pi_\pm$ be the spectral projections of $P$ for $(0,\infty)$ and
$(-\infty,0)$, and $\cE_\pm=\Lambda^2\Pi_\pm$.  Since $\cE_+\cE_-=\Lambda^2(\Pi_+\Pi_-)=0$, the ranges of
$\cE_+$ and $\cE_-$ are orthogonal and $\norm\Delta^2\ge\norm{\cE_+\Delta}^2+\norm{\cE_-\Delta}^2$.
Lemma~\ref{lem:one-sided} gives $\norm{\cE_+\Delta}^2\ge e_2(P_+)$, and, applied to the pair $(Y,X)$,
for which $P$ becomes $-P$ and $\Delta$ becomes $-\Delta$, it gives $\norm{\cE_-\Delta}^2\ge e_2(P_-)$.
Hence $s\ge4e_2(P_+)+4e_2(P_-)$.  The pair $(Q_+,Q_-)$ follows by applying this to $(B,A)$.
\end{proof}

The two remaining pairs, $(P_+,Q_+)$ and $(P_-,Q_-)$, give false inequalities: for $Y=0$ we have
$P=XX^*$ and $Q=X^*X$, so by (C4) $e_2(P_+)+e_2(Q_+)=2\norm{\Lambda^2X}^2>\norm\Delta^2$ whenever
$\rank X\ge2$, and $X=0$ with $\rank Y\ge2$ is the same example for $(P_-,Q_-)$.  In the language of the proof of Theorem~\ref{thm:B}(b), two bounds can be added when the
corresponding blocks are disjoint or, as in Lemma~\ref{lem:book}, when they have opposite signs, so that
the common corner block is used only once.

Equality holds in the second form of Theorem~\ref{thm:B}(b) whenever $XY^*=0$ and
$Y^*X=0$.  Indeed, then $\ran X\perp\ran Y$ and
$\ran X^*\perp\ran Y^*$, so $P_+=XX^*$, $Q_-=Y^*Y$ and
$\ip{\Lambda^2X}{\Lambda^2Y}=\tr\Lambda^2(X^*Y)=0$, as $X^*Y=(Y^*X)^*=0$; by (C4) both sides equal
$e_2(XX^*)+e_2(Y^*Y)$.  In particular, both sides are equal and positive for $Y=0$ and $\rank X\ge2$,
where they are $e_2(P_+)$, and for $X=0$ and $\rank Y\ge2$, where they are $e_2(Q_-)$.  Hence an inequality
$\norm{\Lambda^2X-\Lambda^2Y}^2\ge\alpha\,e_2(P_+)+\beta\,e_2(Q_-)$ for all $X,Y$ forces $\alpha\le1$
and $\beta\le1$: the constant $4$ in Theorem~\ref{thm:B}(b) is best possible for all $m,n\ge2$, and so
are the two coefficients in its second form separately.

\section{The Hermitian-part inequality}\label{sec:herm}
In the terms of the introduction, this section compares $\operatorname{exc}(\Real M_t)$ with the lower
bounds of Theorem~\ref{thm:B} for the defect; after Lemma~\ref{lem:vN} this is an inequality for
eigenvalue vectors, and for $t<0$ Lemma~\ref{lem:M}, the vector form of \eqref{eq:phi-id}, supplies the
weight $\frac k2$ in Lemma~\ref{lem:G}.

\begin{theorem}\label{thm:herm}
Let $n\ge1$, $A,B\in M_n(\C)$ and $s=s(A,B)$.
\begin{enumerate}
\item[(i)] If $t\ge0$, then $R_t(A,B)\ge\frac{(1+t)^2}2\,s$.
\item[(ii)] If $-\frac13\le t\le0$, then $R_t(A,B)\ge\frac{1+3t}2\,s$.
\item[(iii)] If $-\frac12\le t\le0$, then $R_t(A,B)\ge\frac{(1+t)(1+2t)}2\,s$; in particular
$R_t(A,B)\ge0$, that is,
\[
(1+t)^2s(A,B)+2\norm{\Real(AB+tBA)}^2\ \ge\ \bigl(\Real\tr(AB+tBA)\bigr)^2 .
\]
\end{enumerate}
For every $t\in(-1,-\frac12)$ there are real $3\times3$ matrices $A,B$ for
which the displayed inequality in \textup{(iii)} fails \textup(Proposition~\textup{\ref{prop:sharp-half}}\textup).
\end{theorem}

At $t=0$ parts (i)--(iii) give $R_0\ge\frac12s$.  Part (iii) contains (ii), since
$\frac{(1+t)(1+2t)}2=\frac{1+3t}2+t^2$ and $s\ge0$; we record (ii) because its proof uses only Theorem~\ref{thm:B}(a).

\begin{proposition}\label{prop:F}
Let $-1\le t\le-\frac12$.  For all $n$ and all $A,B\in M_n(\C)$,
\[
t^2s(A,B)+2\norm{\Real(AB+tBA)}^2\ \ge\ \bigl(\Real\tr(AB+tBA)\bigr)^2 .
\]
For $-1<t\le-\frac12$ the coefficient $t^2$ is best possible: if it is replaced by a smaller number, the
inequality fails for the matrices of Proposition~\textup{\ref{prop:sharp-half}} with a suitable
$\varepsilon>0$.
\end{proposition}

At $t=-\frac12$ we have $t^2=(1+t)^2$, so there Proposition~\ref{prop:F} and
Theorem~\ref{thm:herm}(iii) state the same inequality.  Thus for $-1\le t\le0$ the displayed inequality of
Theorem~\ref{thm:herm}(iii) holds with $\max\{(1+t)^2,t^2\}$ in place of $(1+t)^2$.
Theorem~\ref{thm:herm} and Proposition~\ref{prop:F} are proved in Section~\ref{subsec:herm-proofs}.

\subsection{Notation for vectors and three facts}
For $u\in\R^n$ let $u^+$ and $u^-$ be the entrywise positive and negative parts ($u_i^+=\max(u_i,0)$,
$u_i^-=\max(-u_i,0)$), $\sigma(u)=\sum_iu_i$ and $e_2(u)=\sum_{i<l}u_iu_l$, so that
$4e_2(u)=2\sigma(u)^2-2\norm u^2$.  For $y\in\R$ put $y_+=\max(y,0)$.  Inequalities between vectors and
$\min(\cdot,\cdot)$ are taken entrywise.  For Hermitian $Y$ let
$\lambda^\downarrow(Y)$ be the vector of eigenvalues in decreasing order; then
$e_2(Y_\pm)=e_2(\lambda^\downarrow(Y)^\pm)$, and the same holds for the eigenvalues in any order.  On
vectors with nonnegative entries, $e_2$ is nondecreasing in each entry, since
$\partial_ie_2(v)=\sigma(v)-v_i$; also $e_2$ is homogeneous of degree two.  Expanding
$e_2(v+w)=e_2(v)+e_2(w)+\sigma(v)\sigma(w)-v\cdot w$ gives, for all $v,w\in\R^n$,
\begin{equation}\label{eq:vw}
\sigma(v+w)^2-2\norm{v+w}^2=4e_2(v)+4e_2(w)-\bigl(\sigma(v)-\sigma(w)\bigr)^2-4\,v\cdot w .
\end{equation}
The left-hand side is the excess $\operatorname{exc}(\diag(v+w))$ of the introduction.

We use the von Neumann trace inequality in the following form.

\begin{lemma}\label{lem:vN}
For Hermitian $Y_1,Y_2\in M_n(\C)$, $\tr(Y_1Y_2)\le\lambda^\downarrow(Y_1)\cdot\lambda^\downarrow(Y_2)$.
\end{lemma}

\begin{proof}
Choose $c_0\ge0$ with $Y_1+c_0\one\ge0$ and $Y_2+c_0\one\ge0$, and apply von Neumann's trace
inequality \cite{Mirsky1975} to these two matrices,
whose singular values are $\lambda^\downarrow_i(Y_j)+c_0$, and expand; on both sides the terms
containing $c_0$ are $c_0(\tr Y_1+\tr Y_2)+nc_0^2$.
\end{proof}

In Section~\ref{subsec:herm-proofs} Lemma~\ref{lem:vN} is applied to $P=\Real(AB)$ and $\pm Q$,
$Q=\Real(BA)$, and this step loses nothing: the maps $(A,B)\mapsto(UA,BU^*)$, $U$ unitary, leave $s$,
$Q$ and $\tr(AB)$ unchanged and replace $P$ by $UPU^*$, and the minimum of $\norm{UPU^*+tQ}^2$ over $U$
is $\norm{\lambda^\downarrow(P)+t\mu}^2$, where, here and below, $\mu$ lists the eigenvalues of $Q$ in
decreasing order if $t\le0$ and in increasing order if $t>0$; the lower bound
$\norm{P+tQ}^2\ge\norm{\lambda^\downarrow(P)+t\mu}^2$ is Lemma~\ref{lem:vN} applied to $P$ and
$-\operatorname{sgn}(t)\,Q$, and it is attained when $U$ aligns the eigenvectors.

\begin{lemma}\label{lem:M}
For $u\in\R^m$ with $u\ge0$ and $\sigma(u)>0$, the function $\phi(u)=e_2(u)/\sigma(u)$ is
nondecreasing in each coordinate.
\end{lemma}

\begin{proof}
Let $\tau>0$ and $\sigma=\sigma(u)>0$.  Applied to the diagonal matrices with diagonals $u$ and
$\tau e_i$, \eqref{eq:phi-id} gives
\[
\phi(u+\tau e_i)-\phi(u)-\phi(\tau e_i)=\frac{\norm{\tau u-\sigma\tau e_i}^2}{2\sigma\tau(\sigma+\tau)}\ \ge\ 0 ,
\]
and $\phi(\tau e_i)=0$.  Hence $\phi(u+\tau e_i)\ge\phi(u)$; cf.\ \cite[Theorem~1]{ML1957}.
\end{proof}

\subsection{A weighted vector inequality}\label{subsec:G}
For $t<0$ the vector step is the following inequality, in which $4e_2(\lambda^+)$ and $4e_2(\mu^-)$ carry
different weights.

\begin{lemma}\label{lem:G}
Let $n\ge1$, $0\le x<1$ and $k=1-x$ \textup(so $k=1+t$ for $t=-x$\textup).  Let $\lambda,\mu\in\R^n$ with
$\sigma(\lambda)=\sigma(\mu)=r\ge0$, and put $\alpha_+=4e_2(\lambda^+)$ and $\beta_-=4e_2(\mu^-)$.  Then
\[
\Omega^{\mathrm G}(\lambda,\mu):=\frac k2\,\alpha_++x^2\beta_--k^2r^2+2\norm{\lambda-x\mu}^2\ \ge\ 0 .
\]
No ordering of the entries of $\lambda$ and $\mu$ is assumed.
\end{lemma}

\begin{proof}
\emph{(G-0)}  Appending a zero entry to both $\lambda$ and $\mu$ changes none of $\sigma$,
$\alpha_+$, $\beta_-$, $\norm{\lambda-x\mu}$; we do this once, so that the set $I_0$ in (G-2)
is nonempty, and denote the index set by $I$.

\emph{(G-1)}  Put $z=\lambda-x\mu$.  Then $\sigma(z)=kr$, so
$\Omega^{\mathrm G}=2k\,e_2(\lambda^+)+4x^2e_2(\mu^-)+2\norm z^2-\sigma(z)^2$.  Here
$\sigma(z)^2-2\norm z^2=\operatorname{exc}(\diag z)$, so $\Omega^{\mathrm G}$ is $\frac k2\alpha_++x^2\beta_-$, the
weighted terms supplied by the lower bounds for the defect, minus this excess.

\emph{(G-2) Concentrating $\mu^-$.}  Put $\nu=\mu^+$, $g=\sigma(\mu^-)\ge0$ and
$I_0=\{i\in I:\nu_i=0\}$; the index added in (G-0) lies in $I_0$.  Keep $\lambda$, $\nu$, $g$
fixed and let $\delta$ range over the simplex
$\mathcal S=\{\delta\in\R^I:\delta\ge0,\ \delta_i=0\ (i\notin I_0),\ \sigma(\delta)=g\}$, whose vertices
are $ge_j$, $j\in I_0$.  For $\delta\in\mathcal S$ the vector $\mu_\delta=\nu-\delta$ satisfies
$\mu_\delta^+=\nu$, $\mu_\delta^-=\delta$ and $\sigma(\mu_\delta)=r$, and $\mu=\mu_{\mu^-}$ with
$\mu^-\in\mathcal S$, since $\mu^-$ vanishes off $I_0$.  In
$\Omega^{\mathrm G}(\lambda,\mu_\delta)$ the vector $\delta$ enters through $4x^2e_2(\delta)=2x^2g^2-2x^2\norm\delta^2$
and through
$2\norm{\lambda-x\nu+x\delta}^2=2\norm{\lambda-x\nu}^2+4x(\lambda-x\nu)\cdot\delta+2x^2\norm\delta^2$.
The terms in $\norm\delta^2$ cancel, so
$\delta\mapsto\Omega^{\mathrm G}(\lambda,\mu_\delta)$ is affine on $\mathcal S$, and its minimum over
$\mathcal S$ is attained at a vertex: $\Omega^{\mathrm G}(\lambda,\mu)\ge\Omega^{\mathrm G}(\lambda,\nu-ge_j)$
for some $j\in I_0$ (if $g=0$, take $j$ to be the added index).  We replace $\mu$ by $\nu-ge_j$; then
$\mu^-=ge_j$, $e_2(\mu^-)=0$ and $\sigma(\mu)=r$, and $\lambda$ is unchanged.

\emph{(G-3)}  Put $J=I\setminus\{j\}$ and $z_0=z_j$.  For $i\in J$ we have $\mu_i=\nu_i\ge0$, so
$z_i=\lambda_i-x\nu_i\le\lambda_i\le\lambda_i^+$.  Put $a=\lambda^+$, $\sigma_a=\sigma(a)$, and for
$i\in J$ put $w_i=(z_i)_+$ and $v_i=(-z_i)_+$; let $\sigma_w=\sum_{i\in J}w_i$ and
$\sigma_v=\sum_{i\in J}v_i$.  Extend $w$ to $I$ by $w_j=0$.  Then:
\begin{enumerate}
\item[(i)] $0\le w_i\le a_i$ for $i\in J$;
\item[(ii)] $\Sigma:=\sigma(z)=kr=z_0+\sigma_w-\sigma_v\le z_0+\sigma_w$;
\item[(iii)] $r=\sigma(\lambda^+)-\sigma(\lambda^-)\le\sigma_a$, so $0\le\Sigma\le k\sigma_a$ (here
$r\ge0$ is used);
\item[(iv)] $\norm z^2=z_0^2+\norm w^2+\norm v^2\ge z_0^2+\norm w^2$.
\end{enumerate}
By (G-1) with $e_2(\mu^-)=0$ and (iv),
$\Omega^{\mathrm G}\ge2k\,e_2(a)+2z_0^2+2\norm w^2-\Sigma^2$.

\emph{(G-4)}  By (ii), $z_0\ge\Sigma-\sigma_w$, hence $z_0^2\ge\bigl((\Sigma-\sigma_w)_+\bigr)^2$.  Thus
$\Omega^{\mathrm G}\ge\omega(\Sigma)$, where
\[
\omega(y)=2k\,e_2(a)+2\bigl((y-\sigma_w)_+\bigr)^2+2\norm w^2-y^2\qquad(y\in\R),
\]
and by (iii) it suffices to show $\omega\ge0$ on $[0,k\sigma_a]$, with $a$ and $w$ fixed.

\emph{(G-5)}  The function $\omega$ is continuous.  On $[0,\sigma_w]$ it is a constant minus $y^2$; on
$[\sigma_w,\infty)$ it is a constant plus $(y-2\sigma_w)^2-2\sigma_w^2$.  Hence $\omega$ decreases on
$[0,2\sigma_w]$ and increases on $[2\sigma_w,\infty)$, and its minimum on $[0,k\sigma_a]$ is attained at
$y_0=2\sigma_w$ if $k\sigma_a\ge2\sigma_w$ and at $y_0=k\sigma_a$ if $k\sigma_a<2\sigma_w$.

\emph{(G-6) Case $k\sigma_a\ge2\sigma_w$.}  Here
$\omega(2\sigma_w)=2k\,e_2(a)-(2\sigma_w^2-2\norm w^2)=2k\,e_2(a)-4e_2(w)$.  If $\sigma_w=0$ then
$e_2(w)=0$ and we are done, so let $\sigma_w>0$; then $\sigma_a\ge\sigma_w>0$.  By (i) and
$w_j=0$, $0\le w\le a$.  Raising the entries of $w$ one at a time to those of $a$,
along which the sum of the entries increases and so stays positive, and
applying Lemma~\ref{lem:M} gives $e_2(w)/\sigma_w\le e_2(a)/\sigma_a$.  Since $\sigma_w\le k\sigma_a/2$,
\[
e_2(w)\le\frac{\sigma_w}{\sigma_a}e_2(a)\le\frac k2e_2(a).
\]
Hence $\omega(2\sigma_w)\ge0$.

\emph{(G-7) Case $k\sigma_a<2\sigma_w$.}  Then $\sigma_a\ge\sigma_w>\frac k2\sigma_a\ge0$, so
$\sigma_a>0$.  The value $\omega(k\sigma_a)$ is homogeneous of degree two in $(a,w)$, so we may assume
$\sigma_a=1$.  Put $\vartheta=1-\sigma_w$ and $\ell=\norm w$; then $0\le\vartheta<\frac{1+x}2$.  Using
$2k\,e_2(a)=k(1-\norm a^2)$, $k-k^2=kx$ and $k-\sigma_w=\vartheta-x$,
\[
\omega(k)=kx-k\norm a^2+2\bigl((\vartheta-x)_+\bigr)^2+2\ell^2 .
\]
The vector $d=a-w$ satisfies $d\ge0$ by (i) and $\sigma(d)=\vartheta$, so $\norm d\le\sigma(d)=\vartheta$,
and $\norm a\le\ell+\vartheta$ by the triangle inequality.  Since $2-k=1+x$,
\[
\omega(k)\ge kx-k(\ell+\vartheta)^2+2\ell^2+2\bigl((\vartheta-x)_+\bigr)^2
=(1+x)\ell^2-2k\vartheta\ell-k\vartheta^2+kx+2\bigl((\vartheta-x)_+\bigr)^2 .
\]
As a quadratic function of $\ell$, $(1+x)\ell^2-2k\vartheta\ell\ge-\frac{k^2\vartheta^2}{1+x}$, and
$-\frac{k^2\vartheta^2}{1+x}-k\vartheta^2=-\frac{k\vartheta^2(k+1+x)}{1+x}=-\frac{2k\vartheta^2}{1+x}$.  Hence
\[
\omega(k)\ge\varphi(\vartheta):=kx-\frac{2k\vartheta^2}{1+x}+2\bigl((\vartheta-x)_+\bigr)^2 .
\]
If $0\le\vartheta\le x$, then $\varphi(\vartheta)\ge kx-\frac{2kx^2}{1+x}=\frac{k^2x}{1+x}\ge0$.  If
$\vartheta\ge x$, then
\[
\varphi(\vartheta)=\frac{4x}{1+x}\Bigl(\vartheta-\frac{1+x}2\Bigr)^2\ge0 .
\]
So $\omega(k\sigma_a)\ge0$.

\emph{(G-8)}  By (G-4)--(G-7), $\Omega^{\mathrm G}\ge\omega(\Sigma)\ge\omega(y_0)\ge0$.
\end{proof}

The hypothesis $r\ge0$ is used only in (iii) of (G-3), and $x<1$ only through $k>0$.  The weight $x^2$
of $\beta_-$ is exactly what makes the dependence on $\delta$ affine in (G-2), and the weight $\frac k2$
of $\alpha_+$ is exactly what Lemma~\ref{lem:M} supplies in (G-6).  The weights are compared with $k^2$
through the identity
\begin{equation}\label{eq:F-G}
k^2=\frac k2+x^2+\frac{1-3x}2\qquad(k=1-x).
\end{equation}

\subsection{The max form for \texorpdfstring{$t\ge0$}{t>=0}}
For $t\ge0$ the vector step uses the positive parts of both vectors.

\begin{lemma}\label{lem:W}
Let $0\le u\le1$ and $\lambda,\mu\in\R^n$ with $\sigma(\lambda)=\sigma(\mu)=r\ge0$, and put
$\zeta=(1-u)\lambda+u\mu$.  Then
\[
2\max\{e_2(\lambda^+),e_2(\mu^+)\}+2\norm\zeta^2-r^2\ \ge\ 0 .
\]
No ordering of the entries is assumed.
\end{lemma}

\begin{proof}
If $r=0$ there is nothing to prove; otherwise, by homogeneity, we may assume $r=1$.  Put $a=\lambda^+$,
$b=\mu^+$ and $\eta=2\max\{e_2(a),e_2(b)\}$; then $\sigma(a)\ge1$ and $\sigma(b)\ge1$.  We show
$1-2\norm\zeta^2\le\eta$.

\emph{Step 1 (truncation).}  Put $y=(1-u)a+ub$.  Then $\zeta\le y$ and $\sigma(y)\ge1=\sigma(\zeta)$.  Choose
$h>0$ with $\sum_i\min(y_i,h)=1$ (possible since $h\mapsto\sum_i\min(y_i,h)$ is continuous and
nondecreasing, from $0$ at $h=0$ to $\sigma(y)\ge1$ for large $h$) and put $\hat\zeta=\min(y,h)$, so that $\hat\zeta\ge0$ and
$\sigma(\hat\zeta)=1$.  If $y_i>h$ then $\hat\zeta_i=h$; if $y_i\le h$ then $\hat\zeta_i=y_i$ and
$(y_i-h)(\zeta_i-y_i)\ge0$.  In both cases $\hat\zeta_i(\zeta_i-\hat\zeta_i)\ge h(\zeta_i-\hat\zeta_i)$, so
$\hat\zeta\cdot(\zeta-\hat\zeta)\ge h(\sigma(\zeta)-\sigma(\hat\zeta))=0$ and
$\norm\zeta^2=\norm{\hat\zeta}^2+\norm{\zeta-\hat\zeta}^2+2\hat\zeta\cdot(\zeta-\hat\zeta)\ge\norm{\hat\zeta}^2$.  Hence
\[
1-2\norm\zeta^2\ \le\ \Psi:=\sigma(\hat\zeta)^2-2\norm{\hat\zeta}^2\ \le\ 1 .
\]
If $\eta\ge1$ we are done, so let $\eta<1$.

\emph{Step 2 (splitting).}  For $\alpha,\beta\ge0$, $\min(\alpha+\beta,h)\le\min(\alpha,h)+\min(\beta,h)$,
so $\hat\zeta\le\min((1-u)a,h)+\min(ub,h)$ and $\Sigma_a+\Sigma_b\ge1$, where
$\Sigma_a=\sum_i\min((1-u)a_i,h)$ and $\Sigma_b=\sum_i\min(ub_i,h)$.  Hence either (W2)
$\Sigma_a\ge1-u$ and $\Sigma_b\ge u$, or (W1) $\Sigma_a<1-u$, or (W3) $\Sigma_b<u$.  The substitution
$(\lambda,\mu,u)\mapsto(\mu,\lambda,1-u)$ leaves $\zeta$, $y$, $h$ and $\eta$ unchanged and exchanges (W1) and
(W3), so it suffices to treat (W2) and (W1).  In both we write $\hat\zeta=v+w$ with $0\le v\le(1-u)a$ and
$0\le w\le ub$, and use \eqref{eq:vw}, $v\cdot w\ge0$ and the monotonicity of $e_2$.

\emph{Step 3 (case (W2)).}  Put $v^{\mathrm{hi}}=\min((1-u)a,h)$ and
$v^{\mathrm{lo}}=\hat\zeta-\min(ub,h)$.  Since $(1-u)a\le y$ and $ub\le y$, Step~2 gives
$0\le v^{\mathrm{lo}}\le v^{\mathrm{hi}}\le\hat\zeta$, and $\sigma(v^{\mathrm{hi}})=\Sigma_a\ge1-u\ge1-\Sigma_b
=\sigma(v^{\mathrm{lo}})$.  So some $v$ on the segment from $v^{\mathrm{lo}}$ to $v^{\mathrm{hi}}$ has
$\sigma(v)=1-u$; as a convex combination of the two, it lies entrywise between them.  Then $w=\hat\zeta-v$ satisfies $0\le w\le\min(ub,h)$ and $\sigma(w)=u$, and by
\eqref{eq:vw}
\[
\Psi\le4(1-u)^2e_2(a)+4u^2e_2(b)-(1-2u)^2\le\bigl(2(1-u)^2+2u^2\bigr)\eta-(1-2u)^2
=\eta-(1-2u)^2(1-\eta)\le\eta .
\]

\emph{Step 4 (case (W1)).}  Here $u<1$, since $\Sigma_a\ge0$.  Put $v=\min((1-u)a,h)$, $w=\hat\zeta-v$ and
$\varepsilon'=1-u-\sigma(v)>0$; by Step~2, $0\le w\le ub$, and $\sigma(w)=u+\varepsilon'$.  The set
$I_h=\{i:(1-u)a_i>h\}$ is nonempty, since otherwise $\sigma(v)=(1-u)\sigma(a)\ge1-u$; and $v_i=h$ for
$i\in I_h$.  Hence $\sigma(v)\ge h$, that is, $T:=h+\varepsilon'\le1-u$.

Put $h'=h/(1-u)$, $\varepsilon=\varepsilon'/(1-u)$ and $a'=v/(1-u)=\min(a,h')$, so that
$\sigma(a')=1-\varepsilon$.  The vector $a-a'\ge0$ is supported on $I_h$ and
$\sigma(a-a')=\sigma(a)-1+\varepsilon\ge\varepsilon$, so there is $\xi$ with $0\le\xi\le a-a'$ and
$\sigma(\xi)=\varepsilon$.  Then $\hat a=a'+\xi\le a$, $\sigma(\hat a)=1$, $a'\cdot\xi=h'\varepsilon$
because $a'_i=h'$ on $I_h$, and
$e_2(\hat a)=e_2(a')+e_2(\xi)+\varepsilon(1-\varepsilon-h')$.  Insert this into \eqref{eq:vw}, with
$4e_2(v)=4(1-u)^2e_2(a')$, $4e_2(w)\le4u^2e_2(b)\le2u^2\eta$ and
$\sigma(v)-\sigma(w)=1-2u-2\varepsilon'$.  Since $4(1-u)^2\varepsilon(1-\varepsilon-h')
=4\varepsilon'(1-u-\varepsilon'-h)$ and
$(1-2u-2\varepsilon')^2=(1-2u)^2-4\varepsilon'(1-2u)+4\varepsilon'^2$, the terms in $\varepsilon'$ add up
to $4\varepsilon'(h-u)$, and this gives
\begin{equation}\label{eq:caseA}
\Psi\ \le\ 4(1-u)^2e_2(\hat a)-4(1-u)^2e_2(\xi)+2u^2\eta-(1-2u)^2+4\varepsilon'(h-u) .
\end{equation}
If $h\le u$, then $e_2(\xi)\ge0$ and $2e_2(\hat a)\le2e_2(a)\le\eta$ give
$\Psi\le\eta-(1-2u)^2(1-\eta)\le\eta$.

Let $h>u$.  Then $u<h\le\sigma(v)<1-u$, so $u<\frac12$ and $1-2u^2>0$.  Since
$2e_2(\hat a)=1-\norm{\hat a}^2\le\eta$ and $2(1-u)^2=(1-2u^2)+(1-2u)^2$,
$4(1-u)^2e_2(\hat a)\le(1-2u^2)\eta+(1-2u)^2(1-\norm{\hat a}^2)$, and \eqref{eq:caseA} becomes
\[
\Psi\ \le\ \eta-(1-2u)^2\norm{\hat a}^2-4(1-u)^2e_2(\xi)+4\varepsilon'(h-u) .
\]
As $I_h\ne\emptyset$, $\norm{\hat a}^2\ge\sum_{i\in I_h}(h'+\xi_i)^2\ge h'^2+2h'\varepsilon+\norm\xi^2$;
also $2e_2(\xi)=\varepsilon^2-\norm\xi^2\ge0$ and $2(1-u)^2\ge(1-2u)^2$.  Hence
\[
(1-2u)^2\norm{\hat a}^2+4(1-u)^2e_2(\xi)\ \ge\ (1-2u)^2(h'+\varepsilon)^2
=\Bigl(\frac{(1-2u)T}{1-u}\Bigr)^2 .
\]
Finally $\frac{(1-2u)T}{1-u}-(T-u)=\frac{u(1-u-T)}{1-u}\ge0$ and $T-u=(h-u)+\varepsilon'>0$, so
$\frac{(1-2u)T}{1-u}\ge T-u>0$, both sides being positive, and the
right-hand side is at least $(T-u)^2\ge4\varepsilon'(h-u)$.  Hence $\Psi\le\eta$.
\end{proof}

Equality holds in Lemma~\ref{lem:W}, for instance, for $n=2$, $\lambda=(\alpha,1-\alpha)$ and
$\mu=(1-\gamma',\gamma')$ with $\alpha,\gamma'\ge1$ and $(1-u)\alpha+u(1-\gamma')=\frac12$, where
$\zeta=(\frac12,\frac12)$ and $e_2(\lambda^+)=e_2(\mu^+)=0$.  The condition $\sigma(\lambda)=\sigma(\mu)$
enters in Step~1 and the maximum in Steps~3 and~4.

\subsection{Proofs of Theorem~\ref{thm:herm} and Proposition~\ref{prop:F}}\label{subsec:herm-proofs}
Let $A,B\in M_n(\C)$ and $t\in\R$, and put $P=\Real(AB)$, $Q=\Real(BA)$,
$r=\Real\tr(AB)=\tr P=\tr Q$ and $k=1+t$.  Then $\Real M_t=P+tQ$ and $\Real\tr M_t=kr$, so
\begin{equation}\label{eq:Rt-PQ}
R_t=k^2(s-r^2)+2\norm{P+tQ}^2 .
\end{equation}
Replacing $A$ by $-A$ changes the signs of $P$, $Q$ and $r$, so it leaves $s$, $\norm{P+tQ}^2$ and $r^2$
unchanged; by \eqref{eq:Rt-PQ} it leaves $R_t$ unchanged, and likewise both sides of the inequality
of Proposition~\ref{prop:F}.  So we may assume $r\ge0$.  Since $\tr(PQ)$ is real,
$\norm{P+tQ}^2=\norm P^2+t^2\norm Q^2+2t\tr(PQ)$.

\begin{proof}[Proof of Theorem~\textup{\ref{thm:herm}(i)}]
Let $t\ge0$ and $u=t/k\in[0,1)$.  Then $P+tQ=k\bigl((1-u)P+uQ\bigr)$, and \eqref{eq:Rt-PQ} gives
\[
R_t-\frac{k^2}2\,s=k^2\Bigl(\frac s2-r^2+2\norm{(1-u)P+uQ}^2\Bigr).
\]
By Theorem~\ref{thm:B}(a), $\frac s2\ge2\max\{e_2(P_+),e_2(Q_+)\}$.  With $\lambda=\lambda^\downarrow(P)$
and $\mu$ the eigenvalues of $Q$ in increasing order, Lemma~\ref{lem:vN} applied to $P$ and $-Q$ gives
$\tr(PQ)\ge\lambda\cdot\mu$; since $u(1-u)\ge0$,
\[
\norm{(1-u)P+uQ}^2=(1-u)^2\norm P^2+u^2\norm Q^2+2u(1-u)\tr(PQ)\ \ge\ \norm{(1-u)\lambda+u\mu}^2 .
\]
Moreover $e_2(P_+)=e_2(\lambda^+)$, $e_2(Q_+)=e_2(\mu^+)$ and $\sigma(\lambda)=\sigma(\mu)=r\ge0$.
Hence, by Lemma~\ref{lem:W},
\[
R_t-\frac{k^2}2\,s\ \ge\ k^2\Bigl(2\max\{e_2(\lambda^+),e_2(\mu^+)\}+2\norm{(1-u)\lambda+u\mu}^2-r^2\Bigr)
\ \ge\ 0 .\qedhere
\]
\end{proof}

For $t\le0$ put $x=-t$, so that $k=1-x$ and $P+tQ=P-xQ$.  Let $\lambda=\lambda^\downarrow(P)$ and
$\mu=\lambda^\downarrow(Q)$.  For $x\ge0$, Lemma~\ref{lem:vN} gives
\begin{equation}\label{eq:vN-x}
\norm{P-xQ}^2\ge\norm\lambda^2+x^2\norm\mu^2-2x\,\lambda\cdot\mu=\norm{\lambda-x\mu}^2 ,
\end{equation}
and $e_2(P_+)=e_2(\lambda^+)$, $e_2(Q_-)=e_2(\mu^-)$, $\sigma(\lambda)=\sigma(\mu)=r\ge0$.  We write
$\alpha_+=4e_2(\lambda^+)=4e_2(P_+)$ and $\beta_-=4e_2(\mu^-)=4e_2(Q_-)$.  For $0\le x<1$,
\eqref{eq:vN-x} and Lemma~\ref{lem:G} give the vector estimate
\[
\frac k2\,\alpha_++x^2\beta_--k^2r^2+2\norm{P-xQ}^2\ \ge\ \Omega^{\mathrm G}(\lambda,\mu)\ \ge\ 0 .
\]

\begin{proof}[Proof of Theorem~\textup{\ref{thm:herm}(ii)}]
Let $0\le x\le\frac13$.  By Theorem~\ref{thm:B}(a), $s\ge\alpha_+$ and $s\ge\beta_-$.  By
\eqref{eq:F-G}, in which all three coefficients are nonnegative,
$k^2s\ge\frac k2\alpha_++x^2\beta_-+\frac{1-3x}2s$, so \eqref{eq:Rt-PQ} and the vector estimate give
$R_t-\frac{1-3x}2s\ge0$.  Finally $1-3x=1+3t$.
\end{proof}

\begin{proof}[Proof of Theorem~\textup{\ref{thm:herm}(iii)} and Proposition~\textup{\ref{prop:F}}]
For $x=1$ the inequality of Proposition~\ref{prop:F} reads $s+2\norm{\Real[A,B]}^2\ge0$, since
$\tr[A,B]=0$, and this holds since $s\ge0$.  Let $0\le x<1$ and $c_x=\max\{\frac k2,x^2\}$; since
$\frac k2-x^2=\frac12(1-2x)(1+x)$, $c_x=\frac k2$ for $x\le\frac12$ and $c_x=x^2$ for $x\ge\frac12$.  By Theorem~\ref{thm:B}(b),
$s\ge\alpha_++\beta_-$, so $c_xs\ge\frac k2\alpha_++x^2\beta_-$, and the vector estimate gives
$c_xs+2\norm{P-xQ}^2-k^2r^2\ge0$.  By \eqref{eq:Rt-PQ}, $R_t-(k^2-c_x)s$ is the left-hand side.  For $x\le\frac12$,
$k^2-c_x=k^2-\frac k2=\frac12(1-x)(1-2x)=\frac12(1+t)(1+2t)$, which is (iii); for $x\ge\frac12$,
$c_x=x^2$ and the left-hand side is that of Proposition~\ref{prop:F}.

\emph{The coefficient in Proposition~\textup{\ref{prop:F}}.}  Let $\frac12\le x<1$ and $K'<x^2$, and let $A,B$ be the matrices of
Proposition~\ref{prop:sharp-half}, for which $s=2(1-x)\varepsilon$.  Then
\[
K's+2\norm{\Real M_t}^2-(\Real\tr M_t)^2=R_t+(K'-k^2)s=2(1-x)(K'-x^2)\varepsilon+(1+x)^2\varepsilon^2 ,
\]
which is negative for $0<\varepsilon<\frac{2(1-x)(x^2-K')}{(1+x)^2}$.
\end{proof}

\begin{remark}\label{rem:exchange}
In the terms of the introduction, $c_x$ is the weight that one unit of $s$ has to carry: Theorem~\ref{thm:B}(b) gives
$s\ge\alpha_++\beta_-$, and Lemma~\ref{lem:G} needs $\alpha_+$ with weight $\frac k2$ and $\beta_-$ with
weight $x^2$, so one unit of $s$ must cover the larger of the two; indeed
$c_x(\alpha_++\beta_-)\ge\frac k2\alpha_++x^2\beta_-$ needs $c_x\ge\max\{\frac k2,x^2\}$.  The two weights cross at $x=\frac12$,
that is, at $t=-\frac12$, where $k^2-c_x$ vanishes.  For $\frac12\le x<1$ the remaining coefficient
$k^2-x^2=1-2x$ equals the limit of $R_t/s$ as $\varepsilon\to0$ for the matrices of
Proposition~\ref{prop:sharp-half}, which is why the coefficient $t^2$ of Proposition~\ref{prop:F} cannot be
lowered; for $0\le x<\frac12$ the same limit is $1-2x>\frac12(1-x)(1-2x)$, so these matrices do not show
that the coefficient in (iii) is best possible.
\end{remark}

\subsection{Sharpness}\label{subsec:sharpness}

\begin{proposition}\label{prop:sharp-half}
Let $0\le x<1$, $t=-x$, let $\psi\in(0,\frac\pi4]$ satisfy $\cos2\psi=x$, and for $\varepsilon\ge0$
let
\[
A=\begin{pmatrix}\cos\psi&-\sin\psi&0\\0&0&\sqrt\varepsilon\\0&0&0\end{pmatrix},\qquad
B=\begin{pmatrix}\cos\psi&0&0\\\sin\psi&0&0\\0&-\sqrt\varepsilon&0\end{pmatrix}.
\]
Then $s(A,B)=2(1-x)\varepsilon$ and $R_t(A,B)=2(1-x)(1-2x)\varepsilon+(1+x)^2\varepsilon^2$.  Hence $R_t(A,B)\ge0$ for all
$\varepsilon\ge0$ if $0\le x\le\frac12$, with equality for $\varepsilon=0$.  If $\frac12<x<1$, then
$R_t(A,B)<0$ exactly for $0<\varepsilon<2\varepsilon_0$, where
$\varepsilon_0=\frac{(1-x)(2x-1)}{(1+x)^2}$, and for $\varepsilon=\varepsilon_0$
\[
R_t(A,B)=-\frac{(1-x)^2(2x-1)^2}{(1+x)^2}<0 .
\]
\end{proposition}

\begin{proof}
Using $\cos^2\psi-\sin^2\psi=x$ and $\cos^2\psi+\sin^2\psi=1$ one finds
$AB=\diag(x,-\varepsilon,0)$ and
\[
BA=\begin{pmatrix}\cos^2\psi&-\cos\psi\sin\psi&0\\\cos\psi\sin\psi&-\sin^2\psi&0\\
0&0&-\varepsilon\end{pmatrix},\qquad
\Real(BA)=\diag\Bigl(\tfrac{1+x}2,-\tfrac{1-x}2,-\varepsilon\Bigr).
\]
Hence $\norm A^2=\norm B^2=1+\varepsilon$, $\norm{AB}^2=x^2+\varepsilon^2$,
$\norm{BA}^2=1+\varepsilon^2$ and $\tr(AB)=x-\varepsilon$, so
$s=(1+\varepsilon)^2+(x-\varepsilon)^2-x^2-1-2\varepsilon^2=2(1-x)\varepsilon$.  Further
$\Real M_t=\Real(AB)-x\Real(BA)=\diag\bigl(\frac{x(1-x)}2,\frac{x(1-x)}2-\varepsilon,x\varepsilon\bigr)$
and $\Real\tr M_t=(1-x)(x-\varepsilon)$.  Substitute into \eqref{eq:Rt} and expand, with $k=1-x$: the
terms without $\varepsilon$ cancel, the coefficient of $\varepsilon$ is $2k^3-2xk+2xk^2=2k(1-2x)$ and
that of $\varepsilon^2$ is $2+2x^2-k^2=(1+x)^2$.  This is the stated expression, and the value at
$\varepsilon_0$ follows.
\end{proof}

For $t\in(-1,-\frac12)$ we have $t<1-\sqrt2$ and $D<0$, so Proposition~\ref{prop:sharp-half}
concerns $R_t$ only and is not a counterexample to \eqref{eq:conj}; moreover, for these matrices
$\Phi_t=R_t+x^2(1-x^2)$ by Lemma~\ref{lem:D1}(a), and this is positive: $R_t$ is quadratic in
$\varepsilon$ and smallest at $\varepsilon_0$, and $x^2(1-x^2)>\frac{(1-x)^2(2x-1)^2}{(1+x)^2}$ is
equivalent to $x^2(1+x)^3>(1-x)(2x-1)^2$, which holds since the left-hand side exceeds $\frac{27}{32}$
and the right-hand side is less than $\frac12$ for $\frac12<x<1$.  At $t=-1$ one has
$R_{-1}=2\norm{\Real[A,B]}^2\ge0$, since $\tr[A,B]=0$, and the range $t<-1$ reduces to $-1<t<0$ through
Lemma~\ref{lem:D1}(c), under which $t\le-2$ corresponds to $-\frac12\le\frac1t<0$ and $-2<t<-1$ to
$-1<\frac1t<-\frac12$.

\begin{remark}\label{rem:V}
Lemma~\ref{lem:G} is sharp for every $x\in[0,1)$: for $\lambda=(x,0)$ and
$\mu=\bigl(\frac{1+x}2,-\frac{1-x}2\bigr)$ we have $r=x$, $e_2(\lambda^+)=e_2(\mu^-)=0$ and
$\lambda-x\mu=\bigl(\frac{x(1-x)}2,\frac{x(1-x)}2\bigr)$, so $\Omega^{\mathrm G}=-k^2x^2+x^2(1-x)^2=0$.  Up to a
zero entry, these are the eigenvalue vectors of $\Real(AB)$ and $\Real(BA)$ for the matrices of
Proposition~\ref{prop:sharp-half} with $\varepsilon=0$, for which $R_t=0$ and $s=0$; thus these
matrices give equality in Theorem~\ref{thm:herm}(ii) and (iii) for every $t$ in the respective ranges.
More generally, let $0<x<1$, $r\ge0$ and let $p\ne j$ be indices.  Substitution shows that
$\Omega^{\mathrm G}(\lambda,\mu)=0$ for $\lambda=(r+\beta)e_p-\beta e_j$ and $\mu=(r+g)e_p-ge_j$ with
$\beta\ge0$ and $g=\frac1x(\frac{kr}2+\beta)$, and for $\lambda=re_p$ and $\mu=(r+g)e_p-\delta$ with
$\delta\ge0$, $\delta_p=0$ and $\sigma(\delta)=g=\frac{kr}{2x}$.  The example above is the first family
with $\beta=0$ and $r=x$; in the first family $\lambda$ has a negative entry when $\beta>0$, and in the
second $e_2(\mu^-)>0$ is possible.
\end{remark}

\begin{remark}\label{rem:Geq}
This remark is not used in the sequel.  Let $0<x<1$.  Then $\Omega^{\mathrm G}(\lambda,\mu)=0$ if and only if $(\lambda,\mu)$ belongs to one of the
two families of Remark~\ref{rem:V}; since the indices $p\ne j$ there are arbitrary, this describes the
equality set exactly, up to a permutation of the indices (for $n=1$ only the point $\lambda=\mu=0$
occurs, which is the case $r=0$ of the second family).  For $x=0$, equality holds if and only if
$\lambda=0$ and $\sigma(\mu)=0$: with $a=\lambda^+$ and $\sigma_a=\sigma(a)\ge r\ge0$,
$\Omega^{\mathrm G}=(\sigma_a^2-r^2)+\norm a^2+2\norm{\lambda^-}^2$.
\end{remark}

\begin{proof}
The families give equality by Remark~\ref{rem:V}.  Conversely, let $0<x<1$ and
$\Omega^{\mathrm G}(\lambda,\mu)=0$, and use the notation of the proof of Lemma~\ref{lem:G}.

\emph{Step 1: $e_2(\lambda^+)=0$.}  Every inequality in (G-8) is an equality.  Case (G-7) cannot occur,
since $x>0$ and $\vartheta<\frac{1+x}2$ give $\varphi(\vartheta)>0$.  In case (G-6), if $\sigma_w=0$ then
$0=\omega(0)=2k\,e_2(a)$.  If $\sigma_w>0$ and $e_2(a)>0$, equality forces $\phi(w)=\phi(a)$ and
$\sigma_w=\frac k2\sigma_a<\sigma_a$; then $d=a-w\ge0$ has $\sigma(d)>0$, and \eqref{eq:phi-id}, applied to
the diagonal matrices with diagonals $w$ and $d$, gives
$0=\phi(d)+\norm{\sigma(d)w-\sigma_wd}^2/(2\sigma_w\sigma(d)\sigma_a)$ with $\phi(d)\ge0$.  So $d=cw$ with
$c>0$, and $\phi(a)=(1+c)\phi(w)=(1+c)\phi(a)$ gives $\phi(a)=0$, a contradiction.  Hence there is an
index $p$ with $\lambda_i\le0$ for $i\ne p$, and then $\lambda_p\ge\sigma(\lambda)=r\ge0$.

\emph{Step 2.}  Let $\nu$, $g$, $I_0$ be as in (G-2).  If $g=0$, let $j$ be the index added in (G-0); if
$g>0$, add no index and choose $j\in I_0$ with $\lambda_j=\min_{i\in I_0}\lambda_i$.  The computation in
(G-2), in which $\nu=0$ on $I_0$, gives
\[
\Omega^{\mathrm G}(\lambda,\mu)-\Omega^{\mathrm G}(\lambda,\nu-ge_j)
=4x\sum_{i\in I_0}\mu^-_i(\lambda_i-\lambda_j)\ \ge\ 0 ,
\]
so by Lemma~\ref{lem:G} both terms vanish: $\lambda_i=\lambda_j$ wherever $\mu^-_i>0$, and
$\Omega^{\mathrm G}(\lambda,\mu')=0$ for $\mu'=\nu-ge_j$.

\emph{Step 3.}  Put $z=\lambda-x\mu'$ and $T=\{p,j\}$.  Since $e_2(\lambda^+)=e_2(\mu'^-)=0$, (G-1) gives
$\Omega^{\mathrm G}(\lambda,\mu')=2\norm z^2-k^2r^2$.  For $i\notin T$ we have $z_i=\lambda_i-x\nu_i\le0$, so
$\sigma_T:=\sum_{i\in T}z_i\ge\sigma(z)=kr\ge0$, and
\[
0=\Omega^{\mathrm G}(\lambda,\mu')=\Bigl(2\sum_{i\in T}z_i^2-\sigma_T^2\Bigr)+\bigl(\sigma_T^2-k^2r^2\bigr)
+2\sum_{i\notin T}z_i^2 ,
\]
where the first term is $(z_p-z_j)^2$ if $j\ne p$ and $z_p^2$ if $j=p$.  All three terms are nonnegative,
hence zero.  If $j=p$, then $g>0$ (for $g=0$ the index $j$ is the added one, and $p$ may be taken to be an original
index, as the added entry of $\lambda$ is $0$) and $z_p=\lambda_p+xg>0$, which is impossible.  So $j\ne p$, $z_i=0$ for
$i\notin T$, and $z_p=z_j=\frac{kr}2$.  For $i\notin T$, $\lambda_i\le0\le x\nu_i$ gives
$\lambda_i=\nu_i=0$.  With $\beta=-\lambda_j\ge0$, $\sigma(\lambda)=r$ gives $\lambda=(r+\beta)e_p-\beta e_j$,
$z_j=-\beta+xg$ gives $xg=\frac{kr}2+\beta$, and $\sigma(\mu')=r$ gives $\nu=(r+g)e_p$.

\emph{Step 4.}  If $g=0$, then $\lambda_j=0$, so $\beta=0$, $r=0$ and $\lambda=\mu=0$.  If $g>0$, then
$\nu_p=r+g>0$, so $I_0$ consists of the indices other than $p$, and on $I_0$ the vector $\lambda$ equals
$-\beta$ at $j$ and $0$ elsewhere.  If $\beta>0$, Step 2 gives $\mu^-=ge_j$, so $\mu=\mu'$: the first family.
If $\beta=0$, then $\lambda=re_p$, $g=\frac{kr}{2x}$ and $\mu=(r+g)e_p-\mu^-$ with $\mu^-\ge0$ and
$\mu^-_p=0$: the second family.
\end{proof}

The argument that uses the one-sided bounds one at a time, as in the proof of
Theorem~\ref{thm:herm}(ii), does not give $R_t\ge0$ for $t<-\frac13$.  The next proposition makes this precise: the number $s$ is
replaced by a real number subject to every lower bound for $s$ in terms of $\Real(AB)$ and $\Real(BA)$
obtained above without Lemma~\ref{lem:book}.

\begin{proposition}\label{prop:threshold}
Let $0\le x<1$ and $k=1-x$.  The following are equivalent.
\begin{enumerate}
\item[(i)] $x\le\frac13$.
\item[(ii)] For all $n$, all Hermitian $P,Q\in M_n(\C)$ with $\tr P=\tr Q=r$ and every real $s$ with
$s\ge4e_2(P_+)+4e_2(P_-)$ and $s\ge4e_2(Q_+)+4e_2(Q_-)$,
\[
k^2(s-r^2)+2\norm{P-xQ}^2\ \ge\ 0 .
\]
\end{enumerate}
Moreover, if $x>\frac13$, then for $\theta=\frac{2x^2}k$, $0<\varepsilon\le2x$ and the diagonal matrices
$P=\diag(\lambda)$, $Q=\diag(\mu)$ with
\[
\lambda=(2x-\varepsilon,\ 0,\ \varepsilon,\ 0),\qquad
\mu=\Bigl(1+x+\frac{2x\varepsilon}k,\ -k,\ 0,\ -\frac{2x\varepsilon}k\Bigr),
\]
and $s=8x\varepsilon$, the hypotheses of \textup{(ii)} hold with $r=2x$, and
\[
k^2(s-r^2)+2\norm{P-xQ}^2=4\varepsilon\bigl((1+\theta+\theta^2)\varepsilon-x(3x-1)\bigr),
\]
which is negative for $0<\varepsilon<\frac{x(3x-1)}{1+\theta+\theta^2}$.
\end{proposition}

\begin{proof}
(i)$\Rightarrow$(ii).  Replacing $(P,Q)$ by $(-P,-Q)$ changes neither the hypotheses nor the
conclusion, so we may assume $r\ge0$.  The hypotheses give $s\ge4e_2(P_+)$, $s\ge4e_2(Q_-)$ and $s\ge0$,
which is all that the proof of Theorem~\ref{thm:herm}(ii) uses about $s$; that proof gives
$k^2(s-r^2)+2\norm{P-xQ}^2\ge\frac{1-3x}2s\ge0$.

(ii)$\Rightarrow$(i) and the formula.  Let $x>\frac13$ and $\lambda,\mu,s$ be as stated.  Then
$\sigma(\lambda)=2x$ and $\sigma(\mu)=1+x-k=2x$.  Since $\lambda\ge0$ and $\mu$ has one positive entry,
$e_2(\lambda^-)=e_2(\mu^+)=0$, while $4e_2(\lambda^+)=4\varepsilon(2x-\varepsilon)=8x\varepsilon-4\varepsilon^2$
and $4e_2(\mu^-)=4k\cdot\frac{2x\varepsilon}k=8x\varepsilon$; so the hypotheses of (ii) hold with
$s=8x\varepsilon$.  Next,
$\lambda-x\mu=\bigl(xk-(1+\theta)\varepsilon,\ xk,\ \varepsilon,\ \theta\varepsilon\bigr)$, so
\[
2\norm{P-xQ}^2=2\norm{\lambda-x\mu}^2=4x^2k^2-4xk(1+\theta)\varepsilon+4(1+\theta+\theta^2)\varepsilon^2 ,
\]
and, with $r^2=4x^2$,
\[
k^2(s-r^2)+2\norm{P-xQ}^2=4xk(2k-1-\theta)\varepsilon+4(1+\theta+\theta^2)\varepsilon^2 .
\]
Finally $2k-1-\theta=\frac2k\bigl(k^2-\frac k2-x^2\bigr)=\frac{1-3x}k$, which gives the formula.  For
$0<\varepsilon<\frac{x(3x-1)}{1+\theta+\theta^2}$ (note that this bound is less than $2x$) the value is
negative, so (ii) fails.
\end{proof}

The factor $1-3x$ in the proof is $2(k^2-\frac k2-x^2)$, from \eqref{eq:F-G}.  For instance, $x=\frac12$ and $\varepsilon=\frac1{24}$ give $\lambda=(\frac{23}{24},0,\frac1{24},0)$,
$\mu=(\frac{19}{12},-\frac12,0,-\frac1{12})$, $s=\frac16$ and the value $-\frac1{48}$.  In terms of $q$,
the range $\frac13<x<\sqrt2-1$ corresponds to $q<-7$ (Lemma~\ref{lem:dict}).  For $\frac13<x\le\frac12$
a triple $(P,Q,s)$ as in Proposition~\ref{prop:threshold} with negative value does not arise as
$(\Real(AB),\Real(BA),s(A,B))$ from any pair $A,B$, by \eqref{eq:Rt-PQ} and Theorem~\ref{thm:herm}(iii);
what excludes it is the two-sided bound of Theorem~\ref{thm:B}(b).

\section{Proof of Theorem~\ref{thm:A} and further consequences}\label{sec:A}
Theorem~\ref{thm:A} is the combination of Proposition~\ref{prop:reduction} and Theorem~\ref{thm:herm};
Corollary~\ref{cor:lower} uses, through Corollary~\ref{cor:Phi}, the range $D<0$ of
Lemma~\ref{lem:dict}(c), Corollary~\ref{cor:star} uses Theorem~\ref{thm:herm} and
Proposition~\ref{prop:F}, and Proposition~\ref{prop:plane} uses Theorem~\ref{thm:A}.

\begin{proof}[Proof of Theorem~\textup{\ref{thm:A}}]
Let $q\in\R$.  By Lemma~\ref{lem:dict}(c) there is a unique $t\in(1-\sqrt2,1+\sqrt2)$ corresponding to
$q$, namely $t=\frac{1+q}{2(c(q)-q)}$, and $D=1+2t-t^2>0$.
\begin{itemize}
\item If $q\ge-1$, then $t\ge0$, and Theorem~\ref{thm:herm}(i) gives $R_t\ge\frac{(1+t)^2}2s$ for all
$n$ and all $A,B$.  Proposition~\ref{prop:reduction}(b) with $\gamma=\frac{(1+t)^2}2$ gives
$c(q)N-f\ge\frac{(1+t)^2}{2D}s=\frac{c(q)}2s$, by Lemma~\ref{lem:dict}(b).
\item If $q<-1$, then $1-\sqrt2<t<0$; since $1-\sqrt2>-\frac12$, Theorem~\ref{thm:herm}(iii) gives
$R_t\ge\gamma s$ with $\gamma=\frac{(1+t)(1+2t)}2>0$, and Proposition~\ref{prop:reduction}(b)
gives $c(q)N-f\ge\frac{(1+t)(1+2t)}{2D}s$.  For $-7\le q<-1$, part (ii) in place of (iii), which
uses only Theorem~\ref{thm:B}(a), gives the coefficient $\frac{1+3t}{2D}$ in the same way.
\end{itemize}
In all cases $s\ge0$, so \eqref{eq:conj} holds.  Equality for $A=E_{12}$, $B=E_{11}-tE_{22}$ was shown in
Remark~\ref{rem:equality-pair}.  For the coefficient $\frac{c(q)}2$ when $q\ge-1$, take $A=B=\one_n$:
then $f=0$, $\norm A^2\norm B^2=n^2$ and $s=2n(n-1)$, so
$(c(q)n^2-f)/s=c(q)n/(2(n-1))\to\frac{c(q)}2$ as $n\to\infty$.
\end{proof}

\begin{corollary}\label{cor:Phi}
Let $-\frac12\le t\le0$.  Then $\Phi_t(A,B)\ge0$ for all $n$ and all $A,B\in M_n(\C)$, with equality
for $A=E_{12}$ and $B=E_{11}-tE_{22}$ when $n\ge2$.
\end{corollary}

\begin{proof}
By Theorem~\ref{thm:herm}(iii) and Proposition~\ref{prop:reduction}(a) with $\gamma=0$, $\Phi_t\ge0$.  The computation in
Remark~\ref{rem:equality-pair} gives $\Phi_t(E_{12},E_{11}-tE_{22})=0$ for every real $t$.
\end{proof}

For $1-\sqrt2<t\le0$, Corollary~\ref{cor:Phi} is \eqref{eq:conj} with $q\le-1$; for
$-\frac12\le t<1-\sqrt2$, where $D<0$, it gives the lower bounds of Corollary~\ref{cor:lower} below.
The interval in Corollary~\ref{cor:Phi} cannot be extended to $[-1,0]$, and the range of $q$ in
Corollary~\ref{cor:lower} cannot be extended to all $q>0$: Nicolas
\cite[Section~4.1]{Nic26} gives integer $3\times3$ matrices $A',B'$ with
$f(A',B';\frac12)=-\frac{329}{8080}\norm{A'}^2\norm{B'}^2<c_-(\frac12)\norm{A'}^2\norm{B'}^2$.  By the
identities $f(A,B;q)=q\,f(B,A;1/q)$ and $c_-(q)=q\,c_-(1/q)$ for $q>0$, the
lower bound then fails also at $q=2$, for the pair $(B',A')$; by Lemma~\ref{lem:dict}(a),(b) this is
$\Phi_t(B',A')<0$ for $t=\frac{1-\sqrt{10}}3\approx-0.72$, where $D<0$ and $c=c_-(2)$.

\begin{corollary}\label{cor:lower}
Let $q\ge7$ or $0\le q\le\frac17$, and put $c_-(q)=\frac12\bigl(1+q-\sqrt{2(1+q^2)}\bigr)$.  For all
$n$ and all $A,B\in M_n(\C)$,
\[
f(A,B;q)\ge c_-(q)\norm A^2\norm B^2 ,
\]
and $c_-(q)$ is sharp for $n\ge2$.  In particular,
$\Real\ip{BA}{BA-AB}\ge\frac{1-\sqrt2}2\norm A^2\norm B^2$.
\end{corollary}

\begin{proof}
Let $q\ge7$.  By Lemma~\ref{lem:dict}(c), $q=\frac{t^2+2t-1}D$ for a unique $t\in[-\frac12,1-\sqrt2)$,
where $D<0$, and $c=c_-(q)$ by Lemma~\ref{lem:dict}(b).
Corollary~\ref{cor:Phi} and Lemma~\ref{lem:dict}(a) give $D\bigl(c_-(q)N-f(A,B;q)\bigr)=\Phi_t(A,B)\ge0$,
and dividing by $D<0$ gives the inequality.  For $A=E_{12}$ and $B=E_{11}-tE_{22}$ we have $\Phi_t=0$,
hence equality.

Let $0<q\le\frac17$.  Expanding \eqref{eq:f} gives $f(A,B;q)=q\,f(B,A;\frac1q)$
\cite[Proposition~1.1]{Nic26}, and $c_-(q)=q\,c_-(\frac1q)$.  Since $\frac1q\ge7$, the first case applied
to the pair $(B,A)$ gives the inequality, with equality for $A=E_{11}-tE_{22}$ and $B=E_{12}$, where $t$
corresponds to $\frac1q$ as above.

Let $q=0$.  For fixed $A,B$ both sides of the inequality are continuous in $q$, so letting
$q\downarrow0$ in the second case gives $f(A,B;0)\ge c_-(0)\norm A^2\norm B^2$.  As $q\downarrow0$ the
number $t$ corresponding to $\frac1q$ increases to $t_0=1-\sqrt2$, so by continuity equality holds for
$A=E_{11}-t_0E_{22}$ and $B=E_{12}$.  Finally $f(A,B;0)=\Real\ip{BA}{BA-AB}$ and
$c_-(0)=\frac{1-\sqrt2}2$.
\end{proof}

If $\tr(AB)=0$, then $\Phi_t(A,B)=k^2s+2\norm{M_t}^2\ge0$ for every real $t$, by the first identity in
the proof of Lemma~\ref{lem:D1}(a) and Proposition~\ref{prop:S}.  Hence a counterexample to $\Phi_t\ge0$ must have $\tr(AB)\ne0$,
as the pair $(B',A')$ after Corollary~\ref{cor:Phi} does: $\tr(B'A')=49$.
Moreover $f(A,B;q)\ge c_-(q)\norm A^2\norm B^2$ for every $q>0$ whenever $\tr(AB)=0$, by
Lemma~\ref{lem:dict}(c) and Lemma~\ref{lem:dict}(a),(b) as in the proof of Corollary~\ref{cor:lower}.

The case $q=0$ of Corollary~\ref{cor:lower}, the sharp bound $f(A,B;0)\ge c_-(0)\norm A^2\norm B^2$,
answers in the affirmative a question raised in \cite[Open questions, item~4]{Nic26}, as Theorem~\ref{thm:A} does for
\eqref{eq:conj} with $q<-1$.

\begin{corollary}\label{cor:star}
Let $q\in\R$.  For all $n$ and all $A,B\in M_n(\C)$,
\[
\norm{AB-qBA}^2\le(1+q^2)\norm A^2\norm B^2+\frac{(1-q)^2}2\abs{\tr(AB)}^2 .
\]
\end{corollary}

\begin{proof}
Put $J=qAB+BA$; then $\tr J=(1+q)\tr(AB)$, and $J=M_q(B,A)$ in the notation of
Section~\ref{sec:reduction}, where also $N,a,b,\tau,s$ are defined.  Expanding gives
$\norm{AB-qBA}^2+\norm J^2=(1+q^2)(a+b)$, and with
$N-a-b=s-\tau$ twice the difference of the right-hand side and the left-hand side equals
\[
2(1+q^2)s+2\norm J^2-\abs{\tr J}^2=\Phi_q(B,A)+(1-q)^2s ,
\]
since $\Phi_q(B,A)=(1+q)^2s+2\norm J^2-\abs{\tr J}^2$ by the proof of Lemma~\ref{lem:D1}(a).  For $q<-1$
the inequality for $(A,B,q)$ is $q^2$ times the inequality for $(B,A,\frac1q)$, so let $q\ge-1$.  As in
the proof of Proposition~\ref{prop:reduction}(a), with $B'=e^{i\varphi}B$ for a suitable real $\varphi$,
$\Phi_q(B,A)\ge R_q(B',A)$, and the phase change changes neither $s$ nor $\abs{\tr J}$.  For $q\ge-\frac12$,
Theorem~\ref{thm:herm}(i) and~(iii) give $R_q(B',A)\ge0$; for $-1\le q\le-\frac12$, Proposition~\ref{prop:F} gives
$R_q(B',A)+\bigl(q^2-(1+q)^2\bigr)s\ge0$, and $(1-q)^2-q^2+(1+q)^2=2+q^2>0$.  Since $s\ge0$, in both
cases $\Phi_q(B,A)+(1-q)^2s\ge0$.
\end{proof}

Sharp bounds for $\norm{AB-qBA}$ are studied in \cite{CKOS22}, where
$\norm{AB-qBA}^2\le(1+q^2)\norm A^2\norm B^2$ is proved for $q>0$ when $A$ or $B$ is normal; see also
\cite{Nobori26}.  Corollary~\ref{cor:star} gives this bound for all real $q$ when $\tr(AB)=0$.

The following proposition and its proof are due to J.~Nicolas (private communication).  For $q>-1$,
Nicolas \cite[Theorem~2.2]{Nic26} shows that the nonzero equality pairs are precisely
the simultaneous unitary conjugates of zero extensions of equality pairs in $M_2(\C)$.
For $q=-1$ the common-plane conclusion fails, as shown by the pair $(E_{12},E_{31})$
in $M_3(\C)$ given after \cite[Corollary~2.3]{Nic26}.

\begin{proposition}\label{prop:plane}
Let $q<-1$ and $n\ge2$, and let $A,B\in M_n(\C)$ be nonzero with
$f(A,B;q)=c(q)\norm A^2\norm B^2$.  Then there is a two-dimensional subspace $W\subseteq\C^n$ such
that, with $\Pi_W$ the orthogonal projection onto $W$, $A=\Pi_WA\Pi_W$ and $B=\Pi_WB\Pi_W$.  In
particular $\rank A\le2$ and $\rank B\le2$; moreover $s(A,B)=0$.
\end{proposition}

\begin{proof}
Put $N=\norm A^2\norm B^2$ and $c=c(q)$.  Then $c>1$, since $2(1+q^2)-(1-q)^2=(1+q)^2>0$, and
$c-q>0$.

\emph{Step 1: $s(A,B)=0$.}  By Theorem~\ref{thm:A}, $0=cN-f(A,B;q)\ge\gamma(q)s(A,B)$ with
$\gamma(q)>0$, and $s(A,B)\ge0$ by Proposition~\ref{prop:S}.

\emph{Step 2: the defect in singular coordinates.}  Write $A=U\diag(\alpha_1,\dots,\alpha_n)V^*$ with
$U,V$ unitary and $\alpha_1\ge\dots\ge\alpha_n\ge0$, and put $C=V^*BU$.  Then
$AB=U\diag(\alpha)CU^*$ and $BA=VC\diag(\alpha)V^*$, so
$\norm{AB}^2=\sum_{i,j}\alpha_i^2\abs{C_{ij}}^2$, $\norm{BA}^2=\sum_{i,j}\alpha_j^2\abs{C_{ij}}^2$,
$N=\sum_k\alpha_k^2\sum_{i,j}\abs{C_{ij}}^2$ and $\tr(AB)=\sum_i\alpha_iC_{ii}$.  Combining
$\abs{\tr(AB)}^2$ in \eqref{eq:s} with the terms $i=j$, and grouping them in pairs $i<j$, gives
\begin{equation}\label{eq:s-svd}
s(A,B)=\sum_{i<j}\abs{\alpha_iC_{jj}+\alpha_jC_{ii}}^2
+\sum_{i\ne j}\Bigl(\sum_{k\notin\{i,j\}}\alpha_k^2\Bigr)\abs{C_{ij}}^2 .
\end{equation}
By Step 1 every term vanishes.  If $\alpha_3>0$, then for $i\ne j$ some $k\in\{1,2,3\}\setminus\{i,j\}$
has $\alpha_k>0$, so the second sum gives $C_{ij}=0$; the first sum gives
$C_{ii}/\alpha_i=-C_{jj}/\alpha_j$ whenever $\alpha_i,\alpha_j>0$, and three numbers that are pairwise
negatives of each other vanish; applying this to $i$ and two other indices $j,k$ with
$\alpha_j,\alpha_k>0$ gives $C_{ii}=0$ whenever $\alpha_i>0$; finally the term $(1,j)$ of the
first sum gives $\alpha_1C_{jj}=0$ for every $j\ge2$.  Thus $C=0$, so $B=0$, a contradiction.  Hence
$\rank A\le2$.

\emph{Step 3: a linear equation for $B$.}  For fixed $A$ define the linear map $\mathcal Q$ on
$M_n(\C)$ by
\[
\mathcal Q(Z)=c\norm A^2Z-ZAA^*-qA^*AZ+\tfrac{1+q}2\,(A^*ZA+AZA^*) .
\]
The maps $Z\mapsto ZAA^*$ and $Z\mapsto A^*AZ$ are self-adjoint for the Frobenius inner product, and
$Z\mapsto A^*ZA$ and $Z\mapsto AZA^*$ are adjoint to each other; hence $\mathcal Q$ is self-adjoint.
Since $\ip Z{ZAA^*}=\norm{ZA}^2$, $\ip Z{A^*AZ}=\norm{AZ}^2$, $\ip Z{A^*ZA}=\ip{AZ}{ZA}$ and
$\ip Z{AZA^*}=\ip{ZA}{AZ}$, \eqref{eq:f} gives $\ip Z{\mathcal Q(Z)}=c\norm A^2\norm Z^2-f(A,Z;q)$.  By
Theorem~\ref{thm:A}, $\mathcal Q\ge0$, and $\ip B{\mathcal Q(B)}=0$; hence $\mathcal Q(B)=0$ by the
Cauchy--Schwarz inequality for the positive semidefinite form $\ip Z{\mathcal Q(Z')}$, that is,
\begin{equation}\label{eq:kernel}
c\norm A^2B=BAA^*+qA^*AB-\tfrac{1+q}2\,(A^*BA+ABA^*) .
\end{equation}

\emph{Step 4: rank one.}  Let $A=\alpha_1uv^*$ with $\alpha_1>0$ and unit vectors $u,v$, let $W$ be a
two-dimensional subspace containing $u$ and $v$, and let $\Pi=\Pi_W$.  Then $A=\Pi A\Pi$,
$(\one-\Pi)A=(\one-\Pi)A^*=0$ and $A(\one-\Pi)=A^*(\one-\Pi)=0$.  Multiplying \eqref{eq:kernel}
on the left by $\one-\Pi$ and on the right by $\Pi$, then on the left by $\Pi$ and on the right by
$\one-\Pi$, then on both sides by $\one-\Pi$, and dividing by $\alpha_1^2$, gives
\[
(\one-\Pi)B\Pi\,(c\one-uu^*)=0,\qquad (c\one-q\,vv^*)\,\Pi B(\one-\Pi)=0,\qquad
c\,(\one-\Pi)B(\one-\Pi)=0 .
\]
The eigenvalues of $c\one-uu^*$ are $c$ and $c-1$, and those of $c\one-q\,vv^*$ are $c$ and $c-q$;
all are positive, so both matrices are invertible, and $B=\Pi B\Pi$.

\emph{Step 5: rank two.}  Now $\alpha_1\ge\alpha_2>0=\alpha_3=\dots=\alpha_n$.  In \eqref{eq:s-svd},
the second sum gives $C_{ij}=0$ for $i\ne j$ with $\{i,j\}\ne\{1,2\}$, and the term
$\alpha_1^2\abs{C_{ii}}^2$ of the pair $(1,i)$ in the first sum gives $C_{ii}=0$ for $i\ge3$.  Let
$\mathcal R=\ran A$ and $\mathcal R'=\ran A^*$, two-dimensional subspaces spanned by
$Ue_1,Ue_2$ and by $Ve_1,Ve_2$, with orthogonal projections $\Pi_{\mathcal R}$ and
$\Pi_{\mathcal R'}$.  Since $C_{ij}=\ip{Ve_i}{BUe_j}$, this says $B=\Pi_{\mathcal R'}B\Pi_{\mathcal R}$.
Multiplying \eqref{eq:kernel} on the left by $\one-\Pi_{\mathcal R'}$, and using
$(\one-\Pi_{\mathcal R'})B=0$ and $(\one-\Pi_{\mathcal R'})A^*=0$, gives
$(\one-\Pi_{\mathcal R'})ABA^*=0$, since $1+q\ne0$; thus $AB\,\mathcal R'\subseteq\mathcal R'$.
Multiplying on the right by $\one-\Pi_{\mathcal R}$, and using $B(\one-\Pi_{\mathcal R})=0$,
$AA^*(\one-\Pi_{\mathcal R})=0$ and $A^*(\one-\Pi_{\mathcal R})=0$, gives
$A^*BA(\one-\Pi_{\mathcal R})=0$; taking adjoints, $(\one-\Pi_{\mathcal R})A^*B^*A=0$, that is,
$(BA)^*\mathcal R\subseteq\mathcal R$.

Suppose that $\mathcal R\ne\mathcal R'$, and put $\mathcal L=\mathcal R\cap\mathcal R'$, so
$\dim\mathcal L\le1$.  Since $\ran(AB)\subseteq\mathcal R$ and
$\ran\bigl((BA)^*\bigr)=\ran(A^*B^*)\subseteq\mathcal R'$, the two invariances above show that both
$AB$ and $(BA)^*$ map $\mathcal L$ into
$\mathcal L$, and $\ran\bigl(AB(BA)^*\bigr)\subseteq AB\,\mathcal R'\subseteq\mathcal L$.  Hence
$\ip{BA}{AB}=\tr\bigl(AB(BA)^*\bigr)$ is the trace of the restriction of $AB(BA)^*$ to $\mathcal L$:
it is $0$ if $\mathcal L=\{0\}$, and otherwise the product of an eigenvalue of $AB$ and the
conjugate of an eigenvalue of $BA$.  The nonzero eigenvalues of $AB$ and $BA$ coincide and have
modulus at most $\norm{AB}$, so in both cases
$\abs{\ip{BA}{AB}}\le\norm{AB}^2$.  As $1+q<0$,
\[
f(A,B;q)\le\norm{BA}^2+q\norm{AB}^2-(1+q)\norm{AB}^2=\norm{BA}^2-\norm{AB}^2\le N<cN ,
\]
a contradiction.  So $\mathcal R=\mathcal R'=:W$, and $A=\Pi_WA\Pi_W$ and
$B=\Pi_{\mathcal R'}B\Pi_{\mathcal R}=\Pi_WB\Pi_W$.

In both cases $s(A,B)=0$ by Step 1, and $\rank B\le2$ since $B=\Pi_WB\Pi_W$.
\end{proof}

Conversely, adjoining zero blocks to an equality pair in $M_2(\C)$ gives an equality pair in
$M_n(\C)$, and by \cite[Theorem~1.6]{Nic26} a nonzero $A_2\in M_2(\C)$ with eigenvalues $\lambda,\mu$
has a nonzero equality partner if and only if $(\lambda+t\mu)(\mu+t\lambda)=0$, with $t$ as in
Theorem~\ref{thm:A}.  Proposition~\ref{prop:plane} also bears on the equality part of
\cite[Open questions, item~3]{Nic26} through \cite[Section~8]{Nic26}; we do not pursue this here.

\bigskip
\begin{center}\textsc{Part II. Hermitian pairs}\end{center}

\noindent Sections~\ref{sec:C}--\ref{sec:higher} use only Sections~\ref{sec:exterior} and~\ref{sec:B} of
Part I, together with the notation and the statements of Section~\ref{sec:intro}.

\section{Proof of Theorem~\ref{thm:C}}\label{sec:C}
Let $H,K\in M_n(\C)$ be Hermitian, $C=i[H,K]$ and $Z=H+iK$.  Proposition~\ref{prop:S} with $A=H$ and
$B=K$ gives $s(H,K)=\norm{H\wedge K}^2$, and since $\tr(HK)\in\R$ and $\norm{KH}=\norm{(HK)^*}=\norm{HK}$,
\[
s(H,K)=\norm H^2\norm K^2+(\tr HK)^2-2\norm{HK}^2 .
\]
This is the identity in Theorem~\ref{thm:C}.  By bilinearity, $\Lambda^2Z=\Lambda^2H-\Lambda^2K+i\,H\wedge
K$, and $\Lambda^2H$, $\Lambda^2K$ and $H\wedge K$ are self-adjoint by (C2).  Hence
$\Lambda^2Z-\Lambda^2(Z^*)=2i\,H\wedge K$ and
\begin{equation}\label{eq:HK-Z}
4\norm{H\wedge K}^2=\norm{\Lambda^2(Z^*)-\Lambda^2Z}^2 .
\end{equation}
Next, $Z^*Z=H^2+K^2+i[H,K]$ and $ZZ^*=H^2+K^2-i[H,K]$, so $[Z^*,Z]=2C$.

Apply the second form of Theorem~\ref{thm:B}(b) with $m=n$, $X=Z^*$ and $Y=-Z$.  Then
$\Lambda^2Y=\Lambda^2Z$, $P=Z^*Z-ZZ^*=2C$ and $Q=ZZ^*-Z^*Z=-2C$, so
$e_2(P_+)+e_2(Q_-)=2e_2(2C_+)=8e_2(C_+)$.  With \eqref{eq:HK-Z} we obtain
$4\norm{H\wedge K}^2\ge8e_2(C_+)$, which is the inequality of Theorem~\ref{thm:C}.  In the variables of
Lemma~\ref{lem:R} this choice is $A=X+Y=-2iK$ and $B=(X-Y)^*=2H$.  Thus Theorem~\ref{thm:C} is
Theorem~\ref{thm:B}(b) on the pairs fixed by the involution $(A,B)\mapsto(-A^*,B^*)$ of
$M_n(\C)\times M_n(\C)$, that is, $A$ skew-Hermitian and $B$ Hermitian, for which $\Real(BA)=-\Real(AB)$.

For the second form, note that by (C1)--(C4), using $\ip{\Lambda^2(Z^*)}{\Lambda^2Z}=\tr\bigl((\Lambda^2Z)^2\bigr)$,
\[
\norm{\Lambda^2(Z^*)-\Lambda^2Z}^2=2\norm{\Lambda^2Z}^2-2\Real\tr\bigl((\Lambda^2Z)^2\bigr)
=2e_2(Z^*Z)-2\Real e_2(Z^2).
\]
Since $e_2([Z^*,Z]_+)=e_2(2C_+)=4e_2(C_+)$, the inequality of Theorem~\ref{thm:C} for the pair $(H,K)$
reads $e_2(Z^*Z)-\Real e_2(Z^2)\ge e_2([Z^*,Z]_+)$.  Every $Z\in M_n(\C)$ is $H+iK$ for a unique
Hermitian pair.  Replacing $Z$ by $e^{i\psi}Z$ leaves $Z^*Z$ and $[Z^*,Z]$ unchanged and multiplies
$e_2(Z^2)$ by $e^{4i\psi}$; choosing $\psi$ with $e^{4i\psi}e_2(Z^2)=\abs{e_2(Z^2)}$ gives
$e_2(Z^*Z)-\abs{e_2(Z^2)}\ge e_2([Z^*,Z]_+)$.  Conversely this implies the previous inequality, since
$\Real e_2(Z^2)\le\abs{e_2(Z^2)}$. \qed

\begin{proposition}\label{prop:sharpBC}
Let $Z\in M_n(\C)$ with $Z^2=0$.  Then equality holds in both forms of Theorem~\ref{thm:C}, with both
sides of the second form equal to $e_2(Z^*Z)$.  If moreover $\rank Z\ge2$, for instance
$Z=E_{31}+E_{42}\in M_4(\C)$, this value is positive.  Consequently, for $n\ge4$, the constant $2$ in
Theorem~\ref{thm:C} is best possible; for $n=3$ see the example after the proof.
\end{proposition}

\begin{proof}
From $Z^2=0$ we get $\ran Z\subset\ker Z=(\ran Z^*)^\perp$.  The operator
$Z^*Z$ is supported on $\ran Z^*$ and $ZZ^*$ on $\ran Z$, which are
orthogonal; hence $[Z^*,Z]_+=Z^*Z$.  Also $e_2(Z^2)=0$.  So both sides of the second form of
Theorem~\ref{thm:C} equal $e_2(Z^*Z)$, and since $\Real e_2(Z^2)=\abs{e_2(Z^2)}=0$, the steps of the
equivalence above are equalities.  (For $X=Z^*$, $Y=-Z$ this is the equality case $XY^*=0$, $Y^*X=0$ of
Theorem~\ref{thm:B}(b) in Section~\ref{subsec:signed}.)  For $Z=E_{31}+E_{42}$ we have $Z^2=0$ and
$Z^*Z=E_{11}+E_{22}$, so $e_2(Z^*Z)=1$.  If the constant could be increased, the
inequality would fail at such $Z$.
\end{proof}

For $n=3$ the constant $2$ in Theorem~\ref{thm:C} is also best possible: for $Z=E_{12}+cE_{23}$ with
$0<c<1$ we have $Z^2=cE_{13}$, hence $e_2(Z^2)=0$, $e_2(Z^*Z)=c^2$ and
$[Z^*,Z]=\diag(-1,1-c^2,c^2)$, so the two sides of
the second form are $c^2$ and $c^2(1-c^2)$, whose ratio tends to $1$ as $c\to0$.  For $n=2$ the
right-hand side of Theorem~\ref{thm:C} vanishes, since $i[H,K]$ is a traceless Hermitian $2\times2$
matrix.

\begin{remark}\label{rem:SC-reading}
Since $\norm{e^{i\psi}\cF-(e^{i\psi}\cF)^*}^2=2\bigl(\norm{\cF}^2-\Real(e^{2i\psi}\tr\cF^2)\bigr)$ for an
operator $\cF$, the left-hand side $e_2(Z^*Z)-\abs{e_2(Z^2)}$ of the second form of Theorem~\ref{thm:C}
equals $\frac12\min_{\psi\in\R}\norm{e^{i\psi}\Lambda^2Z-(e^{i\psi}\Lambda^2Z)^*}^2$ and measures how far
$\Lambda^2Z$ is from being self-adjoint up to a phase; in particular, if $e^{i\psi}\Lambda^2Z$ is
self-adjoint for some $\psi$, then $[Z^*,Z]$ has at most one positive eigenvalue.  For Hermitian
$H,K$ and $C=i[H,K]$, Theorem~\ref{thm:C} for $(H,K)$ and for $(K,H)$, for which $i[K,H]=-C$ and
$(-C)_+=C_-$, gives
\[
\norm{H\wedge K}^2\ \ge\ 2\max\{e_2(C_+),e_2(C_-)\};
\]
in particular, if $H\wedge K=0$ then $\rank[H,K]\le2$.
\end{remark}

\subsection*{An uncertainty relation}
For a state $\rho$ and Hermitian $A,B\in M_d(\C)$ let $V(A)=\tr(\rho A^2)-(\tr\rho A)^2$ and
$\operatorname{Cov}(A,B)=\tr\bigl(\rho\bigl[(A-(\tr\rho A)\one)\circ(B-(\tr\rho B)\one)\bigr]\bigr)$, where
$X\circ Y=\frac12(XY+YX)$.  The
inequality
\[
V(A)V(B)-\operatorname{Cov}(A,B)^2\ \ge\ \Bigl(\tfrac12\tr\bigl\lvert\rho^{1/2}[A,B]\rho^{1/2}\bigr\rvert\Bigr)^2
\]
is \cite[(7.39), Exercise~7.15]{Hayashi2017}; it strengthens the form
$V(A)V(B)\ge\bigl(\frac12\tr\lvert\rho^{1/2}[A,B]\rho^{1/2}\rvert\bigr)^2$ due to Nagaoka
\cite[(7.28)]{Hayashi2017}.  For the maximally mixed state $\rho=\frac1d\one$ its right-hand side
is $\frac1{4d^2}\norm C_1^2$, where $C=i[A,B]$ and $\norm C_1=\tr\abs C$.

\begin{corollary}\label{cor:unc}
Let $A,B\in M_d(\C)$ be Hermitian, $\rho=\frac1d\one$, $C=i[A,B]$, and let
$\hat A=A-(\tr\rho A)\one$ and $\hat B=B-(\tr\rho B)\one$.  Put
$H=\hat A-\frac{\tr(\hat A\hat B)}{\norm{\hat B}^2}\hat B$ if $\hat B\ne0$, and $H=\hat A$ if
$\hat B=0$.  Then
\[
d^2\bigl(V(A)V(B)-\operatorname{Cov}(A,B)^2\bigr)\ \ge\ \tfrac14\norm C_1^2
+\bigl\lvert e_2(C_+)-e_2(C_-)\bigr\rvert+2\norm{H\circ\hat B}^2,
\]
and $\abs{e_2(C_+)-e_2(C_-)}=\frac12\abs{\tr(C\abs C)}$.
\end{corollary}

\begin{proof}
Replacing $A,B$ by $\hat A,\hat B$ changes neither side, and $V(A)=\frac1d\norm{\hat A}^2$,
$\operatorname{Cov}(A,B)=\frac1d\tr(\hat A\hat B)$.  If $\hat B=0$, both sides vanish.  Otherwise put
$K=\hat B$.  Then $\tr(HK)=0$, $[H,K]=[A,B]$ and
\[
\norm H^2\norm K^2=\norm{\hat A}^2\norm{\hat B}^2-\bigl(\tr\hat A\hat B\bigr)^2
=d^2\bigl(V(A)V(B)-\operatorname{Cov}(A,B)^2\bigr).
\]
Since $HK=H\circ K-\frac i2C$ with $H\circ K$ Hermitian and $iC$ skew-Hermitian, these two parts are
orthogonal for $\Real\ip\cdot\cdot$, and $\norm{HK}^2=\norm{H\circ K}^2+\frac14\norm C^2$.
The identity in Theorem~\ref{thm:C} and the last inequality of Remark~\ref{rem:SC-reading} give,
since $\tr(HK)=0$,
\[
\norm H^2\norm K^2\ \ge\ 2\norm{H\circ K}^2+\tfrac12\norm C^2+2\max\{e_2(C_+),e_2(C_-)\}.
\]
Since $\tr C=0$, we have $\tr C_+=\tr C_-=\frac12\norm C_1$, and
$\norm{C_\pm}^2=(\tr C_\pm)^2-2e_2(C_\pm)$, so
$\frac12\norm C^2=\frac14\norm C_1^2-e_2(C_+)-e_2(C_-)$.  Substituting gives the inequality.
Finally $\tr(C\abs C)=\norm{C_+}^2-\norm{C_-}^2=2e_2(C_-)-2e_2(C_+)$.
\end{proof}

The two added terms are nonnegative, so Corollary~\ref{cor:unc} sharpens \cite[(7.39)]{Hayashi2017}
for $\rho=\frac1d\one$.  For $d=2$ both vanish: $C$ has at most one positive and one negative eigenvalue,
and $H\circ K=\frac12\tr(HK)\one=0$ for traceless Hermitian $2\times2$ matrices; this agrees with the
equality in (7.39) for $d=2$ \cite[Exercise~7.16]{Hayashi2017}.  For $d\ge3$ their sum is in general
positive: for $A=E_{12}+E_{21}$ and $B=E_{23}+E_{32}$ in $M_3(\C)$, the left-hand side is $4$,
the right-hand side of (7.39) multiplied by $d^2$ is $1$, and the right-hand side of
Corollary~\ref{cor:unc} is $2$.  Corollary~\ref{cor:unc} therefore also sharpens, for
$\rho=\frac1d\one$, the bound $d^2\bigl(V(A)V(B)-\operatorname{Cov}(A,B)^2\bigr)\ge\frac12\norm C^2$
given by \cite[(MR)]{SuzI}, which is weaker there than (7.39), since
$\frac14\norm C_1^2=\frac12\norm C^2+e_2(C_+)+e_2(C_-)$.

The Jordan term can be traded for a term in the spectrum of $C$.  With $H,K$ as in the proof and
$\omega_1,\dots,\omega_d$ the eigenvalues of $HK$,
\[
\abs{\tr(C\abs C)}\ \le\ 4\norm{H\circ K}^2-4\sum_j(\Real\omega_j)^2 ,
\]
so Corollary~\ref{cor:unc} gives
\[
d^2\bigl(V(A)V(B)-\operatorname{Cov}(A,B)^2\bigr)\ \ge\ \tfrac14\norm C_1^2+\abs{\tr(C\abs C)}
+2\sum_j(\Real\omega_j)^2 ,
\]
and in particular a bound in terms of $C=i[A,B]$ alone.  To see the first inequality, put
$\Upsilon(Y)=\tr(Y\abs Y)$.  If $Y_0=\sum_j\mu_je_je_j^*$ is the diagonal part of a
Hermitian $Y=\sum_iy_iu_iu_i^*$ in an orthonormal basis $(e_j)$ and $p_{ij}=\abs{\ip{u_i}{e_j}}^2$, then
$\tr(\abs{Y_0}(Y-Y_0))=0$ gives
$\Upsilon(Y)-\Upsilon(Y_0)=\sum_{i,j}p_{ij}\bigl(y_i\abs{y_i}-\mu_j\abs{\mu_j}-2\abs{\mu_j}(y_i-\mu_j)\bigr)$, while
$\norm{Y-Y_0}^2=\sum_{i,j}p_{ij}(y_i-\mu_j)^2$; since
$\abs{\alpha\abs\alpha-\beta\abs\beta-2\abs\beta(\alpha-\beta)}=\abs{\int_\beta^\alpha2(\abs w-\abs\beta)\,dw}\le(\alpha-\beta)^2$ for real $\alpha,\beta$, we get
$\abs{\Upsilon(Y)-\Upsilon(Y_0)}\le\norm{Y-Y_0}^2$.  In a Schur basis, $HK=\diag(\omega_j)+N_0$ with
$N_0$ strictly upper triangular; then $Y=\Imag HK=-\frac12C$ has diagonal
part $Y_0=\diag(\Imag\omega_j)$, and, as $\tr N_0^2=0$,
$\norm{H\circ K}^2=\sum_j(\Real\omega_j)^2+\frac12\norm{N_0}^2$ and $\norm{Y-Y_0}^2=\frac12\norm{N_0}^2$.
The characteristic polynomial of $HK$ has real coefficients, since
$\overline{\det(z-HK)}=\det(\bar z-KH)=\det(\bar z-HK)$, so the $\Imag\omega_j$ are symmetric about $0$
and $\Upsilon(Y_0)=0$.  Hence $\frac14\abs{\Upsilon(C)}=\abs{\Upsilon(Y)}\le\frac12\norm{N_0}^2$.  The constant $1$ in
front of $\abs{\tr(C\abs C)}$ is best possible for $d\ge3$: for the standard basis $(e_j)$ of $\C^3$,
$A=e_1a^*+ae_1^*$ and $B=e_1b^*+be_1^*$ with $a=\varepsilon e_2+e_3$, $b=-i\varepsilon e_2+ie_3$ and
$0<\varepsilon<1$, the ratio of $9\bigl(V(A)V(B)-\operatorname{Cov}(A,B)^2\bigr)-\frac14\norm C_1^2$ to
$\tr(C\abs C)$ is $(1+\frac12\varepsilon^2)/(1-\varepsilon^2)$, which tends to $1$.

\section{The weighted form: proof of Theorem~\ref{thm:D}}\label{sec:weighted}
The proof of Theorem~\ref{thm:D} uses only the one-sided Lemma~\ref{lem:one-sided}, applied on the
range side, together with a splitting of the weight.
\subsection{Notation}\label{subsec:notation}
Fix $d\ge2$, a positive definite $\rho\in M_d(\C)$ and Hermitian $H,K\in M_d(\C)$.  Put
\[
\varrho=\rho^{1/2},\quad Z=H+iK,\quad \cF=\Lambda^2Z,\quad S=\Lambda^2\rho .
\]
Then $S^{1/2}=\Lambda^2\varrho$ by (C1), the eigenvalues of $S$ lie in $[\smin,\smax]$, and $S$ is
invertible.  As in Section~\ref{sec:C}, $\cF^*=\Lambda^2(Z^*)$ and
\[
\Delta_0:=\cF^*-\cF=-2i\,H\wedge K,\qquad \Delta_0^*=-\Delta_0 .
\]
Put $\Delta=S^{1/2}\Delta_0=\Lambda^2(\varrho Z^*)-\Lambda^2(\varrho Z)$; this is the operator $\Delta$
of Section~\ref{sec:B} for $X=\varrho Z^*$ and $Y=\varrho Z$.  Since $Z^*Z-ZZ^*=2i[H,K]$
(Section~\ref{sec:C}), $XX^*-YY^*=\varrho(Z^*Z-ZZ^*)\varrho=2C_\rho$ and
\[
\norm\Delta^2=4\norm{\Lambda^2\rho^{1/2}(H\wedge K)}^2,\qquad
\mathfrak g:=e_2\bigl((2C_\rho)_+\bigr)=4e_2\bigl((C_\rho)_+\bigr).
\]
Thus \eqref{eq:main} is equivalent to $\norm\Delta^2\ge(1+\kappa(\rho))\,\mathfrak g$.  Let $\Theta$ be the
spectral projection of $C_\rho$ for $(0,\infty)$, $\cL=\ran\Theta$, $p=\dim\cL$, and
$\cE=\Lambda^2\Theta$.  If $p\le1$ then $\mathfrak g=0$.  If $p\ge2$, put
$\sTheta=\norm{S^{1/2}\cE S^{1/2}}_{\mathrm{op}}$, the largest eigenvalue of $\cE S\cE$; since $\cE\ne0$ and
$S\ge\smin$, we have $0<\sTheta\le\smax$.

\begin{remark}\label{rem:LHS-s}
The left-hand side of \eqref{eq:main} is $s(\rho^{1/2}H,K\rho^{1/2})$.  Indeed, by
Proposition~\ref{prop:S} and the rules after (C4),
$s(\varrho H,K\varrho)=\norm{(H\varrho)\wedge(K\varrho)}^2=\norm{(H\wedge K)\Lambda^2\varrho}^2$, and this
equals $\norm{\Lambda^2\varrho\,(H\wedge K)}^2$ by taking adjoints, since $H\wedge K$ and $\Lambda^2\varrho$
are self-adjoint.  In terms of the vectors $H\rho^{1/2}$ and $K\rho^{1/2}$ of the GNS representation of the
positive functional $\tr(\rho\,\cdot)$, the left-hand side of \eqref{eq:main} is thus
$\norm{(H\rho^{1/2})\wedge(K\rho^{1/2})}^2$.
\end{remark}

\subsection{Proof of Theorem~\ref{thm:D}}
Applying Theorem~\ref{thm:B}(b) directly gives the constant $1$, together with a second term.

\begin{proposition}\label{prop:gamma1}
For all $d$, $\rho$ and Hermitian $H,K$,
\[
\norm{\Lambda^2\rho^{1/2}(H\wedge K)}^2\ \ge\ e_2\bigl((C_\rho)_+\bigr)+e_2\bigl((i(H\rho K-K\rho H))_+\bigr).
\]
\end{proposition}

\begin{proof}
Take $X=\varrho Z^*$ and $Y=\varrho Z$ in the second form of Theorem~\ref{thm:B}(b).  Then
$\Lambda^2X-\Lambda^2Y=\Delta$, $XX^*-YY^*=2C_\rho$, and $X^*X-Y^*Y=Z\rho Z^*-Z^*\rho Z=-N_\rho$ with
$N_\rho=Z^*\rho Z-Z\rho Z^*=2i(H\rho K-K\rho H)$.  Since $(-N_\rho)_-=(N_\rho)_+$, we get
$\norm\Delta^2\ge e_2((2C_\rho)_+)+e_2((N_\rho)_+)$.  Divide by $4$.
\end{proof}

The second term is not in general comparable to $\kappa(\rho)\,e_2((C_\rho)_+)$, so
Proposition~\ref{prop:gamma1} does not give Theorem~\ref{thm:D} directly.
Indeed, take $\rho=\diag(1,1,3)$, so that $\kappa(\rho)=1/3$.
For $Z=\sqrt2\,E_{12}+E_{23}$ we have $2C_\rho=\diag(-2,1,3)$ and
$N_\rho=\diag(-2,-1,1)$, whereas for $Z=\sqrt2\,E_{32}+E_{21}$ we have
$2C_\rho=\diag(1,1,-6)$ and $N_\rho=\diag(1,5,-2)$.
Thus $e_2((N_\rho)_+)$ is respectively smaller and larger than $\kappa(\rho)\,\mathfrak g$.

\begin{proof}[Proof of Theorem~\textup{\ref{thm:D}}]
If $p\le1$ then $\mathfrak g=0$ and there is nothing to prove, so let $p\ge2$.  We show
\begin{equation}\label{eq:main-strong}
\norm\Delta^2\ \ge\ \Bigl(1+\frac{\smin}{\sTheta}\Bigr)\,\mathfrak g ,
\end{equation}
which, divided by $4$, is the more precise statement; since $\sTheta\le\smax$ it implies
\eqref{eq:main}.

\emph{Step 1 (splitting the weight).}  Put $\Gamma=\Delta_0S^{1/2}=-\Delta^*$ and
$\cT=S^{1/2}\cE S^{1/2}/\sTheta$, so that $0\le\cT\le\one$ by the definition of $\sTheta$ and
$\norm{\cT^{1/2}\Gamma}^2=\frac1{\sTheta}\norm{\cE S^{1/2}\Gamma}^2$.  Then
\begin{equation}\label{eq:split}
\norm\Delta^2=\norm\Gamma^2=\norm{(\one-\cT)^{1/2}\Gamma}^2+\frac1{\sTheta}\norm{\cE S^{1/2}\Gamma}^2 .
\end{equation}

\emph{Step 2 (the range side).}  Lemma~\ref{lem:one-sided} with $X=\varrho Z^*$, $Y=\varrho Z$,
$P=2C_\rho$ and $\Pi=\Theta$, for which $\Theta P\Theta=(2C_\rho)_+$, gives
$\mathfrak a-\mathfrak b\ge\sqrt{\mathfrak g}$ and $\norm{\cE\Delta}\ge\sqrt{\mathfrak g}$, where
$\mathfrak a=\norm{\Lambda^2(\Theta\varrho Z^*)}$ and $\mathfrak b=\norm{\Lambda^2(\Theta\varrho Z)}$ by (C1).

\emph{Step 3 (the second term).}  Since $\Delta_0^*=-\Delta_0$, $(\cE S^{1/2}\Gamma)^*=-S^{1/2}\Gamma\cE$,
and $\Gamma\cE=-(\cE\Delta)^*$.  Since $S\ge\smin$,
\[
\norm{\cE S^{1/2}\Gamma}^2=\tr\bigl((\Gamma\cE)^*S\,\Gamma\cE\bigr)\ge\smin\norm{\Gamma\cE}^2=\smin\norm{\cE\Delta}^2\ge\smin\,\mathfrak g .
\]
Hence the second term in \eqref{eq:split} is at least $(\smin/\sTheta)\,\mathfrak g$.

\emph{Step 4 (the first term).}  Right multiplication by the projection $\cE$ does not increase the
Hilbert--Schmidt norm, and $\Gamma\cE=(\cF^*-\cF)S^{1/2}\cE$, so by the triangle inequality
\[
\norm{(\one-\cT)^{1/2}\Gamma}\ge\norm{(\one-\cT)^{1/2}\cF S^{1/2}\cE}-\norm{(\one-\cT)^{1/2}\cF^*S^{1/2}\cE}.
\]

\emph{Step 5.}  For every operator $\mathcal Z$ on $\ext\C^d$,
$\norm{(\one-\cT)^{1/2}\mathcal Z}^2=\norm{\mathcal Z}^2-\frac1{\sTheta}\norm{\cE S^{1/2}\mathcal Z}^2$.
By (C1) and (C4), $\cF S^{1/2}\cE=\Lambda^2(Z\varrho\Theta)$ and $\cF^*S^{1/2}\cE=\Lambda^2(Z^*\varrho\Theta)$
have norms $\mathfrak a$ and $\mathfrak b$, and $\cE S^{1/2}\cF^*S^{1/2}\cE=(\cE S^{1/2}\cF S^{1/2}\cE)^*$.
So the two squared norms in Step~4 are $\mathfrak a^2-\nu$ and $\mathfrak b^2-\nu$ with the same
$\nu\ge0$, and $\nu\le\mathfrak b^2$.

\emph{Step 6.}  For $\mathfrak a\ge\mathfrak b\ge0$ and $0\le\nu\le\mathfrak b^2$,
\[
\sqrt{\mathfrak a^2-\nu}-\sqrt{\mathfrak b^2-\nu}\ \ge\ \mathfrak a-\mathfrak b ,
\]
since for $\mathfrak a>\mathfrak b$ both sides are $\mathfrak a^2-\mathfrak b^2$ divided by the sum of
the two square roots, and $\sqrt{\mathfrak a^2-\nu}+\sqrt{\mathfrak b^2-\nu}\le\mathfrak a+\mathfrak b$.
By Steps 4--5 and 2, $\norm{(\one-\cT)^{1/2}\Gamma}\ge\mathfrak a-\mathfrak b\ge\sqrt{\mathfrak g}$.

\emph{Step 7.}  By \eqref{eq:split} and Steps 3 and 6, $\norm\Delta^2\ge\mathfrak g+(\smin/\sTheta)\,\mathfrak g$,
which is \eqref{eq:main-strong}.

Finally, interchanging $H$ and $K$ leaves $H\wedge K$ unchanged and replaces $C_\rho$ by $-C_\rho$, whose
positive part is $(C_\rho)_-$.
\end{proof}

The point of Step~5 is that the overlap blocks $\cE S^{1/2}\cF S^{1/2}\cE$ and
$\cE S^{1/2}\cF^*S^{1/2}\cE$ are adjoint to each other, whatever $p$ is; the proof uses that
$S=\Lambda^2\rho$ is a compound, through $S^{1/2}\cF=\Lambda^2(\varrho Z)$ in Steps 2 and 5.
For $\rho=\one$ we have $\cT=\cE$, and Steps 4--6 become the proof of Lemma~\ref{lem:book} with
$\alpha_{11}=\beta_{11}=\mu$, which is the case of a Hermitian pair in the notation of that proof.  Thus the proof above also gives another proof of Theorem~\ref{thm:C}.

\begin{remark}\label{rem:kms}
Put $H'=\rho^{1/4}H\rho^{1/4}$, $K'=\rho^{1/4}K\rho^{1/4}$ and $T=H\wedge K$, so that
$H'\wedge K'=S^{1/4}TS^{1/4}$.  Since $T$ is self-adjoint, the Cauchy--Schwarz inequality gives
$\norm{S^{1/4}TS^{1/4}}^2=\tr(S^{1/2}TS^{1/2}T)\le\norm{S^{1/2}T}^2$, so Theorem~\ref{thm:C} for $(H',K')$
gives
\[
\norm{\Lambda^2\rho^{1/2}(H\wedge K)}^2\ \ge\ 2e_2\bigl((i[H',K'])_+\bigr).
\]
Neither this bound nor \eqref{eq:main} implies the other.  For the pairs of
Proposition~\ref{prop:family}, \eqref{eq:main} is an equality, while $(H',K')$ is a pair of the same
proposition for the weight $\one$, and the right-hand side above is $2\sqrt{\kappa(\rho)}/(1+\kappa(\rho))$
times the left-hand side, a factor less than $1$ when $\kappa(\rho)<1$.  For $\rho=\diag(1,1,4)$,
$H=E_{11}+E_{23}+E_{32}$ and $K=E_{12}+E_{21}+i(E_{23}-E_{32})$, the matrix $C_\rho$ has one positive and
one negative eigenvalue, so the right-hand side of \eqref{eq:main} vanishes for both signs, while
$i[H',K']$ has two positive eigenvalues.
\end{remark}

\begin{corollary}\label{cor:M-weighted}
In the setting of Theorem~\textup{\ref{thm:D}},
$\norm{\Lambda^2\rho^{1/2}(H\wedge K)}^2\ge e_2\bigl((C_\rho)_+\bigr)+e_2\bigl((C_\rho)_-\bigr)$.
\end{corollary}

\begin{proof}
Apply the case $(P_+,P_-)$ of Proposition~\ref{prop:M} to $X=\varrho Z^*$, $Y=\varrho Z$, for which
$\Lambda^2X-\Lambda^2Y=\Delta$ and $XX^*-YY^*=2C_\rho$, and divide by $4$.  For $\rho=\one$ this is
weaker than Theorem~\ref{thm:D}, since
$2\max\{e_2((C_\rho)_+),e_2((C_\rho)_-)\}\ge e_2((C_\rho)_+)+e_2((C_\rho)_-)$.
\end{proof}

\section{Equality and sharpness of the weighted form: proof of Theorem~\ref{thm:E}}\label{sec:sharp}
Equality in Theorem~\ref{thm:D} forces four conditions, coming from the weight, from the equality
case of Lemma~\ref{lem:ML} and from the triangle inequality (Lemma~\ref{lem:eq-cond}); in $\C^3$ the
two planes they produce must meet (Proposition~\ref{prop:d3}), while for $d\ge4$ they can be orthogonal
(Propositions~\ref{prop:family} and~\ref{prop:determination}).

We keep the notation of Section~\ref{subsec:notation}.  We say that a pair $(H,K)$ \emph{attains} the
constant if $\mathfrak g>0$ and $\norm\Delta^2=(1+\kappa(\rho))\mathfrak g$.  Entries are taken in an
orthonormal basis $e_1,\dots,e_d$, $Z_{ij}=\ip{e_i}{Ze_j}$.

\subsection{Two planes and the equality conditions}
\begin{lemma}\label{lem:planes}
Let $\cL'\subset\C^d$ be a $2$-dimensional subspace and $\varepsilon$ a unit vector in $\ext\cL'$.  Then
$\smin\le\ip\varepsilon{S\varepsilon}\le\smax$.  Equality on the right holds if and only if $\cL'$ is
spanned by orthonormal eigenvectors of $\rho$ for $\lambda_{d-1}$ and $\lambda_d$, and equality on the
left if and only if $\cL'$ is spanned by orthonormal eigenvectors for $\lambda_1$ and $\lambda_2$.
\end{lemma}

\begin{proof}
If $x_1,x_2$ is an orthonormal basis of $\cL'$, then $\varepsilon$ is a unimodular multiple of
$x_1\wedge x_2$ and $\ip\varepsilon{S\varepsilon}=\ip{x_1\wedge x_2}{\rho x_1\wedge\rho x_2}=\det\rho_{\cL'}$,
where $\rho_{\cL'}$ is the compression of $\rho$ to $\cL'$, with eigenvalues $\nu_1\le\nu_2$.  By Cauchy
interlacing $\lambda_1\le\nu_1\le\lambda_{d-1}$ and $\lambda_2\le\nu_2\le\lambda_d$, which gives the
bounds.  Suppose $\nu_1\nu_2=\lambda_{d-1}\lambda_d$.  Then $\nu_1=\lambda_{d-1}$ and $\nu_2=\lambda_d$.
If $v\in\cL'$ is a unit eigenvector of $\rho_{\cL'}$ for $\nu_2$, then $\ip v{\rho v}=\lambda_d$ is the
largest eigenvalue of $\rho$, so $\rho v=\lambda_dv$.  If $u\in\cL'$ is a unit vector orthogonal to $v$,
then $u$ lies in the $\rho$-invariant subspace $v^\perp$, on which the largest eigenvalue of $\rho$ is
$\lambda_{d-1}$, and $\ip u{\rho u}=\nu_1=\lambda_{d-1}$; hence $\rho u=\lambda_{d-1}u$.  The converse is
clear, and the left-hand case is the same with the inequalities reversed.
\end{proof}

\begin{lemma}\label{lem:eq-cond}
Let $p\ge2$ and suppose that $(H,K)$ attains the constant.  Then:
\begin{enumerate}
\item[(N)] $\sTheta=\smax$;
\item[(ML)] there is $c\ge0$ with $\Theta\varrho ZZ^*\varrho\Theta=c\,(2C_\rho)_+$ and
$\Theta\varrho Z^*Z\varrho\Theta=(1+c)(2C_\rho)_+$; put $\theta=c/(1+c)\in[0,1)$;
\item[(Sa)] the range of $\Delta_0S^{1/2}\cE$ is contained in $\ker(S-\smin)$;
\item[(Sb)] $\Lambda^2(\Theta\varrho Z)=\theta\,\Lambda^2(\Theta\varrho Z^*)$, and $\Lambda^2(\Theta\varrho Z^*)\ne0$.
\end{enumerate}
\end{lemma}

\begin{proof}
Since $\mathfrak g>0$ and the proof of Theorem~\ref{thm:D} gives $\norm\Delta^2\ge(1+\smin/\sTheta)\mathfrak g$,
equality forces $\sTheta=\smax$, and then equality in both lower bounds for the two terms of
\eqref{eq:split}.  The first term: Step~6 gives $\mathfrak a-\mathfrak b=\sqrt{\mathfrak g}$, which is
equality in Lemma~\ref{lem:ML} for $F=\Theta\varrho ZZ^*\varrho\Theta$ and $G=(2C_\rho)_+$ (see the proof
of Lemma~\ref{lem:one-sided}), so $F=cG$; this is (ML).  Then
$\mathfrak a=(1+c)\sqrt{\mathfrak g}>0$ and $\mathfrak b=c\sqrt{\mathfrak g}$.  The second term: in Step~3,
$\tr((\Gamma\cE)^*(S-\smin)\Gamma\cE)=0$, so $(S-\smin)^{1/2}\Gamma\cE=0$, which is (Sa); and
$\norm{\cE\Delta}=\sqrt{\mathfrak g}=\mathfrak a-\mathfrak b$.  Writing $\mathcal G_1=\Lambda^2(\Theta\varrho Z^*)$
and $\mathcal G_2=\Lambda^2(\Theta\varrho Z)$, this says
$\norm{\mathcal G_1}=\norm{\mathcal G_1-\mathcal G_2}+\norm{\mathcal G_2}$, equality in the triangle
inequality in a Hilbert space; since $\mathcal G_1\ne0$,
$\mathcal G_2=(\norm{\mathcal G_2}/\norm{\mathcal G_1})\,\mathcal G_1=\theta\mathcal G_1$, which is (Sb).
\end{proof}

\subsection{Dimension three}
\begin{proposition}\label{prop:d3}
Let $d=3$, let $\rho$ be positive definite and let $e_1,e_2,e_3$ be an orthonormal eigenbasis,
$\rho e_j=\lambda_je_j$.
\begin{enumerate}
\item[(a)] For $0<\gamma<1$ let $Z=E_{12}+\gamma E_{23}$, $H=\frac12(Z+Z^*)$, $K=\frac1{2i}(Z-Z^*)$.  Then
\[
\norm{\Lambda^2\rho^{1/2}(H\wedge K)}^2=\frac{1+\lambda_1/\lambda_3}{1-\gamma^2}\,e_2\bigl((C_\rho)_+\bigr)>0 .
\]
\item[(b)] If $e_2((C_\rho)_+)>0$, then \eqref{eq:main} is strict.
\end{enumerate}
Consequently the best constant in \eqref{eq:main} for $d=3$ is $1+\kappa(\rho)=1+\lambda_1/\lambda_3$,
and it is not attained.
\end{proposition}

\begin{proof}
(a) We have $Ze_1=0$, $Ze_2=e_1$, $Ze_3=\gamma e_2$, so $\cF=\gamma\,(e_1\wedge e_2)(e_2\wedge e_3)^*$ and
$\Delta_0=\cF^*-\cF$.  The two terms have orthogonal ranges, so
$\norm\Delta^2=\norm{S^{1/2}\cF^*}^2+\norm{S^{1/2}\cF}^2=\gamma^2(\lambda_2\lambda_3+\lambda_1\lambda_2)$.
Moreover $Z^*Z=E_{22}+\gamma^2E_{33}$ and $ZZ^*=E_{11}+\gamma^2E_{22}$, so
$2C_\rho=\diag(-\lambda_1,(1-\gamma^2)\lambda_2,\gamma^2\lambda_3)$ and
$\mathfrak g=\gamma^2(1-\gamma^2)\lambda_2\lambda_3$.  Divide by $4$.

(b) Suppose that $(H,K)$ attains the constant.  The matrix $2i[H,K]$ is traceless, and
$2C_\rho=\varrho\,(2i[H,K])\,\varrho$ has the same inertia; so $C_\rho$ has at most two positive
eigenvalues, and as
$\mathfrak g>0$, $p=2$.  Then $\cE=\varepsilon\varepsilon^*$
for a unit $\varepsilon\in\ext\cL$, $\sTheta=\ip\varepsilon{S\varepsilon}$, and by (N) of
Lemma~\ref{lem:eq-cond} and Lemma~\ref{lem:planes}, $S\varepsilon=\smax\varepsilon$ and $\cL$ is
spanned by eigenvectors of $\rho$ for $\lambda_2$ and $\lambda_3$.  In particular $\Theta$ commutes with
$\varrho$.

\emph{Step 1.}  Since $S^{1/2}\varepsilon=\sqrt{\smax}\,\varepsilon$, (C1) gives
$\Lambda^2(\Theta\varrho Z)=\cE S^{1/2}\cF=\sqrt{\smax}\,\varepsilon(\cF^*\varepsilon)^*$ and
$\Lambda^2(\Theta\varrho Z^*)=\sqrt{\smax}\,\varepsilon(\cF\varepsilon)^*$.  By (Sb),
$\cF^*\varepsilon=\theta\cF\varepsilon$ and $\cF\varepsilon\ne0$.

\emph{Step 2.}  $\ip\varepsilon{\cF\varepsilon}=0$: indeed
$\overline{\ip\varepsilon{\cF\varepsilon}}=\ip\varepsilon{\cF^*\varepsilon}=\theta\ip\varepsilon{\cF\varepsilon}$
and $\theta<1$.

\emph{Step 3.}  $\Delta_0S^{1/2}\cE=\sqrt{\smax}\,(\theta-1)\cF\varepsilon\,\varepsilon^*$, so by (Sa),
$\cF\varepsilon\in\ker(S-\smin)$.  Also $\cF\varepsilon=Zx_1\wedge Zx_2$ for an orthonormal basis $x_1,x_2$
of $\cL$, and $\cF\varepsilon\ne0$ by Step~1; so $\cL'=Z\cL$ is a plane and $\cF\varepsilon=f\,\omega$ with
$f\ne0$ and $\omega$ a unit vector in $\ext\cL'$.  Since $\ip\omega{S\omega}=\smin$,
Lemma~\ref{lem:planes} shows that $\cL'$ is spanned by eigenvectors of $\rho$ for $\lambda_1$ and
$\lambda_2$; thus $\cL'$, like $\cL$, is $\rho$-invariant.  By Step~2, $\ip\varepsilon\omega=0$, so
$\cL'\ne\cL$, and since $d=3$, $\cL\cap\cL'$ is a $\rho$-invariant line.  Take a unit vector $e_2$ in it
and unit vectors $e_3\in\cL$ and $e_1\in\cL'$ orthogonal to $e_2$; these are eigenvectors of $\rho$, as
$\rho$ is self-adjoint.  Now $\varepsilon$ and $\omega$ are unimodular multiples of $e_2\wedge e_3$ and
$e_1\wedge e_2$, so $0=\ip{e_2\wedge e_3}{e_1\wedge e_2}=-\ip{e_3}{e_1}$, and $e_1,e_2,e_3$ is an
orthonormal eigenbasis.  Since $\rho$ has the eigenvalues $\lambda_2,\lambda_3$ on $\cL$ and
$\lambda_1,\lambda_2$ on $\cL'$, the remaining eigenvectors $e_1\perp\cL$ and $e_3\perp\cL'$ have the
eigenvalues $\lambda_1$ and $\lambda_3$, and then $\rho e_2=\lambda_2e_2$.  From now on we use this
eigenbasis (statement (b) does not depend on the choice); after unimodular factors,
$\varepsilon=e_2\wedge e_3$ and $\cF\varepsilon=f\,e_1\wedge e_2$ with $f\ne0$.

\emph{Step 4.}  From $Ze_2\wedge Ze_3=f\,e_1\wedge e_2\ne0$ we get $\spn\{Ze_2,Ze_3\}=\spn\{e_1,e_2\}$, so
$Z_{32}=Z_{33}=0$.

\emph{Step 5.}  If $\theta=0$, then $c=0$ and $\Theta\varrho ZZ^*\varrho\Theta=0$, so $Z^*\varrho\Theta=0$; as
$\Theta$ commutes with the invertible $\varrho$, $Z^*e_2=Z^*e_3=0$, that is, the second and third rows of
$Z$ vanish.  Then $Ze_2,Ze_3\in\C e_1$ and $\cF\varepsilon=0$, a contradiction.  So $\theta>0$.

\emph{Step 6.}  By Step~1, $Z^*e_2\wedge Z^*e_3=\cF^*\varepsilon=\theta f\,e_1\wedge e_2\ne0$, so
$\spn\{Z^*e_2,Z^*e_3\}=\spn\{e_1,e_2\}$, and $Z_{23}=Z_{33}=0$.

\emph{Step 7.}  Using Steps 4 and 6,
\[
f=\ip{e_1\wedge e_2}{Ze_2\wedge Ze_3}=Z_{12}Z_{23}-Z_{13}Z_{22}=-Z_{13}Z_{22},
\]
\[
\theta f=\ip{e_1\wedge e_2}{Z^*e_2\wedge Z^*e_3}=\overline{Z_{21}Z_{32}-Z_{31}Z_{22}}=-\overline{Z_{31}Z_{22}} .
\]
Since $f\ne0$, $Z_{13}Z_{22}\ne0$ and $\abs{Z_{31}}=\theta\abs{Z_{13}}$.

\emph{Step 8.}  Comparing the two identities in (ML) gives
$c\,\Theta\varrho Z^*Z\varrho\Theta=(1+c)\,\Theta\varrho ZZ^*\varrho\Theta$.  Take the $(3,3)$ entry, using
$\varrho\Theta e_3=\sqrt{\lambda_3}e_3$: $c\norm{Ze_3}^2=(1+c)\norm{Z^*e_3}^2$.  By Steps 4 and 6,
$\norm{Ze_3}^2=\abs{Z_{13}}^2$ and $\norm{Z^*e_3}^2=\abs{Z_{31}}^2$, so $\abs{Z_{31}}^2=\theta\abs{Z_{13}}^2$.

\emph{Step 9.}  Steps 7 and 8 and $Z_{13}\ne0$ give $\theta^2=\theta$, contradicting $0<\theta<1$.
\end{proof}

\subsection{Dimension at least four}
For subspaces $\mathcal M,\mathcal N$ write $\Pi_{\mathcal M}$ for the orthogonal projection onto
$\mathcal M$ and $Z_{\mathcal M\mathcal N}=\Pi_{\mathcal M}Z\Pi_{\mathcal N}$.

\begin{proposition}\label{prop:family}
Let $\cU,\cV\subset\C^d$ be orthogonal subspaces of the same dimension $p\ge2$ with $\rho\cU=\cU$,
$\rho\cV=\cV$, $\ext\cU\subset\ker(S-\smax)$ and $\ext\cV\subset\ker(S-\smin)$.  Let $Z_0\in M_d(\C)$
satisfy $Z_0=\Pi_\cV Z_0\Pi_\cU$ with $T:=Z_0|_\cU:\cU\to\cV$ invertible, let $-1<\chi<1$, and put
$Z=Z_0+\chi Z_0^*$, $H=\frac12(Z+Z^*)$, $K=\frac1{2i}(Z-Z^*)$.  Then $(H,K)$ attains the constant.
Moreover $H=(1+\chi)H_0$ and $K=(1-\chi)\,i[\Pi_\cU,H_0]$ with $H_0=\frac12(Z_0+Z_0^*)$.
\end{proposition}

\begin{proof}
Since $\cU\perp\cV$, $Z_0^2=0$, so $Z^*Z=Z_0^*Z_0+\chi^2Z_0Z_0^*$, $ZZ^*=Z_0Z_0^*+\chi^2Z_0^*Z_0$ and
$Z^*Z-ZZ^*=(1-\chi^2)(Z_0^*Z_0-Z_0Z_0^*)$.  Here $Z_0^*Z_0$ is supported on $\cU$, where it is
$T^*T>0$, and $Z_0Z_0^*$ on $\cV$.  As $\varrho$ commutes with $\Pi_\cU$ and $\Pi_\cV$,
$(2C_\rho)_+=(1-\chi^2)\varrho Z_0^*Z_0\varrho$, and by (C4) and (C1)
\[
\mathfrak g=(1-\chi^2)^2e_2(\varrho Z_0^*Z_0\varrho)=(1-\chi^2)^2\norm{\Lambda^2Z_0\,\Lambda^2\varrho}^2
=(1-\chi^2)^2\smax\norm{\Lambda^2Z_0}^2>0,
\]
because $\Lambda^2Z_0=\Lambda^2Z_0\,\Lambda^2\Pi_\cU$, $\Lambda^2\varrho=S^{1/2}$ acts on $\ext\cU$ as
$\sqrt{\smax}$, and $\rank Z_0=p\ge2$.  Next,
$\cF=\Lambda^2Z_0+\chi\,Z_0\wedge Z_0^*+\chi^2\Lambda^2(Z_0^*)$ and, by (C2) and symmetry,
$\cF^*=\Lambda^2(Z_0^*)+\chi\,Z_0\wedge Z_0^*+\chi^2\Lambda^2Z_0$, so
$\Delta_0=(1-\chi^2)\bigl(\Lambda^2(Z_0^*)-\Lambda^2Z_0\bigr)$.  The operator $\Lambda^2Z_0$ maps $\ext\cU$
into $\ext\cV$ and vanishes on $(\ext\cU)^\perp$, and $\Lambda^2(Z_0^*)$ is its adjoint.  Since
$\ext\cU\perp\ext\cV$ and $S^{1/2}$ acts on them as $\sqrt\smax$ and $\sqrt\smin$,
\[
\norm\Delta^2=(1-\chi^2)^2(\smax+\smin)\norm{\Lambda^2Z_0}^2=(1+\kappa(\rho))\,\mathfrak g .
\]
Finally $H=\frac12(1+\chi)(Z_0+Z_0^*)$, $K=\frac1{2i}(1-\chi)(Z_0-Z_0^*)$, and
$i[\Pi_\cU,H_0]=\frac i2(Z_0^*-Z_0)=\frac1{2i}(Z_0-Z_0^*)$, because $\Pi_\cU Z_0=0=Z_0^*\Pi_\cU$,
$Z_0\Pi_\cU=Z_0$ and $\Pi_\cU Z_0^*=Z_0^*$.
\end{proof}

By Lemma~\ref{lem:planes}, for $p=2$ the conditions on $\cU$ and $\cV$ say that they are spanned by
orthonormal eigenvectors of $\rho$ for $\lambda_{d-1},\lambda_d$ and for $\lambda_1,\lambda_2$,
respectively; such orthogonal planes exist exactly when $d\ge4$.  For $\rho=\one$ the conditions reduce
to $\cU\perp\cV$.

\begin{proposition}\label{prop:determination}
Let $d\ge4$ with $\lambda_2<\lambda_3$ and $\lambda_{d-2}<\lambda_{d-1}$ \textup(for $d=4$ these are the
same condition\textup).  Let $\cV$ and $\cU$ be the
spectral subspaces of $\rho$ for $\{\lambda_1,\lambda_2\}$ and $\{\lambda_{d-1},\lambda_d\}$, and
$\cO=(\cU\oplus\cV)^\perp$.  Then $(H,K)$ attains the constant if and only if $Z=H+iK$ has the form of
Proposition~\textup{\ref{prop:family}} with these $\cU,\cV$ and $p=2$.
\end{proposition}

\begin{proof}
Sufficiency is Proposition~\ref{prop:family}.  Conversely, let $(H,K)$ attain the constant; then
$\mathfrak g>0$, so $p\ge2$, and we use the conditions of Lemma~\ref{lem:eq-cond}.  Fix an orthonormal eigenbasis with
$\cV=\spn\{e_1,e_2\}$ and $\cU=\spn\{e_{d-1},e_d\}$.  Since $\lambda_2<\lambda_3$, the kernel
$\ker(S-\smin)$ is $\C\,e_1\wedge e_2$.

\emph{Step 1: $p=2$, $\cL=\cU$, and $Z\cU=\cV$.}  By (Sb),
$\cE\Delta=(1-\theta)\Lambda^2(\Theta\varrho Z^*)$, so
$\Delta_0S^{1/2}\cE=-(\cE\Delta)^*=-(1-\theta)\Lambda^2(Z\varrho\Theta)$.
By (ML), $Z\varrho\Theta$ has rank $p$, so the range of $\Lambda^2(Z\varrho\Theta)$ is $\ext(Z\varrho\cL)$, of
dimension $\binom p2$.  By (Sa) it lies in the line $\ker(S-\smin)$; hence $p=2$ and $Z\varrho\cL=\cV$.  Now
$\cE=\varepsilon\varepsilon^*$ with $\varepsilon\in\ext\cL$, and (N) with Lemma~\ref{lem:planes} shows that
$\cL$ is spanned by eigenvectors for $\lambda_{d-1},\lambda_d$; since $\lambda_{d-2}<\lambda_{d-1}$,
$\cL=\cU$.  So $\Theta=\Pi_\cU$ commutes with $\varrho$, $\varrho\cU=\cU$, and $Z\cU=\cV$: the operator
$T=\Pi_\cV Z\Pi_\cU:\cU\to\cV$ is invertible and $Z_{\cO\cU}=Z_{\cU\cU}=0$.

\emph{Step 2: $Z^*\cU\subset\cV$.}  With $\varepsilon=e_{d-1}\wedge e_d$, Step~1 of the proof of
Proposition~\ref{prop:d3} applies verbatim and gives $\cF^*\varepsilon=\theta\cF\varepsilon$, where
$\cF\varepsilon=Ze_{d-1}\wedge Ze_d\in\ext\cV$ is nonzero.  If $\theta>0$, then
$Z^*e_{d-1}\wedge Z^*e_d=\theta\cF\varepsilon\ne0$ lies in $\ext\cV$, so $Z^*\cU=\cV$.  If $\theta=0$, then
$c=0$ in (ML), so $Z^*\varrho\Pi_\cU=0$ and $Z^*\cU=0$.  In both cases $Z_{\cU\cO}=Z_{\cU\cU}=0$, and
$Z_{\cU\cV}=T'^*$ with $T'=\Pi_\cV Z^*\Pi_\cU:\cU\to\cV$.

\emph{Step 3: the form of $Z$ and of $\mathfrak g$.}  By Steps 1 and 2, $Z=T+T'^*+Z'$ with
$Z'=(\one-\Pi_\cU)Z(\one-\Pi_\cU)$, where we regard $T,T'$ as operators on $\C^d$ vanishing on
$\cU^\perp$.  By (ML), restricted to $\cU$ and multiplied on both sides by $\varrho^{-1}$,
$T'^*T'=c\,\varrho^{-1}(2C_\rho)_+\varrho^{-1}$ and $T^*T=(1+c)\varrho^{-1}(2C_\rho)_+\varrho^{-1}$.  So
$T'^*T'=\theta T^*T$ and $(2C_\rho)_+=(1-\theta)\varrho T^*T\varrho$.  With the determinants $\det T$ and
$\det T'$ in the bases $e_{d-1},e_d$ of $\cU$ and $e_1,e_2$ of $\cV$,
\[
\abs{\det T'}=\theta\abs{\det T},\qquad \mathfrak g=(1-\theta)^2\smax\abs{\det T}^2 .
\]

\emph{Step 4: four blocks of $\Delta_0$.}  The space $\ext\C^d$ is the orthogonal sum of $\ext\cU$,
$\cU\wedge\cV$, $\cU\wedge\cO$, $\ext\cV$, $\cV\wedge\cO$ and $\ext\cO$.  Each summand is invariant under
$S$, which is $\smax$ on $\ext\cU$ and $\smin$ on $\ext\cV$.  For $u\in\cU$ and $y\in\cU^\perp$ we have
$Zu=Tu$, $Z^*u=T'u$, $Zy=T'^*y+Z'y$ and $Z^*y=T^*y+Z'^*y$, and we read off four compressions of
$\Delta_0=\Lambda^2(Z^*)-\Lambda^2Z$:
\begin{itemize}
\item[(B1)] from $\ext\cU$ to $\ext\cV$: $e_{d-1}\wedge e_d\mapsto(\det T'-\det T)\,e_1\wedge e_2$;
\item[(B2)] from $\ext\cV$ to $\ext\cU$: $e_1\wedge e_2\mapsto(\overline{\det T}-\overline{\det T'})\,e_{d-1}\wedge e_d$;
\item[(B3)] from $\cU\wedge\cV$ to $\cU\wedge\cV$: $u\wedge v\mapsto T'u\wedge T^*v-Tu\wedge T'^*v$;
\item[(B4)] from $\cU\wedge\cU^\perp$ to $\cV\wedge\cU^\perp$: $u\wedge y\mapsto T'u\wedge Z'^*y-Tu\wedge Z'y$.
\end{itemize}
No pair (range summand, domain summand) occurs in two of the four blocks, and $S$ preserves the
summands, so
\[
\norm\Delta^2=\norm{S^{1/2}\Delta_0}^2\ \ge\ (\smin+\smax)\abs{\det T-\det T'}^2
+\norm{S^{1/2}\mathrm{(B3)}}^2+\norm{S^{1/2}\mathrm{(B4)}}^2 .
\]
Since $\abs{\det T-\det T'}\ge(1-\theta)\abs{\det T}$, the first term is at least
$(1+\kappa(\rho))\,\mathfrak g$ by Step~3.  As $(H,K)$ attains the constant and $S$ is invertible, (B3)
and (B4) vanish.

\emph{Step 5: $T'=\chi T$ with $\chi$ real, and $Z'=0$.}  Since $\cU\perp\cV$, $u\wedge v\mapsto
u\otimes v$ identifies $\cU\wedge\cV$ with $\cU\otimes\cV$, and likewise $\cV\wedge\cU$ with
$\cV\otimes\cU$; the vanishing of (B3) then says $T'\otimes T^*=T\otimes T'^*$ as maps
$\cU\otimes\cV\to\cV\otimes\cU$.  Pairing the second factor with a
linear functional that does not vanish at $T^*$ gives $T'=\chi T$ for a scalar $\chi$, and then
$\chi\,T\otimes T^*=\bar\chi\,T\otimes T^*$ gives $\chi=\bar\chi$; by Step~3, $\chi^2=\theta<1$.  The
vanishing of (B4) now reads $Tu\wedge(Z'-\chi Z'^*)y=0$ for all $u\in\cU$ and $y\in\cU^\perp$.  As
$T\cU=\cV$ has dimension two, $(Z'-\chi Z'^*)y=0$ for all $y$, so $Z'=\chi Z'^*$,
$\norm{Z'}=\abs\chi\,\norm{Z'}$ and $Z'=0$.  Thus $Z=T+\chi T^*$ with $T:\cU\to\cV$ invertible and
$-1<\chi<1$, the form of Proposition~\ref{prop:family} with $Z_0=T$.  (For $d=4$, $\cO=0$.)
\end{proof}

\begin{proof}[Proof of Theorem~\textup{\ref{thm:E}}]
(a) Put $\chi=\frac{1-\beta}{1+\beta}\in(-1,1)$ and $Z_0=\frac2{1+\chi}\Pi_\cV H\Pi_\cU$.  Since
$\rank\Pi_\cV H\Pi_\cU=2$, $Z_0|_\cU:\cU\to\cV$ is invertible.  Then
$H=(1+\chi)H_0$ and $K=\beta(1+\chi)\,i[\Pi_\cU,H_0]=(1-\chi)\,i[\Pi_\cU,H_0]$.
By Lemma~\ref{lem:planes}, the orthogonal planes $\cU,\cV$ satisfy the hypotheses
of Proposition~\ref{prop:family}, so $(H,K)$
attains the constant.  Conversely, every pair of Proposition~\ref{prop:family} with these
$\cU,\cV$ is of this form, with $\beta=\frac{1-\chi}{1+\chi}$; under the additional assumption the claim
follows from Proposition~\ref{prop:determination}, whose $\cU,\cV$ are the planes of the statement.

(b) This is Proposition~\ref{prop:d3}.
\end{proof}

\section{Higher exterior powers}\label{sec:higher}
The nonattainment in dimension three in Theorem~\ref{thm:E}(b) is the first
case of a dimension threshold.  In this section we extend
Theorem~\ref{thm:D} to the $k$th exterior power.  Two products of eigenvalues
again give the sharp constant, and a compression improves the estimate for
individual matrices.  We first classify equality for the compressed estimate
and then recover the global minimizers by imposing one further spectral
condition.

Let $2\le k<d$ and let $\rho>0$ have eigenvalues
$\lambda_1\le\cdots\le\lambda_d$.  For $Z\in M_d(\C)$ put
\[
 P=\rho^{1/2}(Z^*Z-ZZ^*)\rho^{1/2},\qquad
 g=e_k(P_+),\qquad J=\norm{S^{1/2}(F^*-F)}^2,
 \qquad S=\Lambda^k\rho,\quad F=\Lambda^k Z,
\]
where $e_k$ is the $k$th elementary symmetric function of the eigenvalues,
$\norm{\cdot}$ is the Hilbert--Schmidt norm and $\norm{\cdot}_{\mathrm{op}}$
is the operator norm.  Thus $P$ is Hermitian.
Write $\mu=\prod_{i=1}^k\lambda_i$ and $L=\prod_{i=d-k+1}^d\lambda_i$
for the extreme eigenvalues of $S$.

Let $k=2$ and $Z=H+iK$ with $H,K$ Hermitian.  Then $Z^*Z-ZZ^*=2i[H,K]$, so
$P=2C_\rho$, and $\Lambda^2(H\pm iK)=\Lambda^2H-\Lambda^2K\pm i\,H\wedge K$,
so $F^*-F=-2i\,H\wedge K$.  Hence $J$ and $g$ are four times the left-hand
side of \eqref{eq:main} and $e_2((C_\rho)_+)$, respectively, and
$\mu=\smin$, $L=\smax$.  Replacing $Z$ by $Z^*$ replaces $P$ by $-P$ and
leaves $J$ unchanged; this corresponds to the statement for $(C_\rho)_-$ in
Theorem~\ref{thm:D}.

Assume $g>0$, that is, $P$ has at least $k$ positive eigenvalues.  Let
$\Theta$ be the spectral projection of $P$ for $(0,\infty)$, so that
$n=\rank\Theta\ge k$, and put
\[
 E=\Lambda^k\Theta,\qquad
 \ell=\norm{ESE}_{\mathrm{op}},\qquad
 V=\ran Z^*,\quad U=\ran Z .
\]
Here $\ell$ depends on $Z$ through $\Theta$, whereas $\mu$ and $L$
depend only on $\rho$ and $k$.  For $k=2$, $\ell$ is the quantity $\sTheta$
of Theorem~\ref{thm:D}.

\begin{theorem}\label{thm:higher}
For $2\le k<d$ and $g>0$ we have
\begin{equation}\label{eq:two-bounds}
 J\ \ge\ (1+\mu/\ell)g\ \ge\ (1+\mu/L)g .
\end{equation}
Equality holds in the second inequality if and only if $\ell=L$.
For $k\ge3$, equality in the first inequality holds if and only if
\begin{equation}\label{eq:compressed-class}
 \begin{gathered}
 Z^2=0,\qquad p=\rank Z\ge k,\qquad \rho V=V,\\
 S|_{\Lambda^k V}\ \text{is scalar},\qquad
 \Lambda^k U\subseteq\ker(S-\mu\one).
 \end{gathered}
\end{equation}
The scalar is then $\ell$.
\end{theorem}

\begin{proof}
\emph{The estimate.}
The operator $E$ is the orthogonal projection onto $\Lambda^k(\ran\Theta)$,
and $E\ne0$ since $n\ge k$.
Put $M=S^{1/2}ES^{1/2}$.  With $X=S^{1/2}E$ we have $M=XX^*$ and
$ESE=X^*X$, so $\norm M_{\mathrm{op}}=\ell$.  As $S>0$ and $E\ne0$,
$0<\ell\le\norm S_{\mathrm{op}}=L$.  Since $g>0$, this gives the second
inequality in \eqref{eq:two-bounds}, with equality if and only if $\ell=L$.
Write $a=\norm{FM^{1/2}}$ and $b=\norm{F^*M^{1/2}}$.
We will show that $a-b\ge\sqrt g$ and
\begin{equation}\label{eq:higher-chain}
 J\ge(1+\mu/\ell)(a-b)^2\ge(1+\mu/\ell)g .
\end{equation}
Put $B=\Theta\rho^{1/2}ZZ^*\rho^{1/2}\Theta\ge0$.  As $\Theta P\Theta=P_+$,
we have $\Theta\rho^{1/2}Z^*Z\rho^{1/2}\Theta=P_++B$.
By multiplicativity of exterior powers,
$FS^{1/2}E=\Lambda^k(Z\rho^{1/2}\Theta)$ and
$F^*S^{1/2}E=\Lambda^k(Z^*\rho^{1/2}\Theta)$.  Since
$a=\norm{FS^{1/2}E}$, $b=\norm{F^*S^{1/2}E}$ and
$\norm{\Lambda^k Y}^2=e_k(Y^*Y)$, we get
$a^2=e_k(P_++B)$ and $b^2=e_k(B)$.
By Marcus--Lopes \cite[Theorem~4]{ML1957}, extended by continuity to
positive semidefinite matrices, $e_k^{1/k}$ is superadditive.  Together with
$(x+y)^{k/2}\ge x^{k/2}+y^{k/2}$ for $x,y\ge0$ this gives
\[
 a\ge (g^{1/k}+b^{2/k})^{k/2}\ge\sqrt g+b.
\]
Thus $a-b\ge\sqrt g>0$, which is the second inequality in
\eqref{eq:higher-chain}.

For $k\ge3$, $a-b=\sqrt g$ requires $B=0$.  Indeed, the second inequality
above is strict if $b>0$, as $g>0$ and $k/2>1$.  Let $b=0$, so that
$e_k(P_++B)=e_k(P_+)$, and suppose $B\ne0$.  Both $P_+$ and $B$ vanish on
$(\ran\Theta)^\perp$, and $P_+$ is positive definite on $\ran\Theta$.  On
$\ran\Theta$ the ordered eigenvalues of $P_++B$ dominate those of $P_+$, and
at least one is strictly larger because the trace increases.  Since $e_k$
is strictly increasing in each of $n\ge k$ positive variables, this is a
contradiction.

Write $D=F^*-F$ and $T=M/\ell$, so that $0\le T\le\one$.  As $D^*=-D$, we
have $\norm{S^{1/2}D}=\norm{DS^{1/2}}$, and
\[
 J=\norm{(\one-T)^{1/2}DS^{1/2}}^2+
       \ell^{-1}\norm{M^{1/2}DS^{1/2}}^2 .
\]
Since $S\ge\mu\one$,
\[
 \norm{M^{1/2}DS^{1/2}}^2=\tr(M^{1/2}DSD^*M^{1/2})
 \ge\mu\norm{M^{1/2}D}^2=\mu\norm{DM^{1/2}}^2 ,
\]
and $\norm{DM^{1/2}}=\norm{F^*M^{1/2}-FM^{1/2}}\ge a-b$.  Hence the second
term is at least $(\mu/\ell)(a-b)^2$.  For the first term,
$S-M=S^{1/2}(\one-E)S^{1/2}\ge0$ gives
$\norm{(\one-T)^{1/2}DS^{1/2}}\ge\norm{(\one-T)^{1/2}DM^{1/2}}$.
Put $c=\norm{M^{1/2}FM^{1/2}}^2/\ell$.  Then
\[
 \norm{(\one-T)^{1/2}FM^{1/2}}^2=a^2-c,\qquad
 \norm{(\one-T)^{1/2}F^*M^{1/2}}^2=b^2-c ,
\]
with the same $c$ because $M^{1/2}F^*M^{1/2}$ is the adjoint of
$M^{1/2}FM^{1/2}$.  In particular $0\le c\le b^2\le a^2$.  By the reverse
triangle inequality,
\[
 \norm{(\one-T)^{1/2}DM^{1/2}}
 \ge\sqrt{a^2-c}-\sqrt{b^2-c}
 =\frac{a^2-b^2}{\sqrt{a^2-c}+\sqrt{b^2-c}}\ge a-b ,
\]
where for $a>b$ the denominator is positive and at most $a+b$.
This proves \eqref{eq:higher-chain}, and hence \eqref{eq:two-bounds}.

\emph{Equality in the compressed estimate.}
Let $k\ge3$ and suppose $J=(1+\mu/\ell)g$.  Then every inequality used in
the proof of \eqref{eq:higher-chain} is an equality.  Write
\[
 W=\ran(\rho^{1/2}\Theta),\qquad A=\Lambda^k W,\qquad n=\dim W .
\]
Then $A=\ran(S^{1/2}E)=\ran M=\ran M^{1/2}$.
Since $a-b=\sqrt g$, we have $B=0$.  As
$B=(Z^*\rho^{1/2}\Theta)^*(Z^*\rho^{1/2}\Theta)$, this means $Z^*W=0$.
For $0\ne x\in\ran\Theta$,
\[
 0<\ip{Px}{x}=\norm{Z\rho^{1/2}x}^2-\norm{Z^*\rho^{1/2}x}^2 ,
\]
so $Z$ is injective on $W$.
Hence $F^*A=0$, $F$ is injective on $A$, $\dim ZW=n\ge k$, and
$\ran Z\subseteq(\ker Z^*)^\perp\subseteq W^\perp$.

Equality in the two comparisons involving $S\ge\mu\one$ and $S\ge M$
means that the discarded quantities
$\norm{(S-\mu\one)^{1/2}D^*M^{1/2}}^2$ and
$\norm{(\one-T)^{1/2}D(S-M)^{1/2}}^2$ vanish.  As $D^*=-D$,
\[
 (S-\mu\one)^{1/2}DM^{1/2}=0,\qquad
 (\one-T)^{1/2}D(S-M)^{1/2}=0 .
\]
Now $D=-F$ on $A$ because $F^*A=0$, the range of $(S-M)^{1/2}$ is
$\ker(S-M)^\perp$, and $\ker(\one-T)\subseteq\ran T=A$.  We obtain
\begin{equation}\label{eq:two-ranges}
 FA\subseteq\ker(S-\mu\one),\qquad
 D\bigl(\ker(S-M)^\perp\bigr)\subseteq\ker(\one-T)\subseteq A .
\end{equation}

\emph{Recovering the initial space.}
The factorization $S-M=S^{1/2}(\one-E)S^{1/2}$ gives
\[
 \ker(S-M)=S^{-1/2}\ran E=S^{-1}A=\Lambda^k(\rho^{-1}W).
\]
We use that $\ip{x_1\wedge\cdots\wedge x_k}{y_1\wedge\cdots\wedge y_k}$ is a
multiple of $\det(\ip{x_i}{y_j})$; in particular
$\Lambda^k G_1\perp\Lambda^k G_2$ for orthogonal subspaces $G_1$ and $G_2$.
Let $N=(\rho^{-1}W)^\perp$, so that $\dim N=d-n$.  For
$w_1,\ldots,w_{k-1}\in W$ and $v\in N$, the vector
$\xi=w_1\wedge\cdots\wedge w_{k-1}\wedge v$ is orthogonal to
$\Lambda^k(\rho^{-1}W)$, since one row of the determinant vanishes.  Thus
$D\xi\in A$ by \eqref{eq:two-ranges}.  But $F^*\xi=0$ because $Z^*W=0$, and
$F\xi\in\Lambda^k(\ran Z)\subseteq\Lambda^k(W^\perp)\perp A$.  Hence
$D\xi=-F\xi$ lies in $A\cap A^\perp$, and
\[
 Zw_1\wedge\cdots\wedge Zw_{k-1}\wedge Zv=F\xi=0 .
\]
If $Zv\ne0$, we could choose $w_1,\ldots,w_{k-1}\in W$ such that
$Zw_1,\ldots,Zw_{k-1},Zv$ are independent: if $Zv\in ZW$, extend $Zv$ to a
basis of $ZW$, and otherwise take any $k-1$ independent vectors of $ZW$;
both are possible since $\dim ZW=n\ge k$.  This contradiction shows
$N\subseteq\ker Z$.
Thus $\rank Z\le n$, while $\rank Z\ge n$ by injectivity on $W$.  So
\[
 \ker Z=N,\qquad p=n,\qquad V=(\ker Z)^\perp=\rho^{-1}W,\qquad U=ZW .
\]

We use the following elementary fact several times.  \emph{Let $G$ and $G'$
be subspaces of $\C^d$ with $\dim G\ge k$ and
$\Lambda^k G\subseteq\Lambda^k G'$.  Then $G\subseteq G'$.}  Indeed, let
$x_1,\ldots,x_k\in G$ be independent and
$\eta=x_1\wedge\cdots\wedge x_k\ne0$.  If $v\notin G'$, then extending a basis
of $G'$ by $v$ shows that $\zeta\mapsto v\wedge\zeta$ is injective on
$\Lambda^k G'$.  As $\eta\in\Lambda^k G'$ and $x_i\wedge\eta=0$, each $x_i$
lies in $G'$.  Every nonzero vector of $G$ is one of such $x_1,\ldots,x_k$, because
$\dim G\ge k$.  In particular, if $S$ maps $\Lambda^k G$ into itself, then
$\Lambda^k(\rho G)=S(\Lambda^k G)\subseteq\Lambda^k G$, so
$\rho G\subseteq G$ and therefore $\rho G=G$.

By \eqref{eq:two-ranges}, $\Lambda^k U=\Lambda^k(ZW)=FA$ lies in
$\ker(S-\mu\one)$, which proves the last condition in
\eqref{eq:compressed-class}.  As $\dim U=n\ge k$, the fact above gives
$\rho U=U$.  For $u\in U$ and $w\in W$ we have
$\ip{u}{\rho^{-1}w}=\ip{\rho^{-1}u}{w}=0$, since $\rho^{-1}u\in U$ and
$U\perp W$.  Thus $U\perp\rho^{-1}W=V$, that is,
$\ran Z\subseteq V^\perp=\ker Z$, proving $Z^2=0$.

Now $\Lambda^k U$ is orthogonal to $\Lambda^k V=\ker(S-M)$.
On $\Lambda^k U$ the map $F$ vanishes because $ZU=0$, and $Z^*$ maps
$U=(\ker Z^*)^\perp$ bijectively onto $\ran Z^*=V$.
Applying \eqref{eq:two-ranges} once more gives
\[
 \Lambda^k V=F^*(\Lambda^k U)=D(\Lambda^k U)
 \subseteq\ker(\one-T)\subseteq A=\Lambda^k W .
\]
The end spaces have equal dimension, since $\dim V=\dim W=n$.  So both
inclusions are equalities, and $V=W$ by the fact above.  Then
$\rho V=\rho\rho^{-1}W=W=V$.
Moreover $M=\ell\one$ on $\ker(\one-T)=\Lambda^k V$ and $S=M$ on
$\ker(S-M)=\Lambda^k V$.  Hence $S=\ell\one$ on $\Lambda^k V$.
This proves \eqref{eq:compressed-class}, with scalar $\ell$, without assuming
that $\rho$ commutes with $\Theta$.

\emph{Converse.}
Assume \eqref{eq:compressed-class}.  Since $Z^2=0$, we have
$U\subseteq\ker Z=V^\perp$.  As $\dim U=p\ge k$ and $S=\mu\one$ on
$\Lambda^k U$, the fact above gives $\rho U=U$.  Hence $\rho^{1/2}$ leaves
$V$ and $U$ invariant.  Since $Z^*Z$ is positive definite on $V$ and
vanishes on $V^\perp$, and $ZZ^*$ is positive definite on $U$ and vanishes
on $U^\perp$, the operators $\rho^{1/2}Z^*Z\rho^{1/2}$ and
$\rho^{1/2}ZZ^*\rho^{1/2}$ are positive semidefinite with the orthogonal
ranges $V$ and $U$.
Consequently $P_+=\rho^{1/2}Z^*Z\rho^{1/2}$ and $\ran\Theta=V$.
Thus $E$ is the projection onto $\Lambda^k V$, which is invariant under $S$,
and the scalar on $\Lambda^k V$ is $\norm{ESE}_{\mathrm{op}}=\ell$.
As $Z$ vanishes on $V^\perp$, we have $F=FE$, so
$FS^{1/2}=FS^{1/2}E=\ell^{1/2}F$, and $S^{1/2}F=\mu^{1/2}F$ because
$\ran F\subseteq\Lambda^k U$.  Therefore
\[
 g=e_k(\rho^{1/2}Z^*Z\rho^{1/2})=\norm{FS^{1/2}}^2=\ell\norm F^2>0 ,
\]
where $F\ne0$ since $\rank Z\ge k$.  Finally
$S^{1/2}D=\ell^{1/2}F^*-\mu^{1/2}F$ and
$\tr(F^2)=\tr\Lambda^k(Z^2)=0$, so
$J=(\ell+\mu)\norm F^2=(1+\mu/\ell)g$.
This direction does not use $k\ge3$.
\end{proof}

\begin{corollary}\label{cor:higher-global}
For $k\ge3$ and $g>0$, global equality $J=(1+\mu/L)g$ holds precisely when
\[
 Z^2=0,\quad \rank Z\ge k,\quad
 \Lambda^k V\subseteq\ker(S-L\one),\quad
 \Lambda^k U\subseteq\ker(S-\mu\one).
\]
For $\rho=\one$ only the square-zero and rank conditions remain.
\end{corollary}
\begin{proof}
By \eqref{eq:two-bounds}, global equality holds if and only if both
inequalities are equalities, that is, if and only if
\eqref{eq:compressed-class} holds and $\ell=L$.  In this case the scalar in
\eqref{eq:compressed-class} is $\ell=L$, which gives the four conditions.
Conversely, assume the four conditions.  Then $S$ is scalar on
$\Lambda^k V$ and $\dim V=\rank Z\ge k$, so $\rho V=V$ by the fact used in
the proof of Theorem~\ref{thm:higher}.  Thus \eqref{eq:compressed-class}
holds, and the scalar $L$ equals $\ell$.  For $\rho=\one$ we have $S=\one$
and $\mu=L=1$.
\end{proof}

For $k=2$ the estimate \eqref{eq:two-bounds} is Theorem~\ref{thm:D}, and
\eqref{eq:compressed-class} is sufficient for equality in the first
inequality, but not necessary.  Indeed, for the pairs in
Theorem~\ref{thm:E}(a),
\[
 Z=H+iK=(1+\beta)\Pi_\cV H\Pi_\cU+(1-\beta)\Pi_\cU H\Pi_\cV ,
\]
and $Z^2\ne0$ for $\beta\ne1$.  For $\beta=1$ we have $Z^2=0$, $V=\cU$ and
$U=\cV$, in agreement with the conditions of
Corollary~\ref{cor:higher-global}.

\begin{example}\label{ex:higher-strict}
Let $k=3$, $d=7$ and $\rho=\diag(1,2,3,4,5,6,7)$ in the standard basis
$f_1,\ldots,f_7$.  Let $Zf_{j+3}=f_j$ for $j=1,2,3$ and $Zf_j=0$ for $j\in\{1,2,3,7\}$.
Then $Z^2=0$, $V=\spn\{f_4,f_5,f_6\}$, $U=\spn\{f_1,f_2,f_3\}$ and
$P=\diag(-1,-2,-3,4,5,6,0)$.  Hence $g=4\cdot5\cdot6=120$, $\mu=6$,
$\ell=120$ and $L=5\cdot6\cdot7=210$.  Since $F$ maps
$f_4\wedge f_5\wedge f_6$ to $f_1\wedge f_2\wedge f_3$ and vanishes on the
other basis vectors, $J=120+6=126=(1+\mu/\ell)g$, whereas
$(1+\mu/L)g=864/7<126$.  Thus only the first inequality in
\eqref{eq:two-bounds} is an equality.
\end{example}

\begin{proposition}\label{prop:higher-sharp}
For every fixed $\rho>0$ and $2\le k<d$,
\[
 \inf_{Z:\,g>0}\frac{J}{g}=1+\frac{\mu}{L},
 \qquad
 \inf_{Z:\,g>0}\frac{J}{(1+\mu/\ell)g}=1 .
\]
For $k\ge3$ each infimum is attained exactly when $d\ge2k$.
\end{proposition}

In the second quotient $\ell$ depends on $Z$; the assertion is that the
first inequality in \eqref{eq:two-bounds} admits no constant factor larger
than one.  For $k=2$ the first infimum is attained for $d\ge4$ and not for
$d=3$, by Theorem~\ref{thm:E}.

\begin{proof}
By Theorem~\ref{thm:higher} both quotients are bounded below by the stated
values.  Let $f_1,\ldots,f_d$ be an orthonormal basis with
$\rho f_i=\lambda_if_i$, and put $h=d-k\ge1$.  For $0<\epsilon<1$ set
$Zf_i=\epsilon^i f_{i-h}$ for $i>h$ and $Zf_i=0$ otherwise.
Write $w_i=\epsilon^i$ for $h<i\le d$ and $w_i=0$ for all other $i\ge1$.
Then $Z^*Zf_i=w_i^2f_i$ and $ZZ^*f_i=w_{i+h}^2f_i$, so
$P$ is diagonal with entries $\lambda_i(w_i^2-w_{i+h}^2)$.  These are
positive precisely for $i>h$: there $w_i^2-w_{i+h}^2$ equals
$\epsilon^{2i}(1-\epsilon^{2h})$ if $i\le d-h$ and $\epsilon^{2i}$
otherwise, whereas $w_i=0$ for $i\le h$.  Hence $\Theta$ projects onto
$\spn\{f_{h+1},\ldots,f_d\}$, so that $\ell=L$ and
$g=L\prod_{i=h+1}^d(w_i^2-w_{i+h}^2)>0$.

Let $\eta=f_{h+1}\wedge\cdots\wedge f_d$ and
$\eta'=f_1\wedge\cdots\wedge f_k$.  Then $S\eta=L\eta$, $S\eta'=\mu\eta'$,
and $F\eta=\gamma\eta'$ with $\gamma=\prod_{i=h+1}^d w_i$, while $F$ vanishes
on the other basis vectors of $\Lambda^k\C^d$, each of which contains some
$f_i$ with $i\le h$.  The index sets of $\eta$ and $\eta'$ are distinct
because $h\ge1$, so $\eta\perp\eta'$ even when the index sets overlap.
Thus $D=F^*-F$ satisfies $D\eta=-\gamma\eta'$ and $D\eta'=\gamma\eta$, and $D$ vanishes on the
other basis vectors, whence $J=\gamma^2(L+\mu)$.  The number of indices $i$
with $h<i\le d-h$ is $\max(2k-d,0)$.  Hence
\[
 \frac{J}{g}
 =\frac{(L+\mu)\prod_{i=h+1}^d w_i^2}
        {L\prod_{i=h+1}^d(w_i^2-w_{i+h}^2)}
 =(1+\mu/L)(1-\epsilon^{2h})^{-\max(2k-d,0)} .
\]
As $\ell=L$ for every $\epsilon$, the second quotient equals
$(1-\epsilon^{2h})^{-\max(2k-d,0)}$.
Taking $\epsilon\downarrow0$ proves both assertions about the infima.
No assumption on the multiplicities of the $\lambda_i$ has been used.

For $d\ge2k$ the exponent is zero, and every member of the family attains
both infima.  Conversely, let $k\ge3$ and suppose that one of the infima is
attained.  Then the first inequality in \eqref{eq:two-bounds} is an
equality, so $Z^2=0$ and $\rank Z\ge k$ by Theorem~\ref{thm:higher}.  Thus
$U\perp V$ with $\dim U=\dim V\ge k$, and $d\ge2k$.
\end{proof}

\section{Remarks}\label{sec:remarks}
\subsection*{The operator picture}
In the variables $X=\frac12(A+B^*)$ and $Y=\frac12(A-B^*)$ we have
$P=XX^*-YY^*=(X\ Y)\,J\,(X\ Y)^*$ and $Q=X^*X-Y^*Y$, where $J=\diag(\one,-\one)$ and $(X\ Y)$ is the
$m\times2n$ block matrix; $P$ and $Q$ are the two indefinite ``moduli'' of the pair $(X,Y)$, on the range
side and on the domain side of $\Lambda^2X-\Lambda^2Y$.  If $g=\bigl(\begin{smallmatrix}g_{11}&g_{12}\\g_{21}&g_{22}\end{smallmatrix}\bigr)\in U(1,1)$,
that is $gJ_2g^*=J_2$ with $J_2=\diag(1,-1)$, then the pair $(g_{11}X+g_{21}Y,\,g_{12}X+g_{22}Y)$ has
the same $P$ and $Q$, while $\norm{\Lambda^2X-\Lambda^2Y}$ in general changes: for $X=Y=\one_2$ and
$g=\diag(1,i)$ the pair $(\one_2,\one_2)$, for which $\Lambda^2X-\Lambda^2Y=0$, is mapped to
$(\one_2,i\one_2)$, for which $\norm{\Lambda^2X-\Lambda^2Y}^2=4$, while $P=Q=0$ for both pairs.  So the
right-hand side of Theorem~\ref{thm:B}(b) is constant on $U(1,1)$-orbits, and Theorem~\ref{thm:B}(b) is a lower
bound for the infimum of $\norm{\Lambda^2X-\Lambda^2Y}^2$ over an orbit.

\subsection*{The form with \texorpdfstring{$\norm A_{(2),2}$}{the two largest singular values}}
For $q\ge-1$, \cite[Theorem~1.4]{Nic26} proves the sharper bound
$f(A,B;q)\le c(q)\norm A_{(2),2}^2\norm B^2$.  For $q<-1$, Theorem~\ref{thm:A} gives this bound when
$\rank A\le2$, and hence, by
\cite[Corollary~7.3]{Nic26}, when $A$ is an orthogonal direct sum of matrices of rank at most two.
Our proof does not extend directly: the analogue
$\norm{AB}^2+\norm{BA}^2\le\norm A_{(2),2}^2\norm B^2+\abs{\tr(AB)}^2$ of $s(A,B)\ge0$ fails for
$A=\diag(2,1,1)$ and $B=\diag(5,-2,-2)$ (commuting, so the bound itself holds), where the two sides
are $216$ and $201$.

\section*{Acknowledgements}
The author thanks J\'er\^ome Nicolas for Proposition~\ref{prop:plane} and its proof, and for
correspondence on the one-parameter B\"ottcher--Wenzel conjecture, through which the author learned
of the problem.
This research did not receive any specific grant from funding agencies in the public,
commercial, or not-for-profit sectors.

\section*{Data availability}
No data was used for the research described in the article.

\section*{Declaration of generative AI and AI-assisted technologies in the manuscript preparation process}
During the preparation of this work the author used Claude (Anthropic) in order to search for and
organise related literature, to write code for the numerical checks described in
Section~\ref{subsec:intro-computer}, and to improve the language of the manuscript.  All references were
checked by the author against the original sources, and no proof relies on computation.  After using
this tool, the author reviewed and edited the content as needed and takes full responsibility for the
content of the published article.

\end{document}